\documentclass{article}

\usepackage{CJK}
\usepackage{CJK,CJKnumb,CJKulem,times,dsfont,ifthen,amsfonts,color}
\usepackage{makeidx,fontenc,bm,psfrag,listings,curves,extarrows}
\usepackage[utf8]{inputenc}
\usepackage[english]{babel}
\usepackage{multicol,graphicx,color}
\usepackage{pslatex}
\usepackage{authblk}
\usepackage{amsthm}

\usepackage{booktabs}

\usepackage{cite}
\usepackage{amsmath}
\usepackage{amssymb}
\usepackage{latexsym}
\usepackage{lscape}
\usepackage{epsfig}
\usepackage{amsfonts}
\usepackage{mathrsfs,bbm}
\usepackage[
hmarginratio={1:1},     % equal left and right margins
vmarginratio={1:1},     % equal top and bottom margins=
textwidth=15cm,        % new text width
textheight=21cm,
heightrounded,          % always useful
]{geometry}

\usepackage{tikz}

\usepackage[%backref=page,
linktocpage=true,colorlinks,citecolor=magenta,linkcolor=blue,urlcolor=magenta]{hyperref}
\makeatletter

\usepackage[showonlyrefs]{mathtools}  %% cites only the labels which are quoted
\mathtoolsset{showonlyrefs=true}

\newtheorem{theorem}{Theorem}[section]
\newtheorem{corollary}[theorem]{Corollary}

\newtheorem{lemma}[theorem]{Lemma}
\newtheorem{proposition}[theorem]{Proposition}
\newtheorem{remark}[theorem]{Remark}

\theoremstyle{definition} \theoremstyle{remark}
\numberwithin{equation}{section}

\newcommand{\R}{\mathbb R}
\newcommand{\dd}{\,\mathrm d}
\newcommand{\rad}{\mathrm{rad}}
\newcommand{\spn}{\operatorname{span}}
\newcommand{\qf}{\mathfrak q}

\newcommand{\RN}{\mathbb{R}^N}
\newcommand{\sbr}[1]{\left(#1\right)}%%%?????
\newcommand{\mbr}[1]{\left[#1\right]}%%%??????
\newcommand{\lbr}[1]{\left\{#1\right\}}%%%??????

\newcommand{\cC}{\mathcal C}
\newcommand{\cQ}{\mathcal Q}

\begin{document}
\title{{\bf Uniqueness and nondegeneracy of positive solutions to Sobolev critical elliptic equations
}}

	\author{ Meiqi Liu \footnote{liumq@hdu.edu.cn} }
	
	\affil{{\small School of Mathematical Sciences, Hangzhou Dianzi University, Hangzhou 310018, China}}

    \author{ Tianhao Liu \footnote{liutianhao@bjut.edu.cn}}

    \affil{{\small School of Mathematics, Statistics and Mechanics, Beijing University of Technology, Beijing 100124, China }}
	
	\author{ Linjie Song \footnote{songlinjie18@mails.ucas.edu.cn, linjie.song@univ-fcomte.fr} }

	\affil{{\small Universit\'e Marie et Louis Pasteur, CNRS, LmB (UMR 6623), Besan\c{c}on F-25000, France}}
	
	\author{ Wenming Zou \footnote{zou-wm@mail.tsinghua.edu.cn} }
	
	\affil{{\small Department of Mathematical Sciences, Tsinghua University, Beijing 100084, China}}

	\date{}	
	\maketitle
	
	\begin{abstract}
	We study the uniqueness and nondegeneracy of positive
solutions to the Sobolev critical equation
\[
    -\Delta u+\lambda u=\sum_{j=1}^{l}c_j u^{p_j}
    \quad\text{in }\R^N,
    \qquad u>0,\qquad u\in H^1(\R^N),
\]
where $N\ge5$, $l\ge2$, $c_j>0$ and
$1<p_1<\cdots<p_l=(N+2)/(N-2)$. 	
		 For every fixed positive frequency $\lambda>0$,  we establish the
uniqueness and nondegeneracy of positive solutions
up to translations.
We further  consider positive solutions with prescribed mass.
When the lowest power is mass critical or supercritical,
we prove uniqueness up to translations for every
admissible mass. When the lowest power is mass subcritical,
we prove that there exist exactly two positive solutions
up to translations for every sufficiently small
prescribed mass.

		\vskip0.1in
		{\small \noindent \text{\bf Keywords:} Positive solutions, uniqueness, nondegeneracy, Sobolev criticality
		\vskip0.1in
		\noindent\text{\bf Mathematics Subject Classification:} 35J61, 35A02, 35B09, 35B33, 35P05
		\vskip0.1in
		\noindent \textbf{Statements and Declarations:} The authors have no relevant financial or non-financial interests to disclose.
		\vskip0.1in
		\noindent \textbf{Data availability:} Data sharing is not applicable to this article as no datasets were generated or analysed during the current study.
		}
		
	\end{abstract}

	\bigskip
	
	\section{Introduction and main results}
	\label{sec:introduction}

    In this paper, we study the uniqueness  and nondegeneracy of positive solutions to the Sobolev critical equation
	\begin{equation}\label{eq:main-general}
		-\Delta u+\lambda u=u g(u)\quad\text{in }\R^N,
		\qquad u>0,\qquad u\in H^1(\R^N),
	\end{equation}
	where $\lambda > 0$, 
    \begin{equation}\label{form g}
		g(t)=c_l t^{p_*-1}+\sum_{j=1}^{l-1}c_jt^{p_j-1}, \qquad t\ge0 ,
	\end{equation}
 with
	\[
	N\ge5,\qquad l\ge2,\qquad c_j>0,\qquad
	1<p_1<\cdots<p_{l-1}<p_l=p_*:=\frac{N+2}{N-2}.
	\]
	Throughout the paper, we set
	\[
	2^*=\frac{2N}{N-2},\qquad q_{\rm m} = 1 + \frac{4}{N}, \qquad
	\tau=\frac{N-2}{2},\qquad b=\frac4{N-2}=\frac2\tau.
	\]
In the particular case $l=2$ and $c_1=c_2=1$, we have the critical
double-power equation
	\begin{equation}\label{eq:main-double}
		-\Delta u+\lambda u=u^{p}+u^q,
		\qquad 1<q<p=p_*.
	\end{equation}
	
	For subcritical powers, the existence theorem of Berestycki--Lions
	\cite[Theorem~1]{BerestyckiLions} applies and the uniqueness of radial positive solutions in the single-power case was
	established by Kwong \cite{Kwong} for all $N \ge 1$. The dimension and exponent restrictions are significant. In dimension
	three, D\'avila, del Pino and Guerra \cite{DavilaDelPinoGuerra} proved some nonuniqueness results for double-power subcritical equations with certain exponents and frequencies. By contrast, when $N \ge 5$, Song and Zou \cite{SongZou} recently established the  uniqueness of radial positive solutions for Sobolev subcritical double-power equations for all $\lambda > 0$ and $1<q<p<p_*$.
 
At the critical exponent in dimension three, the nonuniqueness phenomenon may also occur; see, e.g.,
\cite[Theorem~2.1]{AkahoriEtAlClassification} and \cite[Theorem~1.2]{WeiWuEdinburgh}. Moreover, readers are referred to \cite{AIIN,AIKInstability,AkahoriMurata} for some uniqueness and radial nondegeneracy results of least action ground states to the critical double-power equation at sufficiently high frequency. For $N\geq5$, Ma and Moroz~\cite[Theorem~2.1(a)]{MaMoroz} identified an explicit rescaling under which positive radial ground states of \eqref{eq:main-double} converge strongly in $H^1(\R^N)$ to an Aubin--Talenti bubble as $\lambda\to\infty$.
In this paper, we establish uniqueness and nondegeneracy of all positive solutions for every $\lambda > 0$ when $N\geq 5$. Our result applies not only to the double-power equation but also to nonlinearities consisting of a finite sum of superlinear powers having positive coefficients, with the highest power being Sobolev critical. More precisely, we have the following result. 
 \begin{theorem}\label{thm:powers}
		Let $N\ge5$, $l\ge2$ be an integer, $c_j>0$, and suppose
		\[
		1<p_1<\cdots<p_{l-1}<p_l=p_*.
		\]
		For every $\lambda>0$, the equation
		\begin{equation}\label{eq:main-powers}
			-\Delta u+\lambda u=c_l u^{p_*}+\sum_{j=1}^{l-1} c_j u^{p_j},
			\qquad u>0,\qquad u\in H^1(\R^N),
		\end{equation}
		has exactly one solution $u_\lambda$, which is radial, up to translations. It is a least action ground state in the sense of Proposition~\ref{var:ground-state} and the map
\[
(0,\infty) \to H^1_{\mathrm{rad}}(\mathbb R^N), \qquad \lambda\mapsto
u_\lambda
\]
		is $C^1$. Moreover, its linearized operator
		\[
		\mathcal L_\lambda=-\Delta+\lambda-
		\sum_{j=1}^l c_jp_j u_\lambda^{p_j-1}
		\]
		has exactly one negative eigenvalue, counted with multiplicity, and
		\[
		\ker\mathcal L_\lambda
		=\spn\{\partial_{x_1}u_\lambda,\ldots,\partial_{x_N}u_\lambda\}.
		\]
	\end{theorem}

    \begin{remark}
      The uniqueness assertion of Theorem~\ref{thm:powers}
    also follows from the Pucci--Serrin criterion
    \cite{PucciSerrin} when $N=6$, or when $N=5$
    and $p_1\ge4/3$. For the double-power case,
    see also \cite[Proposition~C.1]{AIIN}.
    To the best of our knowledge, the uniqueness result
    of Theorem~\ref{thm:powers} is new in this generality.
    \end{remark}

    We briefly explain the main difficulties in the proof of Theorem~\ref{thm:powers} and the ideas used to overcome them. 
    Since we consider the Sobolev critical case, the first difficulty lies in establishing compactness of the set of positive solutions. To overcome it, we work with the peak-normalized profile
\[ v(r)=\frac{u(r/\sqrt A)}{M}, \quad \textbf{ with} ~~M=u(0),\qquad A=g(M),\qquad
\]
    where $u$ is a positive radial solution. Then we establish a crucial uniform pointwise estimate
\[
v(r)\leq (1+d_*r^2)^{-(N-2)/2},
\qquad r>0,
\]
where $d_*>0$ is a constant independent of $v$ and $\lambda$. Note that the right-hand side belongs to $L^2(\mathbb R^N)$
when $N\geq 5$. Moreover,
we introduce the function
\[
K(t)=\frac{N}{t^2}\int_0^t sg(s) ds
-\frac{N-2}{2}g(t)=\sum_{j=1}^{l-1}c_j\left(\frac{N}{p_j+1}-\tau\right)t^{p_j-1} ,
\]
and establish the following estimate
\[
c_*K(M/2)\leq\lambda<K(M).
\]
for some $c_*>0$ independent of $u$ and $\lambda$. Notice that the critical
power makes no contribution to $K$, while all the lower powers have
positive coefficients in $K$.  Consequently, for $\lambda$ belonging to a compact subset of $(0,\infty)$, the peak values of positive solutions remain bounded and bounded away from zero.
Together with the uniform decay estimate above, this
allows us to establish the compactness of the set of positive radial solutions over compact frequency intervals. We emphasize that these estimates hold for every positive solution, not only for least action ground states.

The second main ingredient in the proof is the nondegeneracy of every positive solution. Following the spectral approach developed by Song and Zou \cite{SongZou}, we introduce an auxiliary function $G$ whose positivity is related to the spectral properties
of the radial linearized operator. The main difficulty in proving the positivity of $G$ occurs in
dimension five. To deal with this case, we use the comparison with a five-dimensional Talenti profile and establish a strict inequality \eqref{eq:momentcomparison} between normalized moments of the two profiles. Using this, together with the weighted structure of the power sum, we establish the required positivity property. Using the positivity of $G$, we construct a comparison
function for the radial linearized operator and prove that its quadratic form is strictly positive on a closed subspace of codimension one in
$H^1_{\mathrm{rad}}(\mathbb R^N)$. This yields both the Morse index one and the radial nondegeneracy of every positive solution.

 The critical exponent also changes the limiting problem as $\lambda \to \infty$. In the subcritical case, after a suitable rescaling, the high-frequency limit is a pure-power equation with a positive linear term. However, at the critical exponent, the corresponding limit equation
\[
-\Delta w+w=w^{2^*-1}
\]
has no nontrivial solution in $H^1(\R^N)$. Instead, the limiting profile is an Aubin--Talenti
bubble, whose linearized operator possesses a nontrivial
radial kernel generated by the scaling invariance. For this reason, different from \cite{SongZou}, we start our continuation argument from the
low-frequency regime.
The peak estimate implies that $u(0)\to0$ as
$\lambda\to0^+$, so that the lowest power determines the
limiting equation. After rescaling, the limiting equation is given by
\[
-\Delta Q+Q=Q^{p_1}.
\]
The uniqueness and radial nondegeneracy of its positive solution allow us to establish uniqueness of positive solutions at sufficiently small frequencies by a
contraction mapping argument. Combining the compactness of the positive
solution set with radial nondegeneracy, we prove that the number of  positive radial solutions is locally constant on $(0,\infty)$, thus is always one for every
$\lambda > 0$.

\vskip0.1in
	Next, we consider solutions to \eqref{eq:main-powers} with prescribed mass
 \[
  \|u \|_2^2 := \int_{\R^N}|u|^2\,\dd x=c,\qquad c>0.
\] 
In this case, $\lambda \in \R$ is an unknown Lagrange multiplier. The Nehari and Pohozaev identities imply that $\lambda>0$ for every positive solution. Even when the positive solution is unique for each fixed $\lambda > 0$, distinct frequencies may correspond to solutions with the same prescribed mass. After establishing the uniqueness result for fixed $\lambda$, the uniqueness and multiplicity of positive solutions with prescribed mass depend on the behavior of the mass function
\[
\mathfrak m(\lambda)=\|u_\lambda\|_2^2,\qquad \lambda>0.
\]
See some related studies in
\cite{KOPV,LR,HajaiejSong,
SongZou} and the references therein.
 
 For the double-power equation, Song and Zou \cite[Theorem~1.5]{SongZou}
	proved uniqueness of the frequency--profile pair $(\lambda,u_{\lambda})$ satisfying $\|u_\lambda\|_2^2 = c$, up to translations,
	for every $c > 0$ when $1<q<p<1+4/N$. When $p=1+4/N$, they
	also proved uniqueness below the pure-power mass threshold and nonexistence at or above it. In a fourth-order setting, Huang, Lei, and Pucci
	\cite{HuangLeiPucci} studied uniqueness and multiplicity for  solutions with prescribed mass of biharmonic equations with a $p$-Laplacian term.
    In our setting the upper exponent is $p_*$, which exceeds
	$1+4/N$. The mass classification result depends on the lower exponent.

    For the critical double-power equation, Soave~\cite{Soave} established several existence and nonexistence results according to whether the lower power is mass subcritical, critical or supercritical. In the mass subcritical regime,  Jeanjean and Le~\cite{JeanjeanLe} further constructed a second solution having positive energy and sufficiently small prescribed mass when $N\geq4$. Wei and Wu~\cite{WeiWuJFA} established multiplicity
of positive solutions with small prescribed mass for $N\geq3$.
    Thus, the existence of at least two positive solutions for small $c > 0$ is known.
It is then natural to ask whether the two solutions
obtained by constrained variational methods constitute,
up to translations, all positive solutions with the
same prescribed mass.
    
    In this paper, we give an affirmative answer to this
question when $N\ge5$. Moreover, the exact multiplicity
result also holds for the general equation
\eqref{eq:main-powers} provided that $1<p_1<q_{\rm m}$.

	For $0<r<b$, let $Q_r$ denote the radial positive solution of
	$-\Delta Q_r+Q_r=Q_r^{1+r}$. We have the following result.
	
	\begin{theorem}
		\label{cor:mass}
		Assume the hypotheses of Theorem~\ref{thm:powers} and let $\mathfrak m(\lambda)=\|u_\lambda\|_2^2$. Then the following conclusions hold.
        \begin{itemize}
            \item[(i)] If $p_1>q_{\rm m}$, then $\mathfrak m'<0$ on $(0,\infty)$ and at every $c > 0$ there exists exactly one positive prescribed-mass state up to translations.
            \item[(ii)] If $p_1=q_{\rm m}$, then $\mathfrak m'<0$ on $(0,\infty)$, and exactly one positive prescribed-mass state exists up to translations for
		\[
		0<c<c_Q:=c_1^{-N/2}\|Q_{4/N}\|_2^2,
		\]
		while no positive prescribed-mass state exists for $c\ge c_Q$.
        \item[(iii)] If $1<p_1<q_{\rm m}$, there exists $0 < c_{\max} < \infty$ such that positive prescribed-mass states exist exactly for $0<c\le c_{\max}$, with at least two for $0<c<c_{\max}$. For some $0 < c_* \le c_{\max}$, there exist exactly two positive prescribed-mass states up to translations for $0 < c < c_*$, with distinct frequencies. Moreover, for almost every $c\in(0,c_{\max})$, the number of positive prescribed-mass states is finite, even, and locally constant with respect to $c$.
        \end{itemize}
	\end{theorem}
	 
	The proof of Theorem~\ref{cor:mass} relies crucially on the spectral information obtained in Theorem~\ref{thm:powers}. Differentiating the equation along the global branch, we have
\[
\mathcal L_\lambda\partial_\lambda u_\lambda=-u_\lambda.
\]
Hence,
\[
\mathfrak m'(\lambda)
=-2\langle \mathcal L_\lambda^{-1}u_\lambda,u_\lambda\rangle,
\]
where the inverse is taken in the radial space. Using the fact that the Morse index of $\mathcal L_\lambda$ is one, we relate the sign of $\mathfrak m'(\lambda)$ to the quadratic form of $\mathcal L_\lambda$ evaluated at the mass-preserving scaling direction
\[
Z_\lambda=\frac N2u_\lambda+x\cdot\nabla u_\lambda.
\]
In particular, we prove that
\[
\langle \mathcal L_\lambda Z_\lambda,Z_\lambda\rangle<0
\quad\Longrightarrow\quad
\mathfrak m'(\lambda)<0.
\]
This provides a direct way to derive strict monotonicity of $\mathfrak m(\lambda)$ in the mass critical and supercritical regimes. Finally, in the mass subcritical regime, we combine an implicit function argument at small frequencies with the asymptotic profile and the above spectral criterion at large frequencies to show that
$\mathfrak m'(\lambda)>0$ for sufficiently small $\lambda>0$
and $\mathfrak m'(\lambda)<0$ for sufficiently large $\lambda$.
Together with the fact that $\mathfrak m(\lambda) \to 0$ both as $\lambda \downarrow 0$ and $\lambda \to \infty$, this shows the exact multiplicity result for sufficiently small mass.

For the critical double-power equation \eqref{eq:main-double}
with $1<q<q_{\rm m}$, we further investigate the variational
properties and asymptotic behavior of the two positive
solutions with sufficiently small prescribed mass.
The low-frequency solution is a nondegenerate strict local
minimizer of the energy on the radial mass constraint,
whereas  the high-frequency solution is a nondegenerate
constrained saddle point with Morse index one.
Moreover, as $c\downarrow0$, the former vanishes in
amplitude and spreads out, while the latter concentrates.
After suitable rescalings, their profiles converge to
$Q_{q-1}$ and an Aubin--Talenti bubble, respectively.
We refer to Proposition~\ref{app:two-state-profiles}
and Corollary~\ref{app:small-mass-constrained-type}
for more details.
\vskip0.1in
	The rest   of this paper is organized as follows. In Sections~\ref{geo:radial-section} and~\ref{sc:spectral-section}, we 
	establish the radial estimates, compactness and spectral properties.
	Then in Section~\ref{sc:continuation-section}, we complete the proof of Theorem~\ref{thm:powers}. The proof of Theorem~\ref{cor:mass} is given in Section~\ref{app:double-section}. Finally in Section~\ref{app:profiles-decay-section}, we further investigate the variational nature and asymptotic behavior of the positive prescribed mass solutions for \eqref{eq:main-double} with $1<q<q_{\rm m}$.

      	\section{Abstract framework and preliminary results}
	\label{geo:radial-section}
	
Throughout this section, we assume $N\ge3$  unless otherwise specified.	For conceptual clarity and to support potential extensions, we present some  properties for   positive solutions $u\in H^1(\mathbb R^N)$ of 
	\begin{equation}\label{geo:original-equation}
		-\Delta u+\lambda u=ug(u),\qquad\lambda>0,
	\end{equation}
	with a general nonlinearity  $g(u)$. We begin with the following assumptions on $g$:
	\begin{itemize}
		\item[(C1)] $g\in C([0,\infty))\cap C^3((0,\infty))$, $g(0)=0$ and $g'(t)>0$ for $t>0$.
		\item[(C2)]  Set $P(t)=tg'(t)$. There exists a constant $a_->0$ such that
		\begin{equation}\label{eq:shape}
			0<a_-\le \frac{tP'(t)}{P(t)}\le b\qquad \text{ for } ~t>0 .
		\end{equation} 
		\item[(C3)]  There exist constants $a_0>0$ and $0<\alpha_0<b$  such that 
		\begin{equation}\label{eq:origin}
			g(t)=a_0t^{\alpha_0}(1+o(1))\qquad\text{ as } ~t \to 0^+ .
		\end{equation}
	\end{itemize}
	These hypotheses cover the concrete form  \eqref{form g} considered in this paper.  
	
	Under the structural assumptions on $g$, by a standard
	Brezis--Kato iteration (see, e.g., \cite{BrezisKato}) and elliptic regularity, we have 
	\[
	u\in L^\infty(\R^N)\cap C^4_{\mathrm{loc}}(\R^N),
	\qquad
	u(x)\to0\quad\text{as }|x|\to\infty.
	\]
	Since $g(0)=0$ and $P(t)=tg'(t)\to0$ as
	$t\to0^+$, the function
	$f_\lambda(t)=t(g(t)-\lambda)$ satisfies
	$f_\lambda'(0)=-\lambda<0$.
	The moving-plane symmetry result
	(cf. \cite{GNN,LiNiSymmetry}) then implies that, up to
	translation, $u$ is radially symmetric and
	strictly decreasing.
	Writing $u=u(r)$, $r=|x|$, we have
	\[ 
	u(0)=\max_{r\geq0}u(r)\qquad \text{ and }\qquad u'(r)<0\quad \text{ for }~r>0.
	\]
	Let  $	M:=u(0)$ and $ A:=g(M)$.  Set 
	\begin{equation}\label{geo:normalization}
		v(r):=M^{-1}u(r/\sqrt A),\qquad\eta:=\lambda/A.
	\end{equation}
	Then $v$ satisfies
	\begin{equation}\label{geo:normalized-equation}
		v''+\frac{N-1}{r}v'=(\eta-F(v))v, \qquad
		F (t)=\frac{g(Mt)}{g(M)}.
	\end{equation}
	Here, $v(0)=1$, and  $0<v(r)\leq1$,  $v'(r)<0$ for $r>0$. 
	\medbreak
	The following lemma collects some standard decay and asymptotic estimates.
	\begin{lemma}
		\label{lem:normalized-radial-decay}
		For every
		$\kappa\in(0,\sqrt{\eta})$, there exist constants
		$C_\kappa>0$ and $R_\kappa\geq1$ such that
		\[
		v(r)+|v'(r)|+|v''(r)|
		\leq C_\kappa e^{-\kappa r}\qquad \text{ for }~ r \ge R_\kappa.
		\]
		Moreover, $\lim_{r\to\infty}r^{N-1}v'(r)=0$, and
		\[
		v'(r)
		=-r^{1-N}\int_r^\infty
		t^{N-1}\bigl(\eta-F (v(t))\bigr)v(t)\,dt
		\qquad \text{ for }~ r  >0 .
		\]
	\end{lemma}
	\begin{proof}
		Fix $\kappa\in(0,\sqrt{\eta})$. Since $v(r)\to0$ and $F (0)=0$, there exists some $R_\kappa\geq 1$ such that \[
		F (v(r))\leq\eta-\kappa^2
		\qquad \text{ for }~r\geq R_\kappa  .
		\]
		Hence $-\Delta v+\kappa^2v\leq0$ on $\{x\in \RN: |x|>R_\kappa\}$. Then by the comparison principle,  there exists $C_\kappa >0$ such that 
		\begin{equation}\label{s6}
			0<v(r)\leq C_\kappa e^{-\kappa r}	 \qquad\text{ for }~r \geq R_\kappa .
		\end{equation}
		It follows from \eqref{geo:normalized-equation} that 
		\begin{equation}\label{s7}
			\bigl(r^{N-1}v'(r)\bigr)'
			=r^{N-1}\bigl(\eta-F (v(r))\bigr)v(r).
		\end{equation}
		The right-hand side is absolutely integrable on $(R_\kappa,\infty)$ by
		the exponential bound for $v$. Thus $r^{N-1}v'(r)$ has a finite
		limit $L$ as $r\to\infty$. Therefore, we have 
		\[
		v(r)=-\int_r^\infty v'(t)\,dt
		=-\frac{L}{N-2}r^{2-N}+o(r^{2-N}).
		\]	
		From \eqref{s6}, we see that $r^{N-2}v(r)\to0$, so $L=0$.	Finally, for $r\geq R_\kappa$, we infer from  \eqref{s6} and  \eqref{s7} that 
		\[
		|v'(r)|
		\leq C_\kappa r^{1-N}
		\int_r^\infty t^{N-1}e^{-\kappa t}\,dt
		\leq C_\kappa e^{-\kappa r}.
		\]
		The same bound for $v''$ follows from the following relation
		\[
		v''(r)=\bigl(\eta-F (v(r))\bigr)v(r)
		-\frac{N-1}{r}v'(r).
		\]
		This completes the proof.
	\end{proof}

	\subsection{The positivity of  Pohozaev function}

	The Pohozaev function associated with  equation  \eqref{geo:normalized-equation} is defined by
	\begin{equation}\label{defiPohozaev}
		\mathcal P(r)=r^N\mbr{v'^2+2\mathcal H (v)}
		+(N-2)r^{N-1}vv',
	\end{equation}
	where 
	\begin{equation}
		\mathcal H (t)=-\frac\eta2t^2+\int_0^t sF (s)\,ds.
	\end{equation}
	Then by Lemma \ref{lem:normalized-radial-decay}, we have 
	\begin{equation}\label{s11}
		\mathcal P(0)=\mathcal P(\infty):=\lim_{s\to\infty}\mathcal P(s)=0.
	\end{equation}
	The main result in this subsection is the following.
	
	\begin{proposition}\label{Prop:P}
		We have $	\mathcal P(r)>0$ for every $r>0$.
	\end{proposition}
	
	Indeed,  by a direct calculation, we have 
	\begin{equation} 
		\mathcal P'(r)
		=2r^{N-1}\big[N		\mathcal H (v)-\tau v	\mathcal H '(v)\big].\end{equation}
	Moreover,
	\begin{equation}\begin{aligned}
			N	\mathcal H (v)-\tau v	\mathcal H '(v)
			&=-\eta v^2
			+\frac{N}{AM^2}\int_0^{Mv}z g(z)\,dz
			-\frac{\tau v^2}{A}g(Mv)\\
			&=-\eta v^2+\frac{v^2}{A}
			\left[\frac{N}{(Mv)^2}\int_0^{Mv}s g(s)\,ds-\tau g(Mv)
			\right].	\end{aligned}
	\end{equation}
	Define 
	\begin{equation}\label{eq:defect}
		K(t)=\frac N{t^2}\int_0^t sg(s)\,ds-\tau g(t),
		\qquad K(0)=0.
	\end{equation}
	Then 
	\begin{equation}\label{geo:local-pohozaev}
		\mathcal P'(r)
		=2 r^{N-1}v(r)^2
		\left[-\eta+\frac{K(Mv(r))}{A}\right],
	\end{equation}
	and 
	\begin{equation}\label{geo:JK} 
		K(t) 
		=g(t)-\frac N2J(t), \qquad \text{ where }	 \qquad J(t)=\frac1{t^2}\int_0^t sP(s)\,ds.
	\end{equation}
	Moreover,   we see from \eqref{s11} that 
	\[
	0=\int_0^\infty \mathcal P'(r)\,dr
	=2\int_0^\infty r^{N-1}v(r)^2
	\left[-\eta+\frac{K(Mv(r))}{A}\right]dr,
	\]
	from which, together with $\lambda=A\eta$, we have 
	\begin{equation}\label{geo:pohozaev-average}
		\lambda 
		=\frac{\int_{\RN} v^2K(Mv)\,dx}{\int_{\RN} v^2\,dx}.
	\end{equation}
	In what follows, we  show that $K$ is strictly increasing.
	\begin{lemma}\label{geo:structural-lemma}
		We have 
		\begin{equation}\label{geo:K-mono}
			K'(t)=\frac{NJ(t)-\tau P(t)}t>0,
		\end{equation}
		and
		\begin{equation}\label{s5}
			0<K(t)\leq\kappa_-g(t), \qquad \text{ with }~~	\kappa_-:= \frac{ N}{a_-+2} -\tau\in(0,1).
		\end{equation}
		Moreover,  as $t \to 0^+$,   
		\begin{equation}\label{geo:K-bounds}
			K(t)\sim\left(\frac N{\alpha_0+2}-\tau\right)a_0t^{\alpha_0},  
		\end{equation}
		and
		\begin{equation}\label{geo:P-origin}
			P(t)\sim\alpha_0a_0t^{\alpha_0}.
		\end{equation}
	\end{lemma}
	\begin{proof}
		Integrating the relation  \eqref{eq:shape},  we obtain  
		\begin{equation}\label{ss1}
			\sbr{\frac{s}{t}} ^b\leq \frac{P(s)}{P(t)}\leq \sbr{\frac{s}{t}} ^{a_-},  \quad \text{ for every } ~~0<s\leq t.
		\end{equation}
		Then   we have 
		\begin{equation}\label{s4} \frac{P(t)}b
			\le g(t)=\int_0^t\frac{P(s)}s\,ds
			\le \frac{P(t)}{a_-},	 	\end{equation}
		and 
		\begin{equation} \label{s2}
			\frac{P(t)}{b+2}\leq J(t)=\frac1{t^2}\int_0^t sP(s)\,ds  \leq\frac{P(t)}{a_-+2}. 
		\end{equation}
		Now we assume that the lower bound of \eqref{s2}  is  an equality for some $t>0$. Then 
		\[
		\int_0^t s\left[P(s)-P(t)\left(\frac st\right)^b\right]ds=0,
		\]
		which, together with \eqref{ss1}, implies 
		\begin{equation}
			P(s)-P(t)\left(\frac st\right)^b=0, \qquad \text{ for } s\in \sbr{0,t}.
		\end{equation}
		Hence, 
		\[
		P(s)=Cs^b,\qquad \text{with }~~C=\frac{P(t)}{t^b}, \qquad \text{ for } s\in \sbr{0,t},
		\]
		which implies that $ g(s)=(C/b)s^b $ for $s\in \sbr{0,t}$. Hence, $ g(s)/s^{\alpha_0}\to0 $ as $s\to 0^+$, which contradicts  the assumption (C3). Consequently, we have 
		\begin{equation} \label{s3}
			\frac{P(t)}{b+2}<J(t)   \leq\frac{P(t)}{a_-+2}. 
		\end{equation}	Differentiating \eqref{geo:JK} and  using $N/(b+2)=\tau$, we see from  \eqref{s3} that 
		\begin{equation}
			\begin{aligned}
				tK'(t)&=P(t)-\frac N2\bigl(P(t)-2J(t)\bigr)
				=NJ(t)-\tau P(t) \\
				&=N\sbr{J(t)-	\frac{P(t)}{b+2} }>0.
			\end{aligned}	
		\end{equation}
		Since $K(0)=0$, we have $K(t)>0$. On the other hand, by  \eqref{geo:JK} and \eqref{s4} we have 
		\begin{align}
			J(t)
			\ge\frac{a_-}{t^2}\int_0^t sg(s)\,ds
			=\frac{a_-}{2}\bigl(g(t)-J(t)\bigr).
		\end{align}
		Hence, 
		\begin{equation}
			K(t) 
			=g(t)-\frac N2J(t)\le\left(1-\frac{Na_-}{2(a_-+2)}\right)g
			=\left(\frac N{a_-+2}-\tau\right)g
			=\kappa_-g.
		\end{equation}
		This proves \eqref{s5}. 
		\medbreak
		Finally, we prove that \eqref{geo:K-bounds} and \eqref{geo:P-origin} hold. Indeed,  from assumption (C3), we know that \(g(t)\sim a_0t^{\alpha_0}\) as $t \to 0^+$,      which implies that 
		\[
		\int_0^t sg(s)\,ds
		\sim \frac{a_0}{\alpha_0+2}t^{\alpha_0+2}, \qquad \text{ as }~t \to 0^+ ,
		\]
		and from \eqref{eq:defect}
		\[
		K(t) \sim
		\left(\frac N{\alpha_0+2}-\tau\right)a_0t^{\alpha_0} \qquad \text{ as }~t \to 0^+ .
		\]
		Hence,  \eqref{geo:K-bounds}  holds.  
		\medbreak
		To prove  \eqref{geo:P-origin}, we set $H(x)=g(e^x)$. Then $H'(x)=P(e^x)$ and $H''(x)=e^xP'(e^x)>0$, so for
		$h>0$,
		\[
		\frac{1-H(x-h)/H(x)}h\leq \frac{H'(x)}{H(x)}
		\leq\frac{H(x+h)/H(x)-1}h.
		\]
		Letting first   $x\to-\infty$, and then   $h\to 0^+$, we  infer  from assumption (C3) that 
		\begin{equation}
			\frac{H'(x)}{H(x)}\to\alpha_0 \qquad \text{ as }~x\to-\infty ,
		\end{equation}
		from which we obtain as $t \to 0^+$,   
		\[
		\frac{P(t)}{g(t)}\to\alpha_0,
		\qquad \text{ and }\qquad 
		P(t)\sim\alpha_0a_0t^{\alpha_0},
		\]
		proving \eqref{geo:P-origin}. This completes the proof.
	\end{proof}

At the end of this subsection, we complete the proof of Proposition \ref{Prop:P}.
	\begin{proof}[Proof of Proposition \ref{Prop:P}]
		Since	 $v(0)=1$  and $0<v(r)<1$ for every $r>0$, we deduce from  the strict monotonicity of $K$ and  $K(0)=0$  that 
		\[
		0<K(Mv(r))<K(M) \qquad \text{ for }   r>0 .
		\]
		Therefore, we see from \eqref{geo:pohozaev-average} that  
		\begin{equation}\label{q11}
			0<\lambda<K(M).
		\end{equation}
		Since $A=g(M)>0$, it follows  \eqref{s5} that
		\begin{equation}\label{q1}
			0<\eta=\frac{\lambda}{A}
			<\frac{K(M)}{A}\leq\kappa_-<1.
		\end{equation}
		Set 
		\[
		B(r):=-\eta+\frac{K(Mv(r))}{A}
		=\frac{K(Mv(r))-\lambda}{A}.
		\]
		Since $v$ is strictly decreasing and $K$ is strictly increasing, we know that 
		$B$ is strictly decreasing. Furthermore,
		\[
		B(0)=\frac{K(M)-\lambda}{A}>0,
		\qquad
		\lim_{r\to\infty}B(r)=-\eta<0.
		\]
		Thus there is a unique $r_*>0$ such that $$B(r_*)=0.$$
		It follows from the relation $\mathcal P'(r)
		=2r^{N-1}v(r)^2B(r)$   that $\mathcal P'>0$ on $(0,r_*)$ and
		$\mathcal P'<0$ on $(r_*,\infty)$. Then for $0<r\leq r_*$, we deduce from  the condition $\mathcal P(0)=0$  that 
		\[
		\mathcal P(r)=\int_0^r \mathcal P'(s)\,ds>0.
		\]
		For $r>r_*$, the condition $\mathcal P(\infty)=0$ also implies 
		\[
		\mathcal P(r)=-\int_r^\infty \mathcal P'(s)\,ds>0.
		\]
		Thus $\mathcal P(r)>0$ for every $r>0$. This completes the proof.
	\end{proof}

	\subsection{Some useful  auxiliary  functions}
	In this subsection, we investigate several auxiliary functions from \cite[Sections 2--4]{SongZou} and their properties in the abstract framework.
	\medbreak
	For convenience, we introduce the nonlinearity in logarithmic form and the associated auxiliary functions.	For $r>0$, we set
	\begin{equation}\label{geo:slope-variables}
		\begin{gathered}
			s(r)=\log r,\quad\xi(r)=-\log v,\quad k(r)=-  \frac{v'(r)}{v(r)}>0,\quad h(r)=\frac{k(r)}{r}>0,
			\\
			y(r)=rk(r)=r^2h(r)>0 ,\quad z(r)=-\frac{r h'(r)}{h(r)} ,\quad T(r)=N-y(r)-z(r),
		\end{gathered}
	\end{equation}
	and  write 
	\begin{equation}\label{geo:normalized-functions}
		\begin{aligned}
			\widehat F(\xi)&=\frac{g(Me^{-\xi})}{A},&
			\widehat P(\xi)&=\frac{P(Me^{-\xi})}{A}=-\widehat F_\xi,\\
			\widehat J(\xi)&=\frac{J(Me^{-\xi})}{A},&
			m(\xi)&=-\frac{\widehat P_\xi}{\widehat P}.
		\end{aligned}
	\end{equation}
	Hereafter, unless otherwise specified, functions of \(\xi\) appearing in the radial equations are evaluated at \(\xi=\xi(r)\).
	\begin{lemma}
		\label{lem:radial-identities}
		For every finite $\xi\ge0$, we have   
		\begin{equation}\label{b1}
			a_-\leq m\leq b, \quad \text{ and }\quad \widehat P_\xi<0.
		\end{equation}
		Moreover, for $r>0$,
		\begin{gather}
			rh'=r^2h^2+\widehat F-\eta-Nh,\qquad
			T=\frac{\widehat F-\eta}{h},
			\label{geo:h-equation}\\
			y_s=y(2-z),\qquad
			z_s=r^2\widehat P-zT-y(2-z),\qquad
			\xi_s=y,
			\label{geo:slope-system}
		\end{gather}
		where $\widehat F$, $\widehat P$ are evaluated at $\xi(r)$, and the subscript $s$ (resp. $\xi$) denotes differentiation with respect to $s$ (resp. $\xi$).

	\end{lemma}
	
	\begin{proof}
		Set $t=Me^{-\xi}$. Then from assumption (C2) we see that 	
		\[
		m(\xi)=\frac{tP'(t)}{P(t)} \in \mbr{a_-,b}.
		\]
		Since $a_->0$ and
		$\widehat P>0$, we also have $\widehat P_\xi=-m\widehat P<0$.   
		Using 
		\begin{equation}
			v'=-rhv, \quad \text{ and } \quad v''=(-h-rh'+r^2h^2)v,
		\end{equation}
		we  deduce from \eqref{geo:normalized-equation} that
		\[
		rh'=r^2h^2+\widehat F-\eta-Nh.
		\]
		Then using $z=-rh'/h$ and $y=r^2h$, we deduce
		$(\widehat F-\eta)/h=N-y-z=T$. This proves \eqref{geo:h-equation}.
		Since $\partial_s=r\partial_r$, we have
		\[
		\xi_s=-\frac{rv'}{v}=y,\qquad
		h_s=-zh,\qquad
		y_s=2r^2h+r^2h_s=y(2-z).
		\]
		Differentiating $T=(\widehat F-\eta)/h$ with respect to $s$ now yields
		\[
		T_s=\frac{\widehat F_\xi\xi_s}{h}-T\frac{h_s}{h}
		=-\frac{\widehat P\,y}{h}+zT
		=-r^2\widehat P+zT.
		\]
		It follows from $z=N-y-T$ that 
		\begin{equation}
			\begin{aligned}
				z_s=-y_s-T_s=-y(2-z)+r^2\widehat P-zT.
			\end{aligned}
		\end{equation}
		This completes the proof. 
	\end{proof}
	
	\begin{lemma}\label{lemmaTaylor}
		Let $h_0:=h(0)$. Then  
		\begin{equation}\label{eq:h0}
			h_0=-v''(0) =\frac{1-\eta}{N}>0, 
		\end{equation}
		and, as $r\to0^+$,
		\begin{equation} 	\label{geo:centre-expansion}
			\begin{aligned}
				h(r)
				&=h_0+\frac{h_0(2h_0-\widehat P(0))}{2(N+2)}r^2+O(r^4),
				\\
				y(r)&=h_0r^2+O(r^4),\qquad
				z(r)=\frac{\widehat P(0)-2h_0}{N+2}r^2+O(r^4),
		\end{aligned}	\end{equation}
		and 	\begin{equation}\label{s10}
			\begin{aligned}
				v(r)&=1-\frac{h_0}{2}r^2
				+\frac{h_0(Nh_0+\widehat P(0))}{8(N+2)}r^4+O(r^6),\\
				v'(r)&=-h_0r
				+\frac{h_0(Nh_0+\widehat P(0))}{2(N+2)}r^3+O(r^5).
		\end{aligned}	\end{equation}
	\end{lemma}
	\begin{proof}
		Since $v(0) = 1$, we have
		\begin{align*}
			h_0	 = - \lim_{r \to 0}\frac{v'(r)}{r} = -v''(0) > 0.
		\end{align*}
		Letting  $r\to0$ in \eqref{geo:normalized-equation}, we have 
		\begin{equation}\label{eqh01}
			h_0	=\frac{1-\eta}{N}.
		\end{equation}
		Set \begin{equation}
			P_0=\widehat P(0)=F '(1), \qquad \text{ and }\qquad L(t)=t(\eta-F (t)).
		\end{equation}  Then
		\[
		L(1)=-Nh_0,\qquad L'(1)=-Nh_0-P_0.
		\]	Integrating \eqref{geo:normalized-equation} from $0$ to $r$, we have 
		\begin{equation}\label{s9}
			v'(r)=r^{1-N}\int_0^r t^{N-1}L(v(t))\,dt.
		\end{equation}
		Since $v'(0)=0$ and $v$ is $C^2$, we have $v(r)=1+O(r^2)$.
		Hence, $L(v(r))=-Nh_0+O(r^2)$, and we see from \eqref{s9} that 
		\[
		v'(r)=-h_0r+O(r^3),\qquad
		v(r)=1-\frac{h_0}{2}r^2+O(r^4).
		\]
		Therefore, 
		\[
		L(v(r))
		=L(1)+L'(1)(v(r)-1)+O\bigl((v(r)-1)^2\bigr)
		=-Nh_0+\frac{h_0(Nh_0+P_0)}{2}r^2+O(r^4),
		\]
		which, together with \eqref{s9}, implies that 
		\begin{align*}
			v'(r)
			&=-h_0r+\frac{h_0(Nh_0+P_0)}{2(N+2)}r^3+O(r^5),
		\end{align*}
		and 
		\begin{equation}
			v(r)
			=1-\frac{h_0}{2}r^2
			+\frac{h_0(Nh_0+P_0)}{8(N+2)}r^4+O(r^6).
		\end{equation}
		This proves \eqref{s10}. 
		\medbreak
		To prove \eqref{geo:centre-expansion}, we recall that   $h=-v'/(rv)$ and 
		\begin{equation}
			\frac{1}{v(r)}=1+\tfrac12h_0r^2+O(r^4),
		\end{equation}
		then
		\[
		h(r)=h_0+h_2r^2+O(r^4),\qquad \text{ where } ~
		h_2=\frac{h_0^2}{2}-\frac{h_0(Nh_0+P_0)}{2(N+2)}
		=\frac{h_0(2h_0-P_0)}{2(N+2)}.
		\]
		It follows that $$y(r)=r^2h(r)=h_0r^2+O(r^4).$$
		Finally,  since $$F (v(r))=1-\tfrac12h_0P_0r^2+O(r^4)$$  and $1-\eta=Nh_0$, we  see from the relation \eqref{geo:h-equation} that 
		
		\[
		rh'(r)
		=\left(h_0^2-\frac{h_0P_0}{2}-Nh_2\right)r^2+O(r^4)
		=2h_2r^2+O(r^4).
		\]
		Then 
		\[
		z(r)=-\frac{rh'(r)}{h(r)}
		=-\frac{2h_2}{h_0}r^2+O(r^4)
		=\frac{P_0-2h_0}{N+2}r^2+O(r^4).
		\]
		This completes the proof.
	\end{proof} 
	\begin{lemma}\label{geo:curvature-monotonicity}
		For every $r>0$, we have
		\begin{equation}\label{geo:strict-slope-bounds}
			h'(r)<0,\qquad 0<z(r)<2,\qquad y_s(r)>r^2\widehat J(\xi(r)),
		\end{equation}
		where $\widehat J$ is defined in \eqref{geo:normalized-functions}.
	\end{lemma}
	\begin{proof}
		We first show that $h(r)\to0$ as $r\to\infty$. Indeed, since $k=-v'/v$, we deduce from \eqref{geo:normalized-equation} that 	\[
		k'=k^2-\frac{N-1}{r}k+\widehat F-\eta.
		\]	For any  fixed $R>0$, we may choose
		$M_0>\max\{4(N-1)/R,2\sqrt\eta\}$. 	Whenever $r\geq R$ and $k(r)\geq M_0$, we have
		\[
		\frac{N-1}{r}k\leq\frac14k^2,
		\qquad \eta\leq\frac14k^2.
		\]	Since $\widehat F\geq0$, it follows that $$k'\geq k^2/2.$$ 
		If there exists some $R_0>R$  such that $k(R_0)\geq M_0$, then $k(r)\geq  M_0$ for all $r\geq R_0$, and 
		\[
		0<\frac{1}{k(r)}
		\leq\frac{1}{k(R_0)}-\frac{r-R_0}{2}.
		\]
		However, at  $r=R_0+2/k(R_0)$ the right-hand side vanishes, whereas
		$k=-v'/v$ is finite and positive at every finite $r>0$. This is a contradiction.
		Thus $k$ is bounded on $[R,\infty)$, and $h=k/r\to0$ as $r\to \infty$.
		\medbreak
		We next prove that $h'<0$ for every $r>0$. Since $\xi'=rh$ and
		$\widehat F_\xi=-\widehat P$, differentiating \eqref{geo:h-equation} yields
		\begin{equation}\label{geo:h-second}
			h''=hQ+\left(2rh-\frac{N+1}{r}\right)h',
			\qquad Q=2h-\widehat P,\qquad
			Q'=2h'-rh\widehat P_\xi.
		\end{equation}
		Suppose that $(a,d)$ is a connected component of $\{r>0:h'(r)>0\}$.
		Its right endpoint is finite, since $h$ is positive and tends to zero
		at infinity.  We claim that 
		\begin{equation}\label{a1}
			Q(a) \geq 0.
		\end{equation}
		Indeed,  if $a>0$, then $h'(a)=0$, and the positivity of $h'$
		immediately to the right of $a$ gives $h''(a)\geq0$. Hence
		$h(a)Q(a)=h''(a)\geq0$, so $Q(a)\geq0$. If $a=0$, the expansion
		\eqref{geo:centre-expansion} implies
		\[
		h(r)-h_0=\frac{h_0Q(0)}{2(N+2)}r^2+O(r^4).
		\]
		Since $h$ is strictly increasing on $(0,d)$, we have $h(r)>h_0$ on $(0,d)$, which again implies $Q(0)\geq0$. Hence, \eqref{a1} holds.
		\medbreak
		By Lemma \ref{lem:radial-identities}, we have  $\widehat P_\xi<0$.   Then	we see from \eqref{geo:h-second} that $Q'>0$  on the interval $(a,d)$.   
		Thus $Q(d)>Q(a)\geq 0$. Then from \eqref{geo:h-second}, we obtain $h''(d)=h(d)Q(d)>0$. However, we deduce from  $h'(d)=0$ and
		$h'>0$ in  $(a,d)$ that $h''(d)\leq0$. This is a
		contradiction. Hence, we  prove  that $h'\leq0$ on $(0,\infty)$.
		\medbreak
		Assume that there exists some $r_0>0$ such that $h'(r_0)=0$. Then $h'$ has a local maximum at
		$r_0$. Consequently, 
		\begin{equation}
			h''(r_0)=0, \quad \text{ and }\quad h'''(r_0)\leq0.
		\end{equation}
		It follows from  \eqref{geo:h-second}  that  $Q(r_0)=0$ and
		\[
		Q'(r_0)=-r_0h(r_0)\widehat P_\xi(\xi(r_0))>0.
		\]
		Differentiating \eqref{geo:h-second} at $r_0$ and using
		$h'(r_0)=h''(r_0)=Q(r_0)=0$, we obtain
		\[
		h'''(r_0)=h(r_0)Q'(r_0)>0,
		\]
		which is   a contradiction. Hence $h'(r)<0$ for every $r>0$.
		\medbreak
		We now prove $ y_s>r^2\widehat J>0$ for every $r>0$.  Substituting $v'/v=-y/r$ into  \eqref{defiPohozaev} we obtain
		\[
		\frac{\mathcal P(r)}{r^{N-2}v^2}
		=y^2-(N-2)y
		+r^2\left[-\eta+\frac{2}{v^2}\int_0^v tF (t)\,dt\right].
		\]
		Since $y=r^2h$, we deduce from  \eqref{geo:h-equation}  that 
		\[
		y_s=y^2-(N-2)y+r^2(\widehat F-\eta).
		\]
		Moreover, we have 
		\begin{equation}
			\begin{aligned}
				\widehat J&=\frac{J(Mv)}{A}=\frac{1}{A}\sbr{Mv}^{-2}\int_0^{Mv} tP(t)\,dt \\&=\frac{1}{A}\sbr{Mv}^{-2}\int_0^{Mv} t^2g'(t)\,dt =\frac{1}{v^2}\int_0^v t^2F'(t)\,dt\\
				&=F(v)-\frac{2}{v^2}\int_0^v tF(t)\,dt\\
				&=\frac{2}{v^2}\int_0^v t\bigl[F (v)-F (t)\bigr]\,dt.
			\end{aligned}
		\end{equation}
		Since $F'(t)=\frac{M}{A}g'(Mt)>0$, then  $F$ is strictly increasing, from which we infer that 
		$$\widehat J>0, \qquad \text{ for every}~~ r>0.$$
		It follows from \eqref{defiPohozaev} that 
		\begin{equation}\label{geo:pohozaev-slope}
			\mathcal P(r)=r^{N-2}v^2\bigl(y_s-r^2\widehat J\bigr).
			\qquad
		\end{equation}
		Then by Proposition \ref{Prop:P}, we deduce that 
		\begin{equation}
			y_s>r^2\widehat J>0
		\end{equation}
		for every $r>0$.
		\medbreak
		Finally, we prove that $0<z<2$ for  every $r>0$.  Since $y>0$ and $y_s=y(2-z)>0$, we have
		$z<2$.  On the other hand, we see from  $z=-rh'/h$ and $h'<0$ that  $z>0$. The proof is completed.
	\end{proof}
	
	\subsection{A uniform bubble bound, peak estimates, and compactness}
	\begin{proposition} \label{geo:bubble-proposition}
        	Let $N\geq 3 $.	For every $r>0$, 
		\begin{equation}\label{geo:bubble-bound}
			v(r)<\left(1+\frac{h_0r^2}{N-2}\right)^{-\tau}
			\leq\left(1+\frac{a_-}{2(a_-+2)(N-2)}r^2\right)^{-\tau}.
		\end{equation}
	\end{proposition} 
	
	\begin{proof}
		Set $	R:=y/\tau-z$. We first claim that 
		\begin{equation}\label{geo:R-positive}
			R(r)>0\qquad \text{ for every } r>0 .
		\end{equation}
		Since $z_s=r^2\widehat P-zT-y_s$, we have
		\[
		R_s=\left(1+\frac1\tau\right)y_s-r^2\widehat P+zT.
		\]
		Using $T=N-y-z$, $N=2(\tau+1)$, and $y_s=y(2-z)$, we obtain
		\[
		\begin{aligned}
			zT+(N-z)R
			&=z(N-y-z)+(N-z)\left(\frac{y}{\tau}-z\right)\\
			&=\frac{y}{\tau}\bigl[N-(\tau+1)z\bigr]
			=\left(1+\frac1\tau\right)y_s.
		\end{aligned}
		\]
		Therefore, using $b=2/\tau$, we obtain	\[
		R_s+(N-z)R=(b+2)y_s-r^2\widehat P>0,
		\]
		where the inequality follows from   \eqref{geo:strict-slope-bounds} and \eqref{s3}, which imply
		\begin{equation}
			y_s>r^2\widehat J, \quad \text{ and } \quad (b+2)\widehat J>\widehat P.
		\end{equation}
		Note that $R_s=rR'$ and
		$z=-rh'/h$, so
		\[
		\frac{(r^Nh)'}{r^Nh}=\frac{N}{r}+\frac{h'}h=\frac{N-z}{r}.
		\]
		Consequently,
		\begin{equation}\label{geo:R-factor}
			(r^NhR)'
			=r^{N-1}h\bigl[R_s+(N-z)R\bigr]>0.
		\end{equation}
		By \eqref{geo:centre-expansion}, we have $h(r)\to h_0$ and
		$R(r)=O(r^2)$ as $r\to 0^+$. Thus $r^NhR\to0$  as $r\to 0^+$.
		Since $r^NhR$ is strictly increasing and $h>0$, we conclude that
		$R(r)>0$ for every $r>0$. The claim \eqref{geo:R-positive} is true.
		\medbreak
		
		It follows that $z<y/\tau=r^2h/\tau$, and hence
		\[
		\left(\frac1h\right)'=\frac{z}{rh}<\frac r\tau.
		\]
		Integrating from $0$ to $r$, we obtain
		\[
		\frac1{h(r)}<\frac1{h_0}+\frac{r^2}{2\tau},
		\qquad
		h(r)>\frac{h_0}{1+h_0r^2/(2\tau)}.
		\]
		Since $\xi=-\log v$, $\xi'=rh$, and $v(0)=1$,  we have 
		\[
		-\log v(r)
		=\int_0^r t h(t)\,dt
		>\int_0^r\frac{h_0t}{1+h_0t^2/(2\tau)}\,dt
		=\tau\log\left(1+\frac{h_0r^2}{2\tau}\right),
		\]
		which, together with $2\tau=N-2$, implies   
		\[
		v(r)<\left(1+\frac{h_0r^2}{N-2}\right)^{-\tau}
		\qquad \text{ for }~~r>0 .
		\]
		By Lemma \ref{lemmaTaylor},  relations \eqref{q1} and \eqref{s5}, we have 
		\[
		h_0=\frac{1-\eta}{N}>
		\frac{1-\kappa_-}{N}=\frac{a_-}{2(a_-+2)}.
		\]
		Therefore, \begin{equation} 
			v(r)<\left(1+\frac{h_0r^2}{N-2}\right)^{-\tau}
			\leq\left(1+\frac{a_-}{2(a_-+2)(N-2)}r^2\right)^{-\tau}.
		\end{equation}
		This completes the proof. 
	\end{proof}

	%As a direct consequence of Proposition \ref{geo:bubble-proposition}, we obtain the following estimate for  $u$.
	%\begin{corollary}
	%For every $r>0$, we have  \begin{equation}\label{geo:physical-bubble}
		%	\frac{u(r)}M\leq
		%	\left(1+\frac{g(M)-\lambda}{N(N-2)}r^2\right)^{-\tau}.
		%\end{equation}
		%\end{corollary}
		Set
		\[
		W_*(r):=(1+c_0r^2)^{-\tau}, \quad \text{ with }\quad c_0:=\frac{a_-}{2(a_-+2)(N-2)}.\]
	For $N\ge5$, we have
		\begin{equation}
			C_2:=\int_{\mathbb R^N}W_*(|x|)^2\,dx <\infty,
		\end{equation}
 which depends only on $N$ and $a_-$.
		
		\medbreak
		We next establish an important estimate that relates the peak \(M=u(0)\) to the frequency \(\lambda\).
		\begin{lemma}\label{lemma estimate}	Let $N\geq 5$. We have 
			\begin{equation}\label{geo:height-bound}
				c_*K(M/2)\leq\lambda<K(M),
				\qquad \text{ where} \quad c_*:=\frac{|B_{\sqrt N}|}{4C_2}>0.
			\end{equation}	 
			
		\end{lemma}
		
		\begin{proof}
			Since $0<v\leq1$ and $F$ is increasing with $F(1)=1$, then   
			\[
			(r^{N-1}v'(r))'\geq-r^{N-1},
			\]
			from which we deduce
			\begin{equation} \label{geo:lower-bound}
				v'(r)\geq-\frac rN, \qquad \text{ and }\qquad v(r)\geq1-\frac{r^2}{2N}, \quad \text{ for every } ~r>0.
			\end{equation}
			In particular $v\geq1/2$ on $B_{\sqrt N}$, and we infer from  Lemma \ref{geo:structural-lemma} that 
			\begin{equation}
				K(Mv)\geq K(M/2)  \quad \text{ on } B_{\sqrt N}.
			\end{equation}
			Therefore, we have   
			\[
			\int_{\mathbb R^N}v^2K(Mv)\,dx
			\geq\int_{B_{\sqrt N}}v^2K(Mv)\,dx
			\geq\frac{|B_{\sqrt N}|}{4}K(M/2).
			\]
			Then it follows from the relation \eqref{geo:pohozaev-average} and Proposition \ref{geo:bubble-proposition} that 
			\begin{equation}
				\lambda\geq \frac{|B_{\sqrt N}|}{4C_2}K(M/2) =	c_*K(M/2) .
			\end{equation} 
			The  upper bound  in \eqref{geo:height-bound}  follows directly from \eqref{q11}. This completes the proof.
		\end{proof}
		As a direct consequence of Lemma \ref{lemma estimate}, we have the following result.
		\begin{corollary}	Let $N\geq 5$. For any sequence of   positive solutions
			$(\lambda_n,u_n)$ satisfying
			\begin{equation} 
				-\Delta u_n+\lambda_n u_n=u_n g(u_n)\quad\text{in }\R^N,  \quad 
				u_n(0)=\max_{\mathbb R^N}u_n,
			\end{equation}  
			with $u_n\in H^1(\mathbb R^N)$ and
			$\lambda_n\to0^+$, the corresponding peaks
			$M_n=u_n(0)$ satisfy $M_n\to0$.
		\end{corollary}
		At the end of this subsection, we prove the following compactness result.
		
		\begin{lemma}	\label{geo:normalized-compactness}
		Let $N\ge5$, and let            $v_n $ be a sequence of positive radial solutions
			\begin{equation}\label{q3}
				-\Delta v_n+\eta_n v_n=v_nF_n(v_n),	\quad v_n\in H^1_{\rad}(\R^N),
				\quad v_n(0)=1, 
			\end{equation}
			where $\eta_n>0$, $M_n>0$, and                    $F_n(t)=g(M_nt)/g(M_n)$. Then, up to a subsequence,
			\[
			v_n\to v_\infty
			\quad\text{strongly in }H^1(\mathbb R^N)
			\text{ and in }C^2_{\mathrm{loc}}(\mathbb R^N),
			\]
			where $v_\infty$ is   positive and  radial with
			$v_\infty(0)=1$. 
			
			Moreover, suppose that
			\[
			u_n(x)=M_nv_n(\sqrt{A_n}\,x),
			\]
			where $M_n$ and $A_n=g(M_n)$ remain in compact subintervals of
			$(0,\infty)$. Then the sequence $(u_n)$ is strongly precompact in
			$H^1(\mathbb R^N)$.  
		\end{lemma}
		
		\begin{proof}
			We first establish uniform bounds for $F_n$.  Since 
			$a_-g\leq P\leq bg$, we obtain
			\[
			0\leq F_n(t)\leq t^{a_-}\leq 1,
			\qquad
			0<F_n'(t)\leq bt^{a_--1},
			\qquad 0<t\leq1.
			\]
			Then $(F_n)$ is uniformly
			bounded and equicontinuous on $[0,1]$. By the
			Arzel\`a--Ascoli theorem, after passing to a subsequence, there holds
			\begin{equation}\label{oii1}
				F_n\to F_\infty
				\quad\text{uniformly on }[0,1].
			\end{equation} 
			Since $0<\eta_n<\kappa_-<1$, we may also assume that
			$$\eta_n\to\eta_\infty\in[0,\kappa_-].$$	 
			By \eqref{geo:bubble-bound}, we have
			\begin{equation}
				0<v_n(x)\leq W_*( |x| ),
			\end{equation}
			which implies that 
			\begin{equation}\label{geo:uniform-H1}
				\int_{\RN}|\nabla v_n|^2\,dx+\eta_n\int_{\RN} v_n^2\,dx
				=\int_{\RN} v_n^2F_n(v_n)\,dx\leq\int_{\RN} v_n^2\,dx\leq C_2.
			\end{equation}
			That is, $ \sup_n\|v_n\|_{H^1}<\infty$.  
			Thus, up to a subsequence, we may assume that 
			\begin{equation}
				v_n\rightharpoonup v_\infty, \quad \text{ weakly in  } ~~H^1.
			\end{equation}
			Since
			\[
			0\leq F_n(t)+tF_n'(t)\leq1+b, \qquad \text{ for }
			 0< t\leq1 ,
			\]
			the functions $t\mapsto tF_n(t)$ are uniformly
			Lipschitz on $[0,1]$.  Since  $0<v_n\leq1$ and $(\eta_n)$ is bounded,
			the right-hand sides of
			\[
			-\Delta v_n=v_nF_n(v_n)-\eta_n v_n
			\]
			are uniformly bounded.   By standard elliptic
			$W^{2,p}$ estimates, Sobolev embedding, and
			Schauder estimates,  the sequence $(v_n)$ is uniformly bounded
			in $C^{2,\gamma}_{\mathrm{loc}}(\mathbb R^N)$
			for every $0<\gamma<1$. Consequently, up to a subsequence,
			\[
			v_n\to v_\infty
			\quad\text{in }C^2_{\mathrm{loc}}(\mathbb R^N),
			\]
			and $v_\infty$ satisfies
			\begin{equation}\label{q2}
				-\Delta v_\infty+\eta_\infty v_\infty
				=v_\infty F_\infty(v_\infty),
				\qquad v_\infty(0)=1.
			\end{equation}
			In particular, $v_\infty$ is nontrivial and
			nonnegative. By the strong maximum principle, we have  
			$v_\infty>0$.
			\medbreak
			It remains to prove strong $H^1$ convergence.
			Since $0<v_n\leq W_*$ and $W_*\in L^2(\mathbb R^N)$, by  dominated
			convergence theorem, we obtain
			\[
			v_n\to v_\infty
			\quad\text{strongly in }L^t(\mathbb R^N)
			\quad\text{for every finite }t\geq2.
			\]
			Therefore,  we infer  from \eqref{oii1} and $0\leq F_n\leq 1$ that 
			\[
			\int_{\RN} v_n^2F_n(v_n) \,dx
			\to
			\int_{\RN} v_\infty^2F_\infty(v_\infty)\,dx.
			\]
			It follows from \eqref{q2} that
			\[
			\int_{\RN}|\nabla v_\infty|^2\,dx
			+\eta_\infty\int_{\RN} v_\infty^2\,dx
			=\int_{\RN} v_\infty^2F_\infty(v_\infty)\,dx.
			\]
			On the other hand,  we see from \eqref{q3} that 
			\[
			\int_{\RN}|\nabla v_n|^2\,dx+\eta_n\int_{\RN} v_n^2\,dx
			=\int_{\RN} v_n^2F_n(v_n)\,dx.
			\]
			Passing to the limit, we obtain
			\[
			\int_{\RN}|\nabla v_n|^2\,dx
			\to
			\int_{\RN}|\nabla v_\infty|^2\,dx.
			\]
			Together with weak $H^1$ convergence and strong
			$L^2$ convergence, this proves
			\[
			v_n\to v_\infty
			\quad\text{strongly in }H^1(\mathbb R^N).
			\]
			
			Finally, suppose that $M_n$ and $A_n$ remain in
			compact subintervals of $(0,\infty)$.  Up to a subsequence, we may assume that 
			$M_n\to M_\infty>0$ and $A_n\to A_\infty>0$. Then we deduce from the strong convergence of $v_n$  that 
			\[
			u_n(\cdot)=M_nv_n(\sqrt{A_n}\,\cdot)\to
			M_\infty v_\infty(\sqrt{A_\infty}\,\cdot)
			\quad\text{strongly in }H^1(\mathbb R^N).
			\]
			This completes the proof.
		\end{proof}
 
		\begin{corollary} 
			\label{geo:peak-properness}
	Let  $N\geq 5$.			Suppose that $K(\infty)=\infty$, and let $I$ be
			a compact interval in $(0,\infty)$. 
			For any sequence of   positive solutions
			$(\lambda_n,u_n)$ satisfying
			\begin{equation} 
				-\Delta u_n+\lambda_n u_n=u_n g(u_n)\quad\text{in }\R^N,  \quad 
				u_n(0)=\max_{\mathbb R^N}u_n,
			\end{equation}  
			with $\lambda_n\in I$ and $u_n\in H^1(\R^N)$,  there exist  $\lambda_\infty\in I$,
			and a   positive solution $u_\infty$ such that, up to a subsequence,
			\[
			\lambda_n\to\lambda_\infty,\qquad
			u_n\to u_\infty
			\quad\text{strongly in }H^1(\mathbb R^N),
			\]
			where
			\[
			-\Delta u_\infty+\lambda_\infty u_\infty
			=u_\infty g(u_\infty) ,\quad 
			u_\infty(0)=\max_{\mathbb R^N}u_\infty.
			\]

		\end{corollary}
		
		\begin{proof}
			By \eqref{geo:height-bound}, we have
			\[
			c_*K(M_n/2)\leq\lambda_n<K(M_n).
			\]
			Since $K$ is strictly increasing, $K(0)=0$,
			and $K(\infty)=\infty$, it follows that
			\[
			K^{-1}(\mu_1)<M_n
			\leq 2K^{-1}(\mu_2/c_*),
			\]
			where $I=[\mu_1,\mu_2]$.
			Thus $(M_n)$ and $(g(M_n))$ are bounded
			above and away from zero. The conclusion
			now follows from Lemma~\ref{geo:normalized-compactness}. This completes the proof.
		\end{proof}

		\section{Morse index and nondegeneracy}
		\label{sc:spectral-section}Throughout this section, we assume $N\ge5$   unless otherwise specified.  We now restrict our attention to equation \eqref{geo:original-equation} with  specific  nonlinearity 
		\begin{equation}\label{s31}
			g(t)=\sum_{j=1}^l c_jt^{\alpha_j},
			\qquad c_j>0,\quad 0<\alpha_j\leq b,
		\end{equation}
		with at least one $\alpha_j<b$,	 including the case where all
		exponents are strictly subcritical. Then $g$ satisfies   assumptions (C1)--(C3). 
		This generality is useful for the limiting problems
		arising from peak normalization \eqref{geo:normalized-equation}. Indeed, for the
		critical power sum with $\alpha_l=b$ and $\alpha_1=\min_{j} \alpha_j$, the normalized
		nonlinearity
		\[
		F_M(t)=\frac{g(Mt)}{g(M)}
		=\frac{\sum_{j=1}^l c_jM^{\alpha_j}t^{\alpha_j}}
		{\sum_{j=1}^l c_jM^{\alpha_j}}
		\]
		satisfies
		\[
		F_M(t)\to
		\begin{cases}
			t^{\alpha_1}, & M\to0,\\
			t^b, & M\to\infty,
		\end{cases}
		\]
		uniformly for $t\in[0,1]$. 
		Thus the limiting nonlinearity may be either
		purely subcritical or purely critical, even though
		the original equation contains a critical power.
\medbreak

  For the finite positive power sum \eqref{s31}, the upper
bound in \eqref{b1} is strict.
Indeed, for every finite
$\xi\ge0$, set $t=Me^{-\xi}>0$. Since
\[
P(t)=\sum_{j=1}^l c_j\alpha_j t^{\alpha_j},
\qquad
tP'(t)=\sum_{j=1}^l c_j\alpha_j^2 t^{\alpha_j},
\]
we obtain
\begin{equation}\label{sc:strict-upper-slope}
b-m(\xi)
=
\frac{\displaystyle
\sum_{j=1}^l c_j\alpha_j(b-\alpha_j)t^{\alpha_j}}
{\displaystyle
\sum_{j=1}^l c_j\alpha_j t^{\alpha_j}}
>0.
\end{equation}
The strict inequality follows from $c_j>0$, $\alpha_j>0$,
$\alpha_j\le b$, and the presence of at least one exponent
$\alpha_j<b$.

\medbreak

		Define
		\begin{equation}\label{geo:G-definition}
			X:=r^2\widehat P,\qquad G:=X-2zT=r^2\widehat P-2z(N-y-z).
		\end{equation}
		
		\begin{lemma}
			We have \begin{equation}\label{geo:XT-system}
				T_s=-X+zT,\qquad X_s=X(2-my).
			\end{equation}
		\end{lemma}
		
		\begin{proof}
			Since $	T=\frac{\widehat F-\eta}{h}$, $	\widehat F_\xi=-\widehat P$, $	\xi_s=y$ and $ h_s=-zh$, we have 
			\begin{equation}
				\begin{aligned}
					T_s
					&=\frac{\widehat F_\xi\xi_s}{h}
					-\frac{\widehat F-\eta}{h^2}h_s=-\frac{\widehat P y}{h}+zT=
					-	r^2\widehat P+zT=-X+zT,
				\end{aligned}
			\end{equation}
			and 
			\begin{equation}
				\begin{aligned}
					X_s=2r^2\widehat P+r^2\widehat P_\xi\xi_s=2X-mXy=X(2-my).
				\end{aligned}
			\end{equation}
			This completes the proof.
		\end{proof}
		We first show that   $G $ is positive near the origin.
		\begin{lemma} \label{lem:postivesmall}
			We have  
			\begin{equation} \label{h8}
				G(r)>0, \quad \text{ for  sufficiently
					small } r>0.
			\end{equation}

		\end{lemma}
		
		\begin{proof}
			By \eqref{geo:centre-expansion}, we have 
			\begin{equation}
				\begin{aligned}
					G(r)&=r^2\widehat P(r)-2z(r)(N-y(r)-z(r))\\
					&=r^2\widehat P(0)
					-2\left[
					\frac{\widehat P(0)-2h_0}{N+2}r^2
					\right]N+O(r^4)\\
					&=\frac{4Nh_0-(N-2)\widehat P(0)}{N+2}r^2
					+O(r^4).
				\end{aligned}
			\end{equation}
			Since 	
			\begin{equation}
				Nh_0=1-\eta, \quad 	A=g(M),\quad
				\eta=\frac{\lambda}{g(M)},\quad
				\widehat P(0)=\frac{P(M)}{g(M)}, \quad 
				\tau=\frac{N-2}{2} ,
			\end{equation}
			we infer that 
			\begin{equation}
				\begin{aligned}
					&G_0:=\frac{4Nh_0-(N-2)\widehat P(0)}{N+2}=\frac4{(N+2)g(M)}
					\left[g(M)-\frac\tau2P(M)-\lambda\right].
				\end{aligned}
			\end{equation}
			By   \eqref{s3} and \eqref{geo:height-bound},  
			\[
			\begin{aligned}
				\lambda&<	K(M)
				=g(M)-\frac N2J(M)\\
				&<g(M)-\frac{N}{2(b+2)}P(M)\\&=g(M)-\frac{\tau}{2}P(M),
			\end{aligned}
			\]
			from which we deduce that $G_0>0$.	Hence, $G(r)>0$ for all sufficiently small $r>0$. 
		\end{proof}

		In this section, we first establish the positivity of  $G$ in Subsection \ref{Subsection G} and then use it to prove the Morse index and nondegeneracy of positive solutions in Subsection \ref{Subsection Morse}.
		\subsection{Positivity of the auxiliary function $G$}\label{Subsection G}
		We begin by analyzing the local structure of \(G\) at a possible first zero.
		\begin{lemma}\label{lem firstzero}
			If $r_*>0$ is the first zero of $G$, then we have
			\begin{equation}\label{eq:firstzero1}
				X=2zT,\qquad T>0,\qquad
				G_s=2TD\le0,\qquad	y>\frac{N-2}{2}z,\qquad mz>2,\qquad  \text{ at } r=r_*,
			\end{equation}
			where
			\begin{equation}\label{eq:D}
				D:=y(2-mz)+z(2z-N+2).
			\end{equation}
		\end{lemma}
		\begin{proof}
			
			Let $r=r_*>0$  be the first zero of $G$. Then $G(r_*)=0$ and $G_r(r_*)\leq 0$,  from which we obtain
			\begin{equation}\label{b2}
				X(r_*)=2z(r_*)T(r_*),  \qquad \text{ and }  \qquad G_s(r_*)=r_*G_r(r_*)\leq 0  .
			\end{equation}
			The first identity  and 	\eqref{geo:strict-slope-bounds} then imply that    $T(r_*)>0$.  
			Differentiating \eqref{geo:G-definition} and using
			\eqref{geo:slope-system} and \eqref{geo:XT-system} yields   
			\begin{align}
				G_s&=X(2-my)-2z_sT-2zT_s\notag\\
				&=2T\left\{(y-\tau z)(2-mz)+z^2(2-\tau m)\right\}\\
				&=2TD\qquad  \text{ at } r=r_*.
				\label{geo:G-zero-derivative}
			\end{align}
			From \eqref{s3}, \eqref{geo:slope-system}  and \eqref{geo:strict-slope-bounds}, we  obtain 
			\begin{equation}
				\begin{aligned}
					y(2-z)&=y_s>r_*^2\widehat{J} >\frac{1}{b+2}r_*^2\widehat{P}=\frac{1}{b+2}X =\frac{2}{b+2}zT\\&
					=\frac{N-2}{N}z(N-y-z),\qquad  \text{ at } r=r_*,
				\end{aligned}
			\end{equation}
			which implies that 
			\[
			2y(N-z)>(N-2)z(N-z)\qquad  \text{ at } r=r_*.
			\]
			Since $z<2<N$, this proves  \[
			y>\frac{N-2}{2}z\qquad  \text{ at } r=r_*.
			\]  Finally, suppose to the contrary that  $mz\le2$ at $r=r_*$. Then  
			\begin{align*}
				D&\ge\frac{N-2}{2}z(2-mz)+z(2z-N+2)\\
				&=\left(2-\frac{N-2}{2}m\right)z^2>0,\qquad  \text{ at } r=r_*.
			\end{align*}
			Here, we use the fact that   $m<b=4/(N-2)$ from \eqref{sc:strict-upper-slope}. Hence, we deduce from  $T(r_*)>0$ that  
			\begin{equation}
				G_s(r_*)=2T(r_*)D(r_*)>0,
			\end{equation}
			which contradicts \eqref{b2}. Hence,  $mz>2$ at $r=r_*$. This completes the proof.	
		\end{proof}
		
		With Lemma \ref{lem firstzero} at hand, we first treat the case \(N\ge6\).
		\begin{proposition}\label{propcase6}
			Let  $N\geq6$. Then $G(r)>0$ for every $r>0$.
		\end{proposition}
		\begin{proof}
			Suppose, for contradiction, that \(G\) has a first zero $r_*>0$. Then we deduce from Lemma \ref{lem firstzero}  that 
			\begin{equation}
				m(r_*)z(r_*)>2.
			\end{equation}
			However, from \eqref{b1} and \eqref{geo:strict-slope-bounds} we infer that 
			\begin{equation}
				mz<\frac{8}{N-2}\le2, \qquad \text{ for every }  r>0,
			\end{equation}
			which is impossible.  Hence, $G(r)>0$ for every $r>0$. 
		\end{proof}
		\vskip 0.12in
		It remains to consider the more delicate case $N=5$,
		where
		\[
		\tau=\frac32,\qquad b=\frac43.
		\]
		We shall prove the following result.
		
		\begin{proposition}\label{propcase5}
			Let  $N=5$. Then $G(r)>0$ for every $r>0$.
		\end{proposition}
		
		The proof requires several auxiliary estimates. For $j=1,\ldots,l$, set 
		\begin{equation}\label{ui1}
			W_j(\xi):=\omega_je^{-\alpha_j\xi},\qquad \text{with}\quad 
			\omega_j:=\frac{ c_jM^{\alpha_j}}{\sum_{j=1}^{l}c_jM^{\alpha_j}}>0.
		\end{equation}
		Then
		\[
		\widehat F(\xi)=\sum_{j=1}^{l}W_j(\xi),  \qquad  \sum_{j=1}^{l}\omega_j=1,
		\]
		and 
		\begin{equation}\label{geo:five-mixture-functions}
			\widehat P(\xi)=\sum_{j=1}^{l}\alpha_jW_j(\xi),\qquad
			\widehat J(\xi)=\sum_{j=1}^{l}\frac{\alpha_j}{\alpha_j+2}W_j(\xi),
			\qquad m(\xi)=\frac{\sum_{j=1}^{l}\alpha_j^2W_j(\xi)}{\sum_{j=1}^{l}\alpha_j W_j(\xi)}.	 
		\end{equation} 
	Combining \eqref{b1} with \eqref{sc:strict-upper-slope},
we obtain
\begin{equation}\label{bz1}
a_-\le m(\xi)<b
\qquad\text{for every finite }\xi\ge0.
\end{equation} Moreover, set 
		\begin{equation}
			M_j:=\frac{\int_{\R^5} v^{\alpha_j+2}\,dx  }{\int_{\R^5} v^2\,dx }\in(0,1).
		\end{equation}
		Then 
		\begin{equation}\label{geo:five-moments}
			\lambda=\frac{\int_{\R^5} v^2K(Mv)\,dx}{\int_{\R^5} v^2\,dx}=\sum_{j=1}^{l}
			\kappa_jc_jM^{\alpha_j}M_j , \qquad 
			\eta=\frac{\lambda}{A}=\sum_{j=1}^{l}\kappa_j\omega_jM_j,
		\end{equation}
		where 
		\begin{equation}\label{kappj}
			\kappa_j=\frac5{\alpha_j+2}-\frac32
			=\frac{3(b-\alpha_j)}{2(\alpha_j+2)}.
		\end{equation}
		
		\begin{lemma}\label{lem:Rpositive}
			Let  $N=5$.	We have  
			\begin{equation}
				R(r):=\frac23y(r)-z(r)>0, \quad \text{ for every }~~~r>0.
			\end{equation}
			
		\end{lemma}
		\begin{proof}
			By \eqref{geo:centre-expansion}, we have 
			\begin{equation}\label{ui3}
				R(r)=\frac{20h_0-3\widehat P(0)}{21}r^2+O(r^4).
			\end{equation}
			By \eqref{eq:h0}, we have $h_0=(1-\eta)/5$.   Then it follows from \eqref{geo:five-mixture-functions}, \eqref{geo:five-moments} and \eqref{kappj} that 
			\begin{equation}\label{geo:five-centre}
				20h_0-3\widehat P(0)
				=3\sum_{j=1}^{l}(b-\alpha_j)\omega_j
				\left(1-\frac{2M_j}{\alpha_j+2}\right)>0,
			\end{equation}
			since
			\[
			0<\alpha_j\le b,\qquad \omega_j>0, \qquad
			0<\frac{2M_j}{\alpha_j+2}
			<\frac2{\alpha_j+2}<1. 
			\]
			Thus $R(r)>0$ for sufficiently small $r>0$.
			\medbreak
			Suppose that there  exists a first zero $r_1$   of $R$. Then 
			\begin{equation}
				R(r_1)=0   \qquad \text{ and } \qquad R_s(r_1)=r_1R_r(r_1)\leq 0.
			\end{equation}
			Therefore, we have $z=2y/3$  at $r=r_1$,  which together with  $0<z<2$ implies that  $0<y<3$ at $r=r_1$. Hence
			\begin{equation}\label{q22}
				y_s=y(2-z)=\frac23y(3-y)>0,\qquad T=5-y-z=5-\frac53y>0, \qquad  \text{ at } r=r_1.
			\end{equation}
			By \eqref{s3}, \eqref{geo:strict-slope-bounds} and \eqref{q22}, we have   
			\[
			r_1^2\widehat P<\frac{10}{3}	r_1^2\widehat J<\frac{10}{3}y_s=\frac{20}{9}y(3-y) \qquad  \text{ at } r=r_1.
			\]
			On the other hand,  we see from \eqref{geo:slope-system} that 
			\begin{equation}\label{s12}
				R_s=\frac23y_s-z_s=\frac53y(2-z)-r_1^2\widehat P+zT
				=\frac{20}{9}y(3-y)-r_1^2 \widehat P>0, \qquad  \text{ at } r=r_1.		
			\end{equation}
			This contradicts $R_s(r_1)\le0$. This completes the proof.
		\end{proof}
		Set
		\begin{equation}\label{eq:W}
			W_0(r)=\left(1+\frac{h_0r^2}{3}\right)^{-3/2}.
		\end{equation}
		Then 	$	W_0\in L^2(\R^5) $ and  satisfies	
		\begin{equation}
			-\Delta W_0=5h_0W_0^{7/3}.
		\end{equation}
		Moreover, we have 
		\begin{align} \label{def:W_0(r)}
			W_0(r) =     1 - \frac{h_0}{2}r^2 + O(r^4) =v(r)+ O(r^4) .
		\end{align}
		We next use the strict positivity of $R$  in Lemma \ref{lem:Rpositive} to compare the normalized moments of $v$ and $W_0$.
		
		\begin{lemma}	\label{geo:five-moment-lemma}
			Let  $N=5$.                        	For every $\kappa>2$,
			\begin{equation}\label{eq:momentcomparison}
				\frac{\int_{\R^5}v^\kappa\dd x}{\int_{\R^5}v^2\dd x}
				>
				\frac{\int_{\R^5}W_0^\kappa\dd x}{\int_{\R^5}W_0^2\dd x}.
			\end{equation}
			Moreover,
			\begin{equation}\label{eq:meanxi}
				\bar\xi_0:=\frac{\int_{\R^5}W_0^2(-\log W_0)\dd x}
				{\int_{\R^5}W_0^2\dd x}
				=\frac94+3\log2.
			\end{equation}
		\end{lemma}
		\begin{proof}
			By  Lemma~\ref{lem:Rpositive}, we have 
			\[
			y_\xi=(r^2h)_\xi= 2-z>2-\frac23y.
			\]			
			Then by a direct calculation, we obtain 
			\begin{equation}
				y(\xi)>y_0(\xi):=3(1-e^{-2\xi/3}) , \qquad \text{ for every } \xi >0.
			\end{equation}
			The functions $v$ and $W_0$ are radially symmetric and strictly decreasing,
			with $v(0)=W_0(0)=1$ and $W_0(r), v(r)\to0$ as $r\to\infty$.
			Hence, for each $\xi>0$, there exists   $r(\xi)>0$ and $r_0(\xi)>0$ such that
			\begin{equation}\label{defirr0}
				v(r(\xi))= W_0(r_0(\xi))=e^{-\xi}. 
			\end{equation}
			Then
			\begin{equation}\label{ss3}
				\frac{\dd}{\dd\xi}\log\frac{r(\xi)}{r_0(\xi)}
				=\frac1{y(\xi)}-\frac1{y_0(\xi)}<0.
			\end{equation}
			Moreover,   	\[
			r(\xi)\to0,
			\qquad
			r_0(\xi)\to0
			\qquad\text{as }\xi\to0^+.
			\]
			Now we claim that 
			\begin{equation}\label{s1}
				r(\xi) \sim  \sbr{ \frac{2\xi}{h_0}} ^{1/2},  \qquad  r_0(\xi) \sim \sbr{ \frac{2\xi}{h_0}}^{1/2},  \qquad \text{ as } \xi \to0^+.
			\end{equation}
			Indeed, by \eqref{defirr0} and Taylor expansion, we have 
			\begin{equation}
				\begin{aligned}
					r_0(\xi)& =
					\left[\frac{3}{h_0}\left(e^{2\xi/3}-1\right)\right]^{1/2}\\
					&=	\left(\frac{2\xi}{h_0}\right)^{1/2} 
					\bigl(1+O(\xi)\bigr),	 
				\end{aligned}
			\end{equation}
			and hence
			\[
			r_0(\xi)\sim\left(\frac{2\xi}{h_0}\right)^{1/2}
			\qquad\text{as }\xi\to0^+.
			\]
			To prove the first relation in \eqref{s1},	since  $\xi_r=rh$ and $\xi(0)=0$,   we  see from \eqref{geo:centre-expansion} that
			\begin{equation} 
				\begin{aligned}
					\xi 
					&=\int_0^{r(\xi)} t h(t)\,dt	=\frac{h_0}{2}r(\xi)^2+O(r(\xi)^4),
				\end{aligned}
			\end{equation}
			which implies that 	\[
			\frac{\xi}{r(\xi)^2}
			=\frac{h_0}{2}+O(r(\xi)^2)
			\to\frac{h_0}{2}.
			\]
			Since $h_0>0$, it follows that
			\[
			\frac{r(\xi)}{\sqrt{2\xi/h_0}}
			=
			\left(\frac{h_0r(\xi)^2}{2\xi}\right)^{1/2}
			\to1.
			\]
			Thus
			\[
			r(\xi)\sim\left(\frac{2\xi}{h_0}\right)^{1/2}
			\qquad\text{as }\xi\to0^+.
			\]
			Hence, the claim \eqref{s1} is true. 
			\medbreak
			For $\kappa\ge2$, we write 
			\begin{equation}
				M_v(\kappa)=\int_{\R^5} v^\kappa\,\dd x, \qquad \text{ and }\qquad M_0(\kappa)=\int_{\R^5} W_0^\kappa\,\dd x.
			\end{equation}
			Both integrals are finite, since $0<v,W_0\le1$ and $v,W_0\in L^2(\R^5)$. Then 
			\[
			\begin{aligned}
				M_v(\kappa)
				&=
				\kappa\int_{\R^5}\int_0^1
				t^{\kappa-1}\mathbf{1}_{\{v(x)>t\}}\,\dd t\,\dd x\\
				&=
				\kappa\int_0^1 t^{\kappa-1}
				\left(
				\int_{\R^5}\mathbf{1}_{\{v(x)>t\}}\,\dd x
				\right)\dd t\\
				&=
				\kappa\int_0^1 t^{\kappa-1}
				\bigl|\{x\in\R^5:v(x)>t\}\bigr|\,\dd t\\
				&=	\kappa\int_0^\infty e^{-\kappa\xi}
				\bigl|\{x\in\R^5:v(x)>e^{-\xi}\}\bigr|\,\dd \xi\\
				&=	\kappa\int_0^\infty e^{-\kappa\xi}
				|B_{r(\xi)}(0)| \,\dd \xi\\
				&=\frac{|S_4|\kappa}{5}
				\int_0^\infty e^{-\kappa\xi}r(\xi)^5\dd\xi,
			\end{aligned}
			\]
			where $|\cdot|$ denotes Lebesgue measure and  $|S_4|$ is the surface area of the unit sphere in $\R^5$.  Similarly, we have 
			\begin{equation}
				\begin{aligned}
					M_0(\kappa)&=\frac{|S_4|\kappa}{5}
					\int_0^\infty e^{-\kappa\xi}r_0(\xi)^5\dd\xi.
				\end{aligned}
			\end{equation}	
			Then 
			\begin{equation}
				\frac{	M_v(\kappa) }{M_0(\kappa)}=  
				\int_0^\infty A(\xi) \dd\mu_\kappa (\xi) ,
			\end{equation}
			where
			\begin{equation}
				A(\xi):=\left(\frac{r(\xi)}{r_0(\xi)}\right)^5, \qquad   \dd \mu_\kappa(\xi) = \frac{ e^{-\kappa\xi}r_0(\xi)^5}{ Z_\kappa} \dd\xi,  \qquad \text{ and  }\qquad Z_\kappa= \int_0^\infty e^{-\kappa\xi}r_0(\xi)^5\dd\xi .
			\end{equation}
			It follows  from \eqref{ss3} and \eqref{s1} 	  that $A(\xi)$ is strictly decreasing  with $A(0)=1$.  Therefore, by a direct calculation, we obtain 
			\begin{equation}\label{eq:covariance}
				\begin{aligned}
					&	\frac{\dd}{\dd\kappa}\log M_v(\kappa)
					-\frac{\dd}{\dd\kappa}\log M_0(\kappa)\\
					& =-\frac{1}
					{2\int_0^\infty A(\xi) \dd\mu_\kappa (\xi)}\int_0^\infty\int_0^\infty (\xi-t)(A(\xi)-A(t))\dd\mu_\kappa(\xi)\dd\mu_\kappa(t)>0.
				\end{aligned}	
			\end{equation}
			Integrating \eqref{eq:covariance} from $2$ to $\kappa$, we  obtain
			\[
			\log\frac{  M_v(\kappa)}{  M_v(2)}
			>\log\frac{  M_0(\kappa)}{  M_0(2)}.
			\]
			This proves \eqref{eq:momentcomparison}. 
			\medbreak
			
			Finally, with $t=h_0r^2/3$, we have 
			\[
			\bar\xi_0=\frac32
			\frac{\int_0^\infty t^{3/2}(1+t)^{-3}\log(1+t)\dd t}
			{\int_0^\infty t^{3/2}(1+t)^{-3}\dd t}.
			\]
			For $\alpha>5/2$, let
			\[
			I(\alpha)=\int_0^\infty t^{3/2}(1+t)^{-\alpha}\dd t
			=\frac{\Gamma(5/2)\Gamma(\alpha-5/2)}{\Gamma(\alpha)},
			\]
			where  $\Gamma$ denotes the Euler
			Gamma function. Then 
			\[
			I'(\alpha)
			=
			-\int_0^\infty
			t^{3/2}(1+t)^{-\alpha}\log(1+t)\,\mathrm{d}t
			\]
			for $\alpha$ sufficiently close to $3$. Consequently, we have 
			\begin{equation}
				\bar\xi_0
				=
				-\frac32\frac{I'(3)}{I(3)}.
			\end{equation}
			Let
			\[
			\psi(x)
			:=
			\frac{\Gamma'(x)}{\Gamma(x)}
			=
			\frac{\mathrm{d}}{\mathrm{d}x}\log\Gamma(x).
			\]
			Then 
			\begin{equation} \label{ss5}	
				\begin{aligned}
					\frac{I'(\alpha)}{I(\alpha)}=	\frac{\mathrm{d}}{\mathrm{d}\alpha} \log I(\alpha)
					&=
					\frac{\mathrm{d}}{\mathrm{d}\alpha}
					\left[
					\log\Gamma\left(\frac52\right)
					+\log\Gamma\left(\alpha-\frac52\right)
					-\log\Gamma(\alpha)
					\right]\\
					&=
					\psi\left(\alpha-\frac52\right)-\psi(\alpha).
				\end{aligned}
			\end{equation}
			Recalling that 
			\[
			\Gamma(x+1)=x\Gamma(x), \qquad 	\Gamma(x)\Gamma\left(x+\frac12\right)
			=
			2^{1-2x}\sqrt{\pi}\,\Gamma(2x),
			\]
			we obtain 
			\[
			\psi(x+1)=\psi(x)+\frac1x, \qquad 	\psi(x)+\psi\left(x+\frac12\right)
			=
			-2\log2+2\psi(2x).
			\]
			Therefore, we obtain 
			\begin{equation}
				\psi(3)
				=
				\psi(2)+\frac12
				=
				\psi(1)+1+\frac12
				=
				\psi(1)+\frac32,
			\end{equation}
			and 
			\begin{equation}
				\psi\left(\frac12\right)+\psi(1)
				=
				-2\log2+2\psi(1).
			\end{equation}
			It follows  that
			\[
			\begin{aligned}
				\psi(3)-\psi\left(\frac12\right)=
				\frac32+2\log2.
			\end{aligned}
			\]
			Therefore, we conclude from \eqref{ss5} that
			\[ 
			\bar\xi_0
			=
			-\frac32\frac{I'(3)}{I(3)}=\frac32 \sbr{ \psi(3)-\psi\left(\frac12\right) }
			=
			\frac94+3\log2.\]
			This proves \eqref{eq:meanxi}.		\end{proof}
		
		Define
		\begin{equation}\label{geo:five-C-definition}
			\begin{gathered}
				\Upsilon=\frac{2(\widehat F-\eta)}{\widehat P},\qquad
				d=b-m>0,\qquad \cC=\frac{	\Upsilon/\tau-1}{d},
			\end{gathered}
		\end{equation}
		and 
		\begin{equation}
			C_j=\frac1{\alpha_j}
			\left(1-\frac{2M_j}{\alpha_j+2}e^{\alpha_j\xi}\right).
		\end{equation}
		\begin{lemma} 
			\label{geo:five-barrier-lemma}
		Let  $N=5$.		For every $\xi\geq0$, we have 	\begin{equation}\label{eq:Cbound}
				\cC(\xi)<\bar\xi_0+\frac12-\xi,	\qquad m_\xi(\xi)\leq0.
			\end{equation}
			Let $$\Xi(\xi):=m(\xi)\cC(\xi).$$ If  $\Xi(\xi_0)\leq1$ at some $\xi_0\geq0$,
			then \begin{equation}\label{ui2}
				\Xi(\xi)\leq1, \qquad \text{ for every }~~~~\xi\geq\xi_0. 
			\end{equation} 
		\end{lemma}
		\begin{proof}
			Using Lemma \ref{geo:five-moment-lemma} and 	 Jensen's inequality, we have
			\begin{equation}\label{geo:five-moment-comparison}
				\begin{aligned}
					M_j>M_j^{(0)}:=	\frac{\int_{\R^5}W_0^{\alpha_j+2}\dd x}{\int_{\R^5}W_0^{ 2}\dd x} =\int_{\mathbb R^5}e^{-\alpha_j\xi_0}\,\dd \mu
					\geq e^{-\alpha_j\overline\xi_0} ,
				\end{aligned}
			\end{equation}
			where 
			\[
			\dd \mu=\frac{W_0^2 }{\int_{\mathbb R^5}W_0^2\,\dd x}\,\dd x,
			\qquad
			\xi_0=-\log W_0.
			\]
			Then it follows from  
			$(1+\alpha_j/2)^{-1}\geq e^{-\alpha_j/2}$ that 
			\[
			\frac{2M_j}{\alpha_j+2}e^{\alpha_j\xi}
			>e^{-\alpha_j(\overline\xi_0+1/2-\xi)}.
			\]
			Using $1-e^{-t}\leq t$ for real $t$, we obtain
			$$C_j<\overline\xi_0+1/2-\xi, \qquad \text{ for each }~~j.$$
			Set $D_j=\alpha_j(b-\alpha_j)W_j\geq0$. Then we see from   \eqref{geo:five-mixture-functions} that 
			\begin{equation}
				\begin{aligned}
					d\widehat P
					&=(b-m)\widehat P =\sum_{j=1}^l\alpha_j(b-\alpha_j)W_j =\sum_{j=1}^lD_j>0,
				\end{aligned}
			\end{equation}
			since there exists at least one $\alpha_j<b$. Moreover, from \eqref{geo:five-moments} and \eqref{ui1}, we deduce that 
			\begin{equation}
				\begin{aligned} 
					b(\widehat F-\eta)-\widehat P  &=\sum_{j=1}^l(b-\alpha_j)W_j-b\eta =\sum_{j=1}^l(b-\alpha_j)
					\left(W_j-\frac{2\omega_jM_j}{\alpha_j+2}\right)\\&=\sum_{j=1}^l(b-\alpha_j)W_j
					\left(1-\frac{2M_j}{\alpha_j+2}e^{\alpha_j\xi}\right)\\
					&=\sum_{j=1}^lD_jC_j. 
				\end{aligned}
			\end{equation}
			Consequently, 
			\begin{equation}\label{geo:five-C-bound}
				\cC=\frac{ b(\widehat F-\eta)-\widehat P}{	d\widehat P}=\frac{\sum_{j=1}^lD_jC_j}{\sum_{j=1}^lD_j}
				<\overline\xi_0+\frac12-\xi.
			\end{equation}
			We next prove \eqref{ui2}.  Let
			\[
			\pi_j=\frac{\alpha_jW_j}{\widehat P}.
			\]
			Since $\pi_j>0$ and $\sum_j\pi_j=1$, we have
			$m=\sum_j\pi_j\alpha_j$. Using
			\[
			(W_j)_\xi=-\alpha_jW_j,
			\qquad
			\widehat P_\xi=-m\widehat P,
			\]
			we obtain
			\[
			(\pi_j)_\xi=\pi_j(m-\alpha_j).
			\]
			Consequently,
			\begin{align}
				m_\xi
				&=\sum_j\alpha_j(\pi_j)_\xi
				=m^2-\sum_j\pi_j\alpha_j^2\notag\\
				&=-\sum_j\pi_j(\alpha_j-m)^2\leq0.
				\label{geo:five-variance}
			\end{align}
			Next, from \eqref{geo:five-C-definition} 
			and using $\widehat F_\xi=-\widehat P$, we have
			\[
			\Upsilon_\xi
			=\frac{2\widehat F_\xi}{\widehat P}
			-\frac{2(\widehat F-\eta)\widehat P_\xi}{\widehat P^2}
			=m\Upsilon-2.
			\]
			On the other hand, since
			$\Upsilon=\tau(1+d\cC)$ and $d_\xi=-m_\xi$, there holds
			\[
			\tau(-m_\xi \cC+d\cC_\xi)
			=m\tau(1+d\cC)-2,
			\]
			which, together with   $b=2/\tau$ and $d=b-m$,  implies that 
			\[
			\cC_\xi=m\cC-1+\frac{m_\xi}{d}\cC.
			\]
			Then \begin{equation}
				\begin{aligned}
					\Xi_\xi
					&=m_\xi \cC+m\cC_\xi\\ 
					&=m(\Xi-1)+\frac{bm_\xi}{md}\Xi.
			\end{aligned}\end{equation}
			Suppose that $\Xi(\xi_0)\leq1$ for some
			$\xi_0\geq0$.  For convenience, we set  
			\[ Y:=\Xi-1, \qquad \text{and }\qquad B:=\frac{bm_\xi}{md}\leq 0.
			\]
			Then $Y(\xi_0)\leq0$ and 
			\begin{equation}\label{geo:five-barrier}
				Y_\xi= \sbr{ m+B} Y+B.
			\end{equation}
			Therefore, 
			for every $\xi\geq\xi_0$,
			\[
			\begin{aligned}
				Y(\xi)
				&=e^{\int_{\xi_0}^{\xi}(m+B)(s)\,ds}
				Y(\xi_0) +
				\int_{\xi_0}^{\xi}
				e^{\int_t^\xi(m+B)(s)\,ds}B(t)\,dt.
			\end{aligned}
			\]
			Since $B\leq0$ and $Y(\xi_0)\leq0$, we have  $Y(\xi)\leq0$ for all $\xi\geq\xi_0$,
			or equivalently,
			\[ 
			\Xi(\xi)\leq1
			\qquad \text{ for every }\xi\geq\xi_0 .
			\]
			Hence, \eqref{ui2} holds. This completes the proof.
		\end{proof}

		We are now ready to prove Proposition \ref{propcase5}.
		
		\begin{proof}[Proof of Proposition \ref{propcase5}]
			By Lemma \ref{lem:postivesmall}, the function $G(r)>0$ for    sufficiently
			small $r>0$. Assume for contradiction that $G$ has a first zero $r_*>0$.  Then 
			\begin{equation}
				G(r)>0, \quad r\in \sbr{0,r_*},\qquad   G(r_*)=0, \qquad G_r(r_*)\leq 0.
			\end{equation}
			Note that 
			\[
			\begin{aligned}
				T=\frac{\widehat F-\eta}{h}=\frac{r^2\widehat P}{2r^2h}
				\cdot\frac{2(\widehat F-\eta)}{\widehat P}=\frac{X\Upsilon}{2y}.
			\end{aligned}
			\]
			By Lemma~\ref{lem firstzero}, at $r=r_*$ we have
			\begin{equation}\label{eq:fivefirst}
				X=2zT, \quad 	y=\frac{X\Upsilon}{2T}=z\Upsilon,\quad mz>2,\quad D \le0.
			\end{equation}
			Using $\Upsilon=\tau(1+d\cC)$,
			$m=b-d$, and $\tau=3/2$, we obtain
			\begin{equation}\label{eq:Dfive}
				D=y(2-mz)+z(2z-3)
				=\frac32dz\bigl[z+\cC(2-mz)\bigr]
			\end{equation}
			at $r=r_*$. Since $D(r_*)\leq0$ and $mz>2$,
			it follows that
			\begin{equation}\label{eq:Clower}
				\cC(\xi(r_*))\ge\frac{z(r_*)}{m(\xi(r_*))z(r_*)-2}>0.
			\end{equation}
			Moreover,	from \eqref{bz1},  \eqref{geo:strict-slope-bounds} and \eqref{eq:fivefirst}, we have
			\begin{equation}
				2<m(r_*)z(r_*)<8/3.
			\end{equation}  
			Hence we deduce from \eqref{eq:Clower} that 
			$$\Xi(r_*)=m(r_*)\cC(r_*)\geq\frac{m(\xi(r_*))z(r_*)}{m(\xi(r_*))z(r_*)-2} >4.$$
			It follows from Lemma \ref{geo:five-barrier-lemma} that  
			\begin{equation}\label{eq:Xipositive}
				\Xi(r)>1, \text{ for every }~~0<r\le r_*,
			\end{equation}
			since $\xi(r)=-\log v(r)$ is strictly increasing in $\sbr{0,\infty}$. Consequently,
			\[
			m\Upsilon-2
			=\frac32d(\Xi-1)>0,\qquad \text{ for every }~~0<r\le r_*,
			\]
			and therefore
			\begin{equation}\label{eq:Upspositive}
				\Upsilon>\frac2m>\frac32,
				\qquad \text{ for every }~~0<r\le r_*.
			\end{equation}
			
			We next prove that
			\begin{equation}\label{eq:Rincreasing}
				R_s(r)>0\qquad \text{ for every } ~~0<r<r_* .
			\end{equation}
			Indeed, we deduce from 	 
			\eqref{geo:five-centre} that 
			\[
			R_s(r)
			=\frac{2(20h_0-3\widehat P(0))}{21}r^2
			+O(r^4)>0
			\]
			for sufficiently small $r>0$.
			Suppose that $r_1<r_*$ is its first zero. Then 
			\begin{equation}\label{u2}
				R_s(r_1)=0,\qquad R_{ss}(r_1)\leq0.
			\end{equation} 
			Let 
			\begin{equation}
				\phi=y/z. 
			\end{equation}
			Since $G(r_1)>0$ and
			$T=X\Upsilon/(2y)$, we have
			\[
			G=X\left(1-\frac{\Upsilon}{\phi}\right)>0, \qquad \text{ at } r=r_1.
			\]
			Thus, by \eqref{eq:Upspositive},
			\begin{equation}\label{eq:pibounds}
				\phi>\Upsilon>\frac2m>\frac32.
			\end{equation}
			In particular, we have\begin{equation}
				2\phi-\Upsilon>0.
			\end{equation}
			From \eqref{geo:slope-system}, we have
			\[
			R_s=\frac53y(2-z)-X+zT.
			\]
			Using $R_s(r_1)=0$, $y=z\phi$, and
			$T=X\Upsilon/(2y)$, we obtain
			\begin{equation}\label{eq:XTstationary}
				X=\frac{10z\phi^2(2-z)}
				{3(2\phi-\Upsilon)},
				\qquad
				T=\frac{5\phi\Upsilon(2-z)}
				{3(2\phi-\Upsilon)}.
			\end{equation}
			At $r=r_1$, we also have
			\[
			z_s=\frac23y_s=\frac23y(2-z).
			\]
			Differentiating $R_s$ and using
			$X_s=X(2-my)$ and $T_s=-X+zT$,
			we obtain
			\begin{align}
				R_{ss}
				={}&\frac53y(2-z)^2
				-\frac{10}{9}y^2(2-z)
				-X(2-my+z)\notag\\
				&+\frac23y(2-z)T+z^2T\notag\\
				={}&\frac{10z\phi(2-z)}
				{9(2\phi-\Upsilon)}\mathcal B,
				\label{u1}
			\end{align}
			where
			\begin{equation}\label{eq:B}
				\mathcal B
				=\Upsilon(2\phi-3)
				+z\bigl[3\Upsilon+
				\phi((3m-2)\phi-6)\bigr].
			\end{equation}
			The coefficient of $\mathcal B$ in
			\eqref{u1} is strictly positive.
			
			If
			\[
			3\Upsilon+\phi((3m-2)\phi-6)\geq0,
			\]
			then $\mathcal B>0$ by
			\eqref{eq:pibounds}.
			Otherwise, using $z<2$ and
			$\Upsilon>2/m$, we obtain
			\begin{align}
				\mathcal B
				&>\Upsilon(2\phi+3)
				+2(3m-2)\phi^2-12\phi\notag\\
				&>\frac2m(2\phi+3)
				+2(3m-2)\phi^2-12\phi\notag\\
				&=\frac2m(m\phi-1)
				\bigl((3m-2)\phi-3\bigr).
				\label{eq:Bbound}
			\end{align}
			Since $\phi>2/m$, we have $m\phi-1>0$.
			To determine the sign of the remaining
			factor, combining \eqref{eq:XTstationary}
			with $T=5-z(\phi+1)$,    we obtain
			\[
			0<z=\frac{5[6\phi-\Upsilon(2\phi+3)]}
			{A_\phi},
			\]
			where
			\[
			A_\phi
			=6\phi^2+6\phi-\Upsilon(8\phi+3).
			\]
			Observe that 
			\[
			(2-z)A_\phi
			=3(2\phi-\Upsilon)(2\phi-3)>0.
			\]
			Since $0<z<2$, we have $A_\phi>0$.  Hence, 
			\[
			\Upsilon<\frac{6\phi}{2\phi+3}\qquad \text{ at } r=r_1.
			\]
			Together with $\Upsilon>2/m$, this implies
			\[
			(3m-2)\phi>3.
			\]
			Hence $\mathcal B>0$  at  $r=r_1$ by \eqref{eq:Bbound}.
			Then we see from  \eqref{u1} that $R_{ss}(r_1)>0$, which contradicts \eqref{u2}. This proves \eqref{eq:Rincreasing}.
			
			Define
			\[
			\cQ(r)=\xi(r)+\frac32\log\left(1-\frac{z(r)}2\right).
			\]
			Since
			\[
			R_s=\frac23y(2-z)-z_s,
			\qquad \xi_s=y,
			\]
			we obtain
			\[
			\cQ_s=\frac{3R_s}{2(2-z)}>0
			\qquad \text{ for } 0<r<r_* .
			\] 
			Since $\cQ(0)=0$, we have \begin{equation}\label{eq:xizbarrier}
				\xi(r_*)>-\frac32\log\left(1-\frac{z(r_*)}{2}\right).
			\end{equation} 
			At $r=r_*$, we see from the inequalities
			$mz>2$ and $m<4/3$  that  $z>3/2$.
			Hence \eqref{eq:xizbarrier} implies
			\[
			\xi(r_*)>3\log2.
			\]
			By \eqref{eq:meanxi} and \eqref{eq:Cbound}, we obtain
			\[
			\cC(\xi(r_*))
			<\bar\xi_0+\frac12-\xi(r_*)
			<\frac{11}{4}<3.
			\]
			However, since $m<4/3$ and $z<2$,  we see from   \eqref{eq:Clower} that 
			\[
			\cC(\xi(r_*))
			\geq\frac1{m-2/z}>3.
			\]
			This is a contradiction. Therefore
			\[
			G(r)>0\qquad\text{for every }r>0.
			\]
			This completes the proof.
		\end{proof}

		\subsection{Morse index and nondegeneracy}\label{Subsection Morse}

		In this subsection, we use the positivity of $G$
		established in Subsection~\ref{Subsection G}
		to establish a key spectral estimate for the radial
		linearized operator  in Lemma \ref{sc:strict-picone-lemma}, from which we obtain the Morse index
		and nondegeneracy of positive solutions.

		\medbreak
		
		Let  $v\in H^1(\R^N)$ be  a
		positive classical radial solution of \eqref{geo:normalized-equation}. For convenience, we set $f(t):= tF(t) $.
		Then by a direct calculation
		\begin{equation}\label{qo0}
			\widehat P(\xi(r))
			=f'(v(r))-\frac{f(v(r))}{v(r)}   , 
		\end{equation}
		and 
		\begin{equation}
			V(r):= \eta- f'(v(r))= \eta-F(v(r))-\widehat P(\xi(r)).
		\end{equation}
		The linearized operator at $v$ is
		\[
		L=-\Delta+V,
		\]
		with radial restriction
		\[
		L_{\rad}=-\partial_{rr}-\frac{N-1}{r}\partial_r+V.
		\]
		Since $V$ is bounded and $V(r)\to\eta$ as $r\to\infty$,
		$L$ is self-adjoint on $L^2(\R^N)$ with domain
		$H^2(\R^N)$ and essential spectrum
		\[
		\sigma_{\mathrm{ess}}(L)=[\eta,\infty).
		\]
		Its associated quadratic form on $H^1(\R^N)$ is
		\[
		\qf[a,b]=\int_{\R^N}(\nabla a\cdot\nabla b+Vab)\,\dd x,
		\qquad \qf[a]=\qf[a,a].
		\]
		Recall that the Morse index of $L$ is the number of its
		negative eigenvalues, counted with multiplicity, or
		equivalently the maximal dimension of a subspace on
		which $\qf$ is negative definite.
		Its radial counterpart is defined by restricting
		$\qf$ to $H^1_{\rad}(\R^N)$.
		We say that $v$ is radially nondegenerate in $H^1_{\rad}(\R^N)$ if
		\[
		\ker L\cap H^1_{\rad}(\R^N)=\{0\},
		\]
		and nondegenerate in $H^1  (\R^N)$ if
		\[
		\ker L
		=\spn\{\partial_{x_1}v,\ldots,\partial_{x_N}v\}.
		\]
		We first establish the following positivity property
		of the radial quadratic form.
		\begin{lemma} 
			\label{sc:strict-picone-lemma}
			There exists $r_0>0$ such that
			
			\begin{equation}\label{sc:picone-positive}
				\qf[a]>0
				\qquad\text{for every } a\in\mathcal  H_*\setminus\{0\},
			\end{equation}
			where
			\[
			\mathcal H_*=
			\{a\in H^1_{\rad}(\R^N):a(r_0)=0\}.
			\]
		\end{lemma}
		\begin{proof}
			By \eqref{geo:centre-expansion}, we have
			\[
			\lim_{r\to0^+}(2y(r)+z(r))=0.
			\]
			On the other hand, by \eqref{geo:slope-variables}
			and \eqref{geo:h-equation}, we have
			\[
			yT=r^2(\widehat F-\eta)
			=r^2(F(v)-\eta).
			\]
			Since $v(r)\to0$ as $r\to\infty$ by
			Lemma~\ref{lem:normalized-radial-decay}
			and $F(0)=0$, we obtain
			\[
			yT\to-\infty
			\qquad\text{as }r\to\infty.
			\]
			This, together with $T=N-y-z$ and
			$0<z<2$ in \eqref{geo:strict-slope-bounds},
			implies that
			\[
			\lim_{r\to\infty}y(r)=\infty.
			\]
			Consequently, there exists $r_0>0$ such that
			\begin{equation}\label{sc:trace-radius}
				2y(r_0)+z(r_0)=N-1.
			\end{equation}	
			Set
			\[
			\varphi(r):=-v'(r)>0,\qquad
			\zeta(r):=\int_{r_0}^r\frac{\dd t}{tk(t)},
			\qquad
			\Psi(r):=\varphi(r)\zeta(r).
			\]
			Differentiating \eqref{geo:normalized-equation}
			with respect to $r$, we obtain
			\begin{equation}\label{sc:varphi-equation}
				L_{\rad}\varphi=-\frac{N-1}{r^2}\varphi.
			\end{equation}
			Recalling from \eqref{geo:slope-variables} that
			$\varphi=rhv$ and $k=rh$, we have
			\[
			\frac{\varphi'}{\varphi}
			=\frac{1-y-z}{r},\qquad
			\frac{k'}{k}=\frac{1-z}{r}.
			\]
			Consequently,
			\[
			\zeta'=\frac{1}{rk},\qquad
			\zeta''=-\frac{2-z}{r^2k}.
			\]
			It follows from \eqref{sc:varphi-equation} that
			\begin{align}
				L_{\rad}\Psi
				&=
				\zeta L_{\rad}\varphi
				-2\varphi'\zeta'
				-\varphi\left(
				\zeta''+\frac{N-1}{r}\zeta'
				\right)\notag\\
				&=
				\frac{\varphi}{r^2}
				\left[
				\frac{2y+z-(N-1)}{k}
				-(N-1)\zeta
				\right].
				\label{sc:comparison-equation}
			\end{align}
			Moreover, using \eqref{geo:slope-system},
			\eqref{geo:G-definition} and
			$(1/k)_s=(z-1)/k$, we obtain
			\begin{align*}
				k\left(\frac{2y+z-(N-1)}{k}\right)_s
				&=(2y+z)_s
				+(z-1)(2y+z-(N-1))\\
				&=N-1+G.
			\end{align*}
			Integrating this identity from $r_0$ to $r$
			and using \eqref{sc:trace-radius}, we have
			\[
			\frac{2y+z-(N-1)}{k}
			=\int_{r_0}^r
			\frac{N-1+G(t)}{tk(t)}\,\dd t.
			\]
			Then from
			\eqref{sc:comparison-equation}, we obtain
			\[
			L_{\rad}\Psi
			=\frac{\varphi(r)}{r^2}
			\int_{r_0}^r\frac{G(t)}{tk(t)}\,\dd t.
			\]
			Since $G>0$ on $(0,\infty)$ by  Propositions \ref{propcase6} and \ref{propcase5}, it follows that
			\begin{equation}\label{sc:positive-remainder}
				\mathfrak V(r):=
				\frac{L_{\rad}\Psi}{\Psi}
				=
				\frac{\displaystyle
					\int_{r_0}^r\frac{G(t)}{tk(t)}\,\dd t}
				{\displaystyle
					r^2\int_{r_0}^r\frac{\dd t}{tk(t)}}
				>0
				\qquad \text{ for } ~~r\neq r_0.
			\end{equation}
			For any $a\in C_{c,\rad}^\infty(\R^N)\cap\mathcal H_*$, we have 
			\begin{align*}
				\qf[a]
				&=
				\int_{\R^N}
				\Psi^2\left|
				\nabla\left(\frac{a}{\Psi}\right)
				\right|^2\dd x
				+\int_{\R^N}\mathfrak V a^2\,\dd x\\
				&\geq
				\int_{\R^N}\mathfrak V a^2\,\dd x.
			\end{align*}
			Here, the boundary terms vanish since
			$\Psi(r)=-1+O(r)$ and $\Psi'(r)=O(1)$ as $r\to0^+$
			by \eqref{geo:centre-expansion} and \eqref{s10},
			$\Psi$ has a simple zero at $r_0$, and $a(r_0)=0$.  Then  by the one-dimensional Sobolev embedding on
			$(r_0/2,3r_0/2)$, we have
			\[
			|a(r_0)|
			\leq C\|a\|_{H^1(\R^N)}
			\qquad\text{for every }a\in H^1_{\rad}(\R^N).
			\]
			Hence the trace map $a\mapsto a(r_0)$ is a
			continuous linear functional, and $\mathcal H_*$
			is a closed subspace. Moreover, since $v(r_0)>0$,
			we have
			\[
			H^1_{\rad}(\R^N)
			=\mathcal H_*\oplus\spn\{v\}.
			\]
			Consequently, $\mathcal H_*$ has codimension one.
			
			We now claim that
			\begin{equation}\label{density}
				\overline{C_{c,\rad}^\infty(\R^N)\cap\mathcal H_*}=\mathcal H_*.
			\end{equation}
			Indeed, since $\mathcal H_*$ is closed, it suffices
			to prove the inclusion $$ \overline{C_{c,\rad}^\infty(\R^N)\cap\mathcal H_*}\supseteq\mathcal H_*.$$
			For any $a\in\mathcal H_*$, choose
			$a_n\in C_{c,\rad}^\infty(\R^N)$ such that
			$a_n\to a$ in $H^1(\R^N)$.
			By the continuity of the trace map, we have
			\[
			a_n(r_0)\to a(r_0)=0.
			\]
			Fix $\theta\in C_{c,\rad}^\infty(\R^N)$ with
			$\theta(r_0)=1$ and set
			\[
			b_n:=a_n-a_n(r_0)\theta.
			\]
			Then
			$b_n\in C_{c,\rad}^\infty(\R^N)\cap\mathcal H_*$,
			and
			\[
			\|b_n-a\|_{H^1}
			\leq \|a_n-a\|_{H^1}
			+|a_n(r_0)|\|\theta\|_{H^1}
			\to0.
			\]
			This proves the claimed density \eqref{density}. Consequently, by the continuity of $\qf$ and Fatou's
			lemma, we deduce from \eqref{sc:positive-remainder}
			that
			\[
			\qf[a]\geq\int_{\R^N}\mathfrak V a^2\,\dd x>0
			\qquad\text{for every }a\in\mathcal H_*\setminus\{0\}.
			\]
			This proves \eqref{sc:picone-positive}.
		\end{proof}
		As a consequence of Lemma~\ref{sc:strict-picone-lemma},
		we obtain the following spectral properties.
		
		\begin{proposition} 
			\label{sc:radial-criterion}

			The operator $L$ has Morse index one, and 
			\begin{equation}\label{sc:translation-kernel}
				\ker L\cap H^1_{\rad}(\R^N)=\{0\}, \qquad	\ker L
				=\spn\{\partial_{x_1}v,\ldots,\partial_{x_N}v\}.
			\end{equation}
			Moreover,
			\[
			L:H^1_{\rad}(\R^N)\longrightarrow
			H^{-1}_{\rad}(\R^N)
			\]
			is an isomorphism.
		\end{proposition}
		
		\begin{proof}
			By \eqref{geo:normalized-equation} and \eqref{qo0},  we see from  assumption (C1) that 
			\begin{equation}\label{sc:negative-direction}
				\qf[v]
				=\int_{\R^N}
				\bigl(f(v)v-f'(v)v^2\bigr)\dd x
				=-\int_{\R^N}\widehat P v^2\,\dd x<0.
			\end{equation}
			Since $\qf$ is strictly positive on the
			codimension-one subspace $\mathcal H_*$ by
			Lemma~\ref{sc:strict-picone-lemma}, the radial
			Morse index is exactly one.
			
			To prove radial nondegeneracy, suppose that
			$\psi\in H^1_{\rad}(\R^N)$ satisfies $L\psi=0$
			in the weak sense. Set
			\[
			t=\frac{\psi(r_0)}{v(r_0)},\qquad
			a=\psi-tv\in\mathcal H_*.
			\]
			Since $\qf[\psi,b]=0$ for every
			$b\in H^1_{\rad}(\R^N)$, we have
			\[
			\qf[a]=t^2\qf[v]\leq0.
			\]
			By \eqref{sc:picone-positive}, we obtain $a=0$.
			Hence $\psi=tv$, and
			\[
			0=\qf[\psi]=t^2\qf[v]
			\]
			implies $t=0$. Therefore,  \[
			\ker L\cap H^1_{\rad}(\R^N)=\{0\}.
			\]	
			It remains to  prove 
			\begin{equation}
				\ker L
				=\spn\{\partial_{x_1}v,\ldots,\partial_{x_N}v\}.
			\end{equation}
			Let $\nu_\ell=\ell(\ell+N-2)$ be the eigenvalue
			of $-\Delta_{\mathbb S^{N-1}}$ corresponding
			to spherical harmonics of degree $\ell$.
			The associated radial quadratic form is
			\[
			\qf_\ell[a]
			=\int_0^\infty
			\left(
			a'^2+
			\left(V+\frac{\nu_\ell}{r^2}\right)a^2
			\right)r^{N-1}\,\dd r.
			\]
			Since $\varphi=-v'>0$ satisfies	\eqref{sc:varphi-equation},  we have 
			\[
			\bigl(r^{N-1}\varphi'\bigr)'
			=r^{N-1}\left(V+\frac{\nu_1}{r^2}\right)\varphi.
			\]
			Integration by parts yields, for every
			$a\in C_c^\infty(0,\infty)$,
			\begin{equation}\label{sc:angular-positive}
				\begin{aligned}
					\qf_1[a]	&=\int_0^\infty
					\left(a'^2+\frac{(r^{N-1}\varphi')'}{r^{N-1}\varphi}a^2\right)
					r^{N-1}\,dr\\
					&=\int_0^\infty
					\left(a'-\frac{\varphi'}{\varphi}a\right)^2
					r^{N-1}\,\dd r\\
					&=\int_0^\infty
					\varphi^2\left(\frac a\varphi\right)'^2
					r^{N-1}\,\dd r\geq0.
				\end{aligned}
			\end{equation}
			We now extend the  nonnegativity of \eqref{sc:angular-positive}
			to every $a\in H^1_{\mathrm{loc}}(0,\infty)$
			satisfying
			\[
			\|a\|_*^2=
			\int_0^\infty
			\left(a'^2+a^2+\frac{a^2}{r^2}\right)r^{N-1}\,dr<\infty.
			\] 
			Indeed, let $\chi_\varepsilon$ be a smooth cutoff
			such that $\chi_\varepsilon=0$ on
			$(0,\varepsilon)$, $\chi_\varepsilon=1$
			on $(2\varepsilon,\infty)$, and
			$|\chi_\varepsilon'|\leq C/\varepsilon$.
			Then
			\[
			\begin{aligned}
				\int_0^\infty
				a^2|\chi_\varepsilon'|^2r^{N-1}\,\dd r
				&\leq C\int_\varepsilon^{2\varepsilon}
				a^2r^{N-3}\,\dd r \to0
				\qquad \text{ as }~~\varepsilon\to0.
			\end{aligned}
			\]
			Similarly, let $\chi_R$ be a smooth cutoff
			such that $\chi_R=1$ on $[0,R]$,
			$\chi_R=0$ on $[2R,\infty)$, and
			$|\chi_R'|\leq C/R$. Then
			\[
			\int_0^\infty
			a^2|\chi_R'|^2r^{N-1}\,\dd r
			\leq \frac{C}{R^2}
			\int_R^{2R}a^2r^{N-1}\,\dd r
			\to0,	\qquad \text{ as }~~R\to\infty.
			\]Since $\|a\|_*<\infty$, we also have
			\[
			\begin{aligned}
				&\int_0^{2\varepsilon}
				\left(a'^2+a^2+\frac{a^2}{r^2}\right)r^{N-1}\,dr +
				\int_R^\infty
				\left(a'^2+a^2+\frac{a^2}{r^2}\right)r^{N-1}\,dr
			\to0
			\end{aligned}
			\]
			as $\varepsilon\to0$ and $R\to\infty$.
			Together with the preceding cutoff estimates, we obtain
			\[
			\|\chi_\varepsilon\chi_Ra-a\|_*\to0.
			\]
			Choose $\varepsilon_n \to 0 $ and $R_n\to \infty$,
			and set
			\[
			b_n=\chi_{\varepsilon_n}\chi_{R_n}a.
			\]
			Then $\|b_n-a\|_*\to0$, and each $b_n$ has compact
			support in $(0,\infty)$.
			On any fixed compact interval contained in $(0,\infty)$,
			the weights in $\|\cdot\|_*$ are bounded above and below
			by positive constants. Thus, by extending $b_n$ by zero
			and mollifying with a sufficiently small radius, we can
			choose $a_n\in C_c^\infty(0,\infty)$ such that
			\[
			\|a_n-b_n\|_*<\frac1n.
			\]
			Consequently, as $n\to \infty$
			\[
			\|a_n-a\|_*
			\leq \|a_n-b_n\|_*+\|b_n-a\|_*
			\to 0.
			\]
			Since $V$ is bounded, $\qf_1$ is continuous with
			respect to $\|\cdot\|_*$. Moreover, for any fixed
			$0<\delta<R<\infty$, we have
			$a_n\to a$ in $H^1(\delta,R)$.
			Since $\varphi$ is smooth and positive on $[\delta,R]$,
			it follows from \eqref{sc:angular-positive} that
			\begin{align*}
				\qf_1[a]
				&=\lim_{n\to\infty}\qf_1[a_n]\\
				&\geq\lim_{n\to\infty}
				\int_\delta^R
				\varphi^2\left(\frac{a_n}{\varphi}\right)'^2
				r^{N-1}\,\dd r\\
				&=\int_\delta^R
				\varphi^2\left(\frac a\varphi\right)'^2
				r^{N-1}\,\dd r\geq0.
			\end{align*}
			If $\qf_1[a]=0$, the arbitrariness of $\delta$ and $R$
			therefore implies  \[
			\left(\frac a\varphi\right)'=0
			\quad\text{a.e. on }(0,\infty).
			\]
			Hence $a=c\varphi$ for some constant $c$.   
			\medbreak
			For every $\ell\geq2$, we have
			\[
			\qf_\ell[a]
			=\qf_1[a]+(\nu_\ell-\nu_1)
			\int_0^\infty a^2r^{N-3}\,\dd r>0
			\qquad \text{for }~~a\ne0.
			\]
	Hence, by the spherical-harmonic decomposition, every
			eigenfunction of $L$ associated with a negative
			eigenvalue is radial. It follows from the radial Morse index one established
			above  that $L$ has Morse
			index one.
			\medbreak
			Since the radial kernel is trivial, the preceding
			inequalities imply that every element of $\ker L$
			has only degree-one spherical-harmonic components,
			with radial amplitudes proportional to $v'$.  The degree-one spherical harmonics are spanned
			by $\theta\mapsto\theta_j:=x_j/|x|$, and
			\[
			v'(r)\theta_j=\partial_{x_j}v(x),
			\qquad x=r\theta.
			\]
			Hence, $\ker L\subset\operatorname{span}
			\{\partial_{x_1}v,\ldots,\partial_{x_N}v\} $.
			Conversely, differentiating
			\eqref{geo:normalized-equation}, we obtain
			$L(\partial_{x_j}v)=0$ for $j=1,\ldots,N$.
			Therefore, we have 
			\[ 
			\ker L
			=\operatorname{span}
			\{\partial_{x_1}v,\ldots,\partial_{x_N}v\}.
			\]
			Thus \eqref{sc:translation-kernel} holds.

			\medbreak

			Finally, since $f'\in C([0,1])$, $f'(0)=0$,
			and $v(r)\to0$ as $r\to\infty$, the function
			$f'(v)$ is bounded and tends to zero at infinity.
			By the  local Rellich compactness and this decay, the multiplication operator $$a\mapsto f'(v)a$$ is compact
			from $H^1_{\rad}(\R^N)$ to $H^{-1}_{\rad}(\R^N)$.
			Since $\eta>0$, the operator $-\Delta+\eta$ is
			an isomorphism between these spaces. Hence
			$L=-\Delta+\eta-f'(v)$ is Fredholm of index zero.
			
			If $a\in H^1_{\rad}(\R^N)$ satisfies $La=0$ weakly,
			then
			\[
			-\Delta a=(f'(v)-\eta)a\in L^2(\R^N).
			\]
			Thus $a\in H^2(\R^N)$.  Since $a$ is radial and
			$La=0$, it belongs to the radial kernel of $L$,
			which is trivial by the radial nondegeneracy
			proved above. Hence $a=0$.
			Therefore,
			\[
			L:H^1_{\rad}(\R^N)\longrightarrow H^{-1}_{\rad}(\R^N)
			\]
			is an isomorphism. This completes the proof.
		\end{proof}
		\vskip 0.2in
		We now return to the original equation
		\eqref{geo:original-equation},	where  $g$   is  the finite positive
		power sum  given in \eqref{s31}, with at least one exponent
		below $b$.
		For a positive solution $u$ of  \eqref{geo:original-equation}, the linearized operator is
		\[
		\mathcal L_{\lambda,u}
		=-\Delta+\lambda-g(u)-P(u).
		\]
	Since $u$ is bounded, $\mathcal L_{\lambda,u}$ is
		self-adjoint on $L^2(\R^N)$ with domain $H^2(\R^N)$.
		Its associated quadratic form on $H^1(\R^N)$ is
		\[
		\mathfrak q_{\lambda,u}[a]
		=\int_{\R^N}
		\left(
		|\nabla a|^2+
		(\lambda-g(u)-P(u))a^2
		\right)\dd x.
		\]
		
		\begin{proposition} 
			\label{sc:spectral} 
		Every positive solution $u$ of
			\eqref{geo:original-equation} has Morse index one and
			is nondegenerate  in $H^1(\RN)$, namely,
			\[
			\ker\mathcal L_{\lambda,u}
			=\spn\{\partial_{x_1}u,\ldots,\partial_{x_N}u\}.
			\]
			Moreover, if the centre of $u$ is at the origin, then
			\[
			\mathcal L_{\lambda,u}:H^1_{\rad}(\R^N)
			\longrightarrow H^{-1}_{\rad}(\R^N)
			\]
			is an isomorphism.
		\end{proposition}
		
		\begin{proof}
			After translating the centre of $u$ to the origin,
			set
			\[
			M=u(0),\qquad A=g(M),\qquad
			v(x)=M^{-1}u(x/\sqrt A).
			\]
			Then $v$ satisfies
			\[
			-\Delta v+\eta v=f(v),\qquad
			\eta=\frac{\lambda}{A},\qquad
			f(t)=t\frac{g(Mt)}A.
			\]
			In particular,
			\[
			f'(t)-\frac{f(t)}t=\frac{P(Mt)}A>0, 
			\qquad t>0 .
			\]
	By Proposition~\ref{sc:radial-criterion}, the linearized
	operator
	\[
	L=-\Delta+\eta-f'(v)
	\]
	has Morse index one and is nondegenerate  in $H^1(\RN)$. Moreover, its restriction to radial
	functions is an isomorphism from $H^1_{\rad}(\R^N)$
	to $H^{-1}_{\rad}(\R^N)$.
	
	Define the unitary dilation on $L^2(\R^N)$ by
	\[
	(U_Aa)(x)=A^{N/4}a(\sqrt A\,x).
	\]
	Since $u(x)=Mv(\sqrt A\,x)$, a direct computation gives
	\begin{equation}\label{36}
		 	U_A^{-1}\mathcal L_{\lambda,u}U_A=AL.
	\end{equation} 
	As $A>0$, this identity shows that
	$\mathcal L_{\lambda,u}$ has Morse index one.
	Moreover,
	\[
	\ker\mathcal L_{\lambda,u}=U_A(\ker L),
	\]
	and
	\[
	U_A(\partial_{x_j}v)
	=\frac{A^{(N-2)/4}}{M}\,\partial_{x_j}u.
	\]
	Consequently,
	\[
	\ker\mathcal L_{\lambda,u}
	=\operatorname{span}
	\{\partial_{x_1}u,\ldots,\partial_{x_N}u\}.
	\]
	
	Finally,
	\[
	\|U_Aa\|_{H^1}^2
	=\|a\|_2^2+A\|\nabla a\|_2^2,
	\]
	so $U_A$ is an isomorphism on $H^1_{\rad}(\R^N)$.
	By duality, it also extends to an isomorphism on
	$H^{-1}_{\rad}(\R^N)$.
By \eqref{36}, we obtain that
	\[
	\mathcal L_{\lambda,u}:
	H^1_{\rad}(\R^N)\longrightarrow H^{-1}_{\rad}(\R^N)
	\]
	is an isomorphism.  
		\end{proof}
		\vskip0.2in
		We conclude this subsection with an elementary fact
		about quadratic forms of Morse index one, which will be used
		in the prescribed-mass analysis.
		
		\begin{lemma}
			\label{sc:index-one-forms}
		Let $H$ be a real Hilbert space and let
		$\qf:H\times H\to\R$ be a continuous symmetric
		bilinear form. Define the associated operator
		$\mathcal A:H\to H^*$ by
		\[
		\langle\mathcal Aa,b\rangle_{H^*,H}
		=\qf[a,b], 
		\qquad a,b\in H .
		\]
	Assume that $\mathcal A$ is an isomorphism and that
	$\qf$ has Morse index one. Write $\qf[a]:=\qf[a,a]$
	and, for $w\in H$, set  
			\[
			w^{\perp_{\qf}}
			=\{a\in H:\qf[a,w]=0\}.
			\]
			Then the following assertions hold:
			\begin{itemize}
				\item[(i)] If $\qf[w]<0$, then
				\[
				\qf[a]>0
				\qquad \text{ for }~~ a\in w^{\perp_{\qf}}\setminus\lbr{0}.
				\]
				\item[(ii)] If $ h\in H\setminus\lbr{0}$ and $\qf[h]=0$,
				then $\qf\geq0$ on $h^{\perp_{\qf}}$, and
				\[
				\{a\in h^{\perp_{\qf}}:\qf[a]=0\}
				=\spn\{h\}.
				\]
			\end{itemize}
		\end{lemma}
		
		\begin{proof}
			(i)  Set $E=w^{\perp_{\qf}}$.
			Since $\qf[w]<0$, we have
			\begin{equation}\label{37}
			 H=\spn\{w\}\oplus E.
			\end{equation} 
			If some $\tilde b\in E$ satisfied $\qf[\tilde b]<0$, then
			\[
			\qf[sw+t\tilde b]
			=s^2\qf[w]+t^2\qf[\tilde b]<0
			\qquad\text{for }(s,t)\ne(0,0),
			\]
			so $\qf$ would be negative definite on the
			two-dimensional subspace $\spn\{w,\tilde b\}$.
			This contradicts the assumption that $\qf$ has
			Morse index one. Hence $\qf$ is nonnegative on $E$.
			
			Now let $a\in E$ satisfy $\qf[a]=0$.
			For every $b\in E$ and $t\in\R$, we have
			\[
			0\leq\qf[a+tb]
			=2t\qf[a,b]+t^2\qf[b].
			\]
			Since this holds for all $t\in\R$, it follows that
			$\qf[a,b]=0$ for every $b\in E$.
			Together with $\qf[a,w]=0$ and the direct sum
			decomposition \eqref{37}, we have 
			\[
			\langle\mathcal Aa,c\rangle_{H^*,H}
			=\qf[a,c]=0
			\qquad\text{for every }c\in H.
			\]
			Thus $\mathcal Aa=0$, and the injectivity of
			$\mathcal A$ implies $a=0$.
			Therefore $\qf[a]>0$ for every $a\in E\setminus\{0\}$,
			proving (i).
			
			(ii) Choose $e\in H$ with $\qf[e]=-1$. By (i), $\qf$ is a positive
			inner product on $e^{\perp_{\qf}}$.
			Write $h=se+x$ with $x\in e^{\perp_{\qf}}$. Since
			$\qf[h]=0$ and $h\ne0$, we have
			\[
			\qf[x]=s^2,\qquad s\ne0.
			\]
			For $a\in h^{\perp_{\qf}}$, we may write $a=te+y$  with $y\in e^{\perp_{\qf}}$. Then 
			we have $\qf[x,y]=st$. By the Cauchy--Schwarz
			inequality in $e^{\perp_{\qf}}$,
			\[
			s^2t^2=\qf[x,y]^2
			\leq\qf[x]\qf[y]=s^2\qf[y].
			\]
			Consequently,
			\[
			\qf[a]=-t^2+\qf[y]\geq0,
			\]
			with equality if and only if $y=(t/s)x$,
			or equivalently $a=(t/s)h$. This completes the proof.
		\end{proof}
    
    \section{Proof of the fixed-frequency classification}
    \label{sc:continuation-section}
    
    Throughout this section, $g$ is the critical sum specified in Theorem~\ref{thm:powers}, that is,
    \[
    g(t) = c_l t^{p_* - 1} + \sum_{j=1}^{l-1} c_j t^{p_j-1}, \qquad t \ge 0,
    \]
    with the coefficients and exponents satisfying that theorem's hypotheses. Pure-power equations are introduced only as auxiliary limiting problems. Here $N\ge5$, $b=4/(N-2)$, $\tau=(N-2)/2$, and
    \begin{equation}\label{sc:structural-hypotheses}
    	\begin{gathered}
    		g(0)=0,\quad g'>0,\quad P(t)=tg'(t),\quad
    		0<a_-\le\frac{tP'(t)}{P(t)}\le b,\\
    		g(t)\sim a_0t^{\alpha_0}\quad(t\downarrow0),
    	\end{gathered}
    \end{equation}
    where $a_0>0$ and $0<\alpha_0<b$.
    Note that $g\in C([0,\infty))\cap C^3((0,\infty))$.
    By Propositions~\ref{propcase6} and \ref{propcase5}, we have $G>0$. Write
    \[
    K(t)=\frac N{t^2}\int_0^t sg(s)\,ds-\tau g(t),\qquad
    L=\lim_{t\to\infty}K(t).
    \]
    For this critical sum,
    \[
    K(t)=\sum_{j=1}^{l-1}c_j\left(\frac{N}{p_j+1}-\tau\right)t^{p_j-1},
    \qquad K(\infty)=\infty.
    \]
    Since $p_j<p_*$ for $j<l$, every displayed coefficient is positive. Thus $L=\infty$. It is clear that $K(0)=0$. Moreover, by Lemma~\ref{geo:structural-lemma}, $K'>0$. Using \eqref{geo:height-bound} and \eqref{geo:bubble-bound}, we deduce that every centred positive solution, with $M=u(0)$ and $A=g(M)$, satisfies
    \begin{equation}\label{sc:height-envelope}
    	c_*K(M/2)\le\lambda<K(M),\qquad
    	v(r)=\frac{u(r/\sqrt A)}M\le(1+d_*r^2)^{-\tau},
    \end{equation}
    where $c_*,d_*>0$ depend only on $N$ and constants $c_j, p_j$.
    
    \begin{proposition}\label{sc:global-theorem}
    	Let $g$ be as before. Then, the equation
    	\begin{equation}\label{sc:original-equation}
    		-\Delta u+\lambda u=ug(u),\qquad
    		0<u\in H^1(\mathbb R^N),
    	\end{equation}
    	has a solution if and only if $\lambda>0$. For every $\lambda > 0$, it has exactly one solution up to translations, which has Morse index one and only the translation modes in its kernel. Moreover, the centred solutions form a $C^1$ map from $(0,\infty)$ to $H^1_{\mathrm{rad}}$.
    \end{proposition}

    \begin{lemma}\label{sc:properness}
    	For every compact $I\Subset(0,\infty)$, the set
    	\[
    	\{(\lambda,u)\in I\times H^1_{\mathrm{rad}}:\ u>0,\quad
    	-\Delta u+\lambda u=ug(u)\}
    	\]
    	is compact in $I\times H^1_{\mathrm{rad}}$.
    \end{lemma}
    
    \begin{proof}
    	Given a sequence $\{(\lambda_n,u_n)\}$ contained in this set, let $M_n = u_n(0)$. By the first formula in \eqref{sc:height-envelope}, we get $0 < \inf_nM_n \le \sup_nM_n < \infty$. Rescaling the envelope in the second formula in \eqref{sc:height-envelope}, we have
    	\[
    	0<u_n(x)\le C(1+d|x|^2)^{-\tau}.
    	\]
    	Hence, $u_n$ is uniformly bounded in $L^2\cap L^\infty$. Together with the Nehari identity
    	\[
    	\|\nabla u_n\|_2^2+\lambda_n\|u_n\|_2^2=\int_{\R^N} u_n^2g(u_n)dx,
    	\]
    	we derive that $u_n$ is bounded in $H^1$. Up to a subsequence, assume that $\lambda_n\to\lambda_*\in I$ and $u_n \to u_*$ locally in $C^2$ and weakly in $H^1$. The limit $u_*$ is nonzero since $u_*(0) > 0$, and satisfies the limiting equation with $\lambda = \lambda_*$. By the maximum principle, we get $u_*>0$. By the uniform decay of $u_n$, we get the strong $L^2$ convergence  and the convergence of $\int_{\R^N} u_n^2g(u_n)dx$. Using the Nehari identity again, we obtain $\|\nabla u_n\|_2 \to \|\nabla u_*\|_2$. Combining the weak convergence yields the strong $H^1$
    	convergence. This completes the proof.
    \end{proof}

    Let $X=H^1_{\mathrm{rad}}(\mathbb R^N)$ and $X'=H^{-1}_{\mathrm{rad}}$.
    It is straightforward to check that
    \begin{equation}\label{sc:global-growth}
    	g(t)+P(t)\le C(t^{\alpha_0}+t^b),\qquad t\ge0.
    \end{equation}
    We also need the derivative asymptotic
    \begin{equation}\label{sc:derivative-asymptotic}
    	P(t)\sim\alpha_0a_0t^{\alpha_0}\qquad(t\downarrow0).
    \end{equation}
    This is \eqref{geo:P-origin}, obtained there from convex difference
    quotients rather than by differentiating the origin remainder.
    
    Define $f_+(t)=t_+g(t_+)$ on all of $\mathbb R$, with
    $f_+'(t)=g(t)+P(t)$ for $t>0$ and zero for $t\le0$.
    This is a $C^1$ scalar function. The Nemytskii map
    \begin{equation}\label{sc:nemytskii}
    	\mathcal N:X\to X',\qquad \mathcal N(u)=f_+(u) 
    \end{equation}
    is well-defined and $C^1$, with derivative $h\mapsto f_+'(u)h$. Moreover,
    \begin{align} \label{def:F}
    	\mathcal F(\lambda,u)=-\Delta u+\lambda u-f_+(u)
    \end{align}
    is jointly $C^1$ on $(0,\infty)\times X$ to $X'$.
    
    At a positive solution to \eqref{sc:original-equation}, $\mathcal F= 0$ and $D_u \mathcal F$ is $L_{\lambda,u}$. Note that the potential $g(u)+P(u)$ is bounded and tends to zero at infinity.
    As in Proposition~\ref{sc:spectral}, the potential is a compact multiplier from $X$ to $X'$, and $L_{\lambda,u}$ is Fredholm of index zero. Proposition~\ref{sc:spectral} proves the  radial kernel is trivial, so $D_u \mathcal F$ is an isomorphism. Applying the implicit function theorem, we obtain a local $C^1$ graph near each positive solution. Any element $(\lambda,u)$ on this local graph is a nontrivial zero of $\mathcal F$. Testing with $u_-$ implies $\|\nabla u_-\|_2^2+\lambda\|u_-\|_2^2=0$. By a regularity argument and the maximum principle, we derive $u > 0$. Thus, elements on the local graph remain in the positive solution class and are therefore  solutions to \eqref{sc:original-equation}.

    \subsection{Existence and uniqueness at low frequency}
    
    Set
    \[
    t_\lambda=(\lambda/a_0)^{1/\alpha_0},\qquad
    n_\lambda(s)=\frac{s_+g(t_\lambda s_+)}\lambda,\qquad
    n_0(s)=s_+^{1+\alpha_0},
    \]
    and let $H_\lambda(w)=-\Delta w+w-n_\lambda(w), \lambda \ge 0$. Without causing ambiguity, we regard $n_\lambda$ both as a scalar function and as its Nemytskii map $X\to X'$. For $w\in X$, let
    \[
    \mathcal A_{\lambda,w}=DH_\lambda(w)
    =-\Delta+1-n_\lambda'(w):X\to X'.
    \]
    It has been known that the equation $-\Delta Q+Q=Q^{1+\alpha_0}$, at the limit case $\lambda = 0$, admits a unique centred
    positive $H^1$ solution $Q$, and
    \[
    L_Q=-\Delta+1-(1+\alpha_0)Q^{\alpha_0}:X\to X'
    \]
    is an isomorphism. Next we address cases for small $\lambda > 0$.
    \begin{lemma}
    	\label{sc:low-frequency-classification}
    	There exists $\lambda_{\rm low}\in(0,\infty)$ such that,
    	for each $0<\lambda<\lambda_{\rm low}$,
    	\eqref{sc:original-equation} has exactly one centred positive solution.
    	Moreover, for every $\epsilon>0$ there exists $\lambda_\epsilon\in(0,\lambda_{\rm low}]$ such that, for every
    	$0<\lambda<\lambda_\epsilon$ and every centred positive solution $u$
    	of \eqref{sc:original-equation}, its rescaling
    	$w(x)=t_\lambda^{-1}u(x/\sqrt\lambda)$ satisfies
    	\begin{align}
    		\|w-Q\|_X+\|w-Q\|_\infty&<\epsilon,
    		\label{sc:low-H1-Linfty}\\
    		\|\mathcal A_{\lambda,w}-L_Q\|_{\mathcal L(X,X')}
    		&<\epsilon.
    		\label{sc:low-linearization}
    	\end{align}
    	After decreasing $\lambda_{\rm low}$ if necessary, all operators $\mathcal A_{\lambda,w}$ are invertible for
    	$0<\lambda<\lambda_{\rm low}$, with the uniform estimate
    	\begin{equation}\label{sc:low-uniform-inverse}
    		\|\mathcal A_{\lambda,w}^{-1}\|_{\mathcal L(X',X)}
    		\leq2\|L_Q^{-1}\|_{\mathcal L(X',X)}.
    	\end{equation}
    \end{lemma}
    
    \begin{proof}
    	For every $\epsilon>0$, choose $\delta>0$ such that for $t \in (0,\delta]$,
    	\[
    	\big|\frac{g(t)}{a_0 t^{\alpha_0}} - 1\big| \le \epsilon, \quad \big|\frac{P(t)}{\alpha_0 a_0 t^{\alpha_0}} -1\big| \le \epsilon.
    	\]
    	For $t > \delta$ we use $g(t)+P(t)\leq C_\delta t^b$. Then, direct computations yield for every
    	$s\in\mathbb R$,
    	\begin{align}
    		|n_\lambda(s)-n_0(s)|
    		&\leq C\epsilon |s|^{1+\alpha_0}
    		+C_\delta\lambda^{b/\alpha_0-1}|s|^{1+b},
    		\label{sc:low-map-bound}\\
    		|n_\lambda'(s)-n_0'(s)|
    		&\leq C\epsilon |s|^{\alpha_0}
    		+C_\delta\lambda^{b/\alpha_0-1}|s|^b.
    		\label{sc:low-derivative-bound}
    	\end{align}
    	Moreover, for every
    	fixed $R<\infty$,
    	\begin{align*}
    		\sup_{\|w\|_X\leq R}
    		\|n_\lambda(w)-n_0(w)\|_{X'}
    		&\leq C_R\epsilon+C_{\delta,R}\lambda^{b/\alpha_0-1},\\
    		\sup_{\|w\|_X\leq R}
    		\|Dn_\lambda(w)-Dn_0(w)\|_{\mathcal L(X,X')}
    		&\leq C_R\epsilon+C_{\delta,R}\lambda^{b/\alpha_0-1}.
    	\end{align*}
    	Since $b/\alpha_0-1>0$, sending $\lambda\downarrow0$ proves the uniform $C^1$ convergence on every bounded $X$-ball.
    	
    	For the moment, we do not assume that positive solutions indeed exist. By \eqref{sc:height-envelope} and the strict increase of $K$, $M=u(0)\to0$ uniformly over all positive solutions as $\lambda\downarrow0$. Since
    	\[
    	K(t)\sim\left(\frac N{\alpha_0+2}-\tau\right)a_0t^{\alpha_0},
    	\]
    	we have $C_1 \lambda\le M^{\alpha_0} \le C_2\lambda$ and $C_3 \lambda\le g(M)\le C_4\lambda$, where $C_1,C_2,C_3,C_4$ are independent of $u$.
    	The rescaling $w(x)=t_\lambda^{-1}u(x/\sqrt\lambda)$ satisfies
    	$H_\lambda(w)=0$. Indeed, in terms of the peak-normalized profile,
    	\[
    	w(x)=\frac{M}{t_\lambda}
    	v\left(\sqrt{g(M)/\lambda}\,x\right),
    	\]
    	so the preceding comparisons and the bubble bound show that
    	\begin{equation}\label{sc:low-envelope}
    		0<w(x)\leq C(1+d|x|^2)^{-\tau},\qquad w(0)\geq c>0,
    	\end{equation}
    	with $C,d,c$ independent of $\lambda$ and of the positive solution.
    	Thus $n_\lambda(w)\leq Cw^{1+\alpha_0}$. Using the Nehari identity we get that $w$ is uniformly bounded in $H^1$.
    	
    	Consider any sequence $\lambda_j\downarrow0$ and any corresponding
    	centred positive solutions $u_j$, whenever such a sequence exists. From above arguments, up to a subsequence $w_j(x)=t_{\lambda_j}^{-1}u_j(x/\sqrt\lambda_j)$ converges weakly in $H^1$ and locally in $C^2$ to a nonzero nonnegative solution of $-\Delta w+w=w^{1+\alpha_0}$. By the maximum principle and the pure-power uniqueness result, the limit is $Q$. In view of the uniform decay of $w_j$, we get the strong $H^1$ convergence. Local uniform convergence, followed as well, yields $L^\infty$ convergence.
    	
    	If the universal assertion \eqref{sc:low-H1-Linfty} failed for some
    	fixed $\epsilon>0$, one could choose $\{\lambda_j\}$ with $\lambda_j \downarrow 0$
    	and corresponding solutions $\{u_j\}$ such that
    	\[
    	\|w_j-Q\|_X+\|w_j-Q\|_\infty \ge \epsilon,
    	\]
    	contradicting the convergence of $w_j$ in $H^1$ and $L^\infty$.
    	
    	 By the uniform convergence of $Dn_\lambda$ to $Dn_0$ on bounded subsets of $X$, the continuity
    	of $Dn_0$, and \eqref{sc:low-H1-Linfty}, we obtain
    	\begin{align*}
    		\|\mathcal A_{\lambda,w}-L_Q\|_{\mathcal L(X,X')}
    		\leq{}&\|Dn_\lambda(w)-Dn_0(w)\|_{\mathcal L(X,X')}\\
    		&+\|Dn_0(w)-Dn_0(Q)\|_{\mathcal L(X,X')}
    		\to0,
    	\end{align*}
    	uniformly over all rescaled positive solutions as $\lambda \downarrow 0$, which proves
    	\eqref{sc:low-linearization}. If this norm is less than
    	$1/(2\|L_Q^{-1}\|)$, one can check that
    	\eqref{sc:low-uniform-inverse} holds.
    	
    	Finally, we prove the existence of exactly one centred positive solution for small $\lambda > 0$. Let $B=L_Q^{-1}$ and $T_\lambda(w)=w-BH_\lambda(w)$.
    	By continuity of $DH_0$, choose $0<\rho<\|Q\|_X/2$ such that
    	\[
    	\sup_{\|w-Q\|_X\leq\rho}
    	\|DH_0(w)-L_Q\|_{\mathcal L(X,X')}
    	\leq\frac1{4\|B\|}.
    	\]
    	Then, the uniform derivative convergence shows
    	$\|DT_\lambda(w)\|_{\mathcal L(X,X)}\leq1/2$ on this ball for
    	all sufficiently small $\lambda>0$. Since $H_\lambda(Q)\to0$,
    	we can also assume $\|T_\lambda(Q)-Q\|_X\leq\rho/2$.
    	Thus $T_\lambda$ maps the closed ball into itself and is a
    	contraction there. It has a unique fixed point $W_\lambda$, which
    	is a zero of $H_\lambda$, and
    	\[
    	\|W_\lambda-Q\|_X\leq2\|BH_\lambda(Q)\|_X\to0.
    	\]
    	Testing $H_\lambda(W_\lambda)=0$ with the negative part of $W_\lambda$ proves
    	$W_\lambda\geq0$. It is clear that $W_\lambda \not\equiv 0$. By regularity and the strong maximum principle we obtain $W_\lambda>0$.
    	Reversing the scaling constructs a centred positive solution of
    	\eqref{sc:original-equation} at every sufficiently small $\lambda > 0$.
    	Conversely, decreasing $\lambda$ if necessary, by the convergence proved in $H^1$ and $L^\infty$, rescaling of every positive solution is in the same contraction ball. Hence it must equal $W_\lambda$.
    	Choosing $\lambda_{\rm low}$ to satisfy these bounds proves the  existence and uniqueness result. After decreasing $\lambda_{\rm low}$ if necessary, we have proved \eqref{sc:low-uniform-inverse}. For each $\epsilon>0$, after reducing the corresponding convergence threshold to be at most $\lambda_{\rm low}$, we also have \eqref{sc:low-H1-Linfty}-\eqref{sc:low-linearization}. The proof is complete.
    \end{proof}
    
    \subsection{Completion of the proof}
    
    \begin{proof}[Proof of Proposition~\ref{sc:global-theorem}]
    	Recall that $\mathcal F$ is given in \eqref{def:F}. Let
    	\[
    	\mathcal S_\lambda = \{u \in X: \mathcal F(\lambda,u)=0, ~ u > 0\}.
    	\]
    	By the Nehari-Pohozaev identity, it is easy to see that $\mathcal S_\lambda = \emptyset$ if $\lambda \le 0$. Next, we consider $\lambda > 0$. Lemma~\ref{sc:properness} yields that $\mathcal S_\lambda$ is compact in $X$. Since $D_u \mathcal F$ is an isomorphism for $u \in \mathcal S_\lambda$, by implicit function theorem we derive that every point in $\mathcal S_\lambda$ is isolated. Hence, $\mathcal S_\lambda$ admits only finite points.
    	
    	If $\mathcal S_{\lambda_*}$ consists of $k$ points, applying the implicit function theorem at each point, we can take $k$ disjoint neighbourhoods of these points with a common
    	frequency interval $(\lambda_*-\epsilon,\lambda_*+\epsilon)$ such that each neighbourhood contains exactly one positive solution for $\lambda \in (\lambda_*-\epsilon,\lambda_*+\epsilon)$. By Lemma~\ref{sc:properness}, after decreasing $\epsilon$ if necessary, $\mathcal S_{\lambda}$ has no other points outside these $k$ neighborhoods for $\lambda \in (\lambda_*-\epsilon,\lambda_*+\epsilon)$. The argument also holds when $k = 0$. Thus
    	$\lambda\mapsto\#\mathcal S_\lambda$, including the possible value
    	zero, is locally constant on $(0,\infty)$. By Lemma~\ref{sc:low-frequency-classification}, $\#\mathcal S_\lambda = 1$ for sufficiently small $\lambda > 0$. Define $\Lambda := \sup\{\bar\lambda > 0: \#\mathcal S_\lambda = 1, ~ \forall 0 < \lambda < \bar\lambda\}$. If $\Lambda < \infty$, $\# S_\lambda = 1$ for $0 < \lambda < \Lambda$. There exists $\epsilon_\Lambda > 0$ such that $\#\mathcal S_\lambda$ is a constant on $(\Lambda - \epsilon_\Lambda,\Lambda + \epsilon_\Lambda)$, thus equals $1$, contradicting the definition of $\Lambda$. Hence, $\Lambda = \infty$. Note that any positive weak solution is radially symmetric up to translations. This proves the existence and uniqueness result when $\lambda > 0$ in Proposition~\ref{sc:global-theorem}. The assertion of $C^1$-dependence on $\lambda$ is a direct consequence of the implicit function theorem. The spectral conclusions hold by Proposition~\ref{sc:spectral}. The proof is complete.
    \end{proof}
    
    \begin{proof}[Proof of Theorem~\ref{thm:powers}]
    	Write $g(t)=\sum_jc_jt^{\alpha_j}$ where $\alpha_j=p_j-1 < b$ for $j<l$ and $\alpha_l=b$. It is readily seen that  $\alpha_1 \le tP'/P \le b$. Near zero, we have
    	$g(t)\sim c_1t^{\alpha_1}$, where $\alpha_1<b$. Moreover,
    	\[
    	K(t)=\sum_{j=1}^{l-1}c_j\left(\frac N{\alpha_j+2}-\tau\right)t^{\alpha_j}
    	\to\infty.
    	\]
    	In view of Proposition~\ref{sc:global-theorem} and the variational characterization established below in Proposition~\ref{var:ground-state}, we complete the proof.
    \end{proof}

    For the critical power sum, set $r_j=p_j+1$, so that
    $2<r_1<\cdots<r_l=2^*$. On $H^1(\mathbb R^N)$ we define
    \begin{align}
    	E(v)&=\frac12\|\nabla v\|_2^2
    	-\sum_{j=1}^l\frac{c_j}{r_j}\|v\|_{r_j}^{r_j},\notag\\
    	S_\lambda(v)&=E(v)+\frac{\lambda}{2}\|v\|_2^2,\qquad
    	A_\lambda(v)=\|\nabla v\|_2^2+\lambda\|v\|_2^2,\notag\\
    	I_\lambda(v)&=\langle S_\lambda'(v),v\rangle
    	=A_\lambda(v)-\sum_{j=1}^l c_j\|v\|_{r_j}^{r_j},\qquad
    	\mathcal N_\lambda=\{v\in H^1\setminus\{0\}:I_\lambda(v)=0\}.
    	\label{var:functionals}
    \end{align}
    Any critical point of $S_\lambda$ solves $-\Delta v+\lambda v=\sum_jc_j|v|^{p_j-1}v$. A least action ground state at frequency $\lambda$ is a nonzero
    critical point of $S_\lambda$ whose action is minimal among all its nonzero critical points. For a positive solution, by the Pohozaev identity we have
    \[
    S_\lambda(u)=\frac1N\|\nabla u\|_2^2,\qquad
    E(u)=S_\lambda(u)-\frac\lambda2\|u\|_2^2.
    \]
    
    \begin{proposition}\label{var:ground-state}
    	Let $N\ge5$, $\lambda>0$, $l\ge2$, $c_j>0$,
    	$1<p_1<\cdots<p_{l-1}<p_l=p_*$, and let $u_\lambda$ be the unique positive centred solution to \eqref{eq:main-powers}. Then,
    	\begin{equation}\label{var:nehari-minimum}
    		d_\lambda:=\inf_{\mathcal N_\lambda}S_\lambda
    		=S_\lambda(u_\lambda)
    		=\min\{S_\lambda(v):v\ne0,\ S_\lambda'(v)=0\}>0,
    	\end{equation}
    	and every least action ground state equals
    	$u_\lambda(\,\cdot-x_0)$ or $-u_\lambda(\,\cdot-x_0)$ for some
    	$x_0\in\mathbb R^N$. In particular $u_\lambda$ is a
    	least action ground state. Moreover, every sign-changing critical point of $S_\lambda$ has action at least $2d_\lambda$.
    	
    	For every $c>0$, the energy in \eqref{var:functionals} satisfies
    	\begin{equation}\label{var:mass-unbounded}
    		\inf\{E(v):v\in H^1(\mathbb R^N),\ \|v\|_2^2=c\}=-\infty.
    	\end{equation}
    \end{proposition}
    \begin{proof}
    	The existence of a ground state at level $d_\lambda > 0$ is a classical result, see, e.g., \cite{ZhangZou}. Let $u$ be a sign-changing critical point of $S_\lambda$. It is readily seen that $u_+, u_- \in \mathcal N_\lambda$, so
    	\[
    	S_\lambda(u) = S_\lambda(u_+) + S_\lambda(u_-) \ge 2d_\lambda.
    	\]
    	Hence, any ground state has a constant sign. By strong maximum principle, it is positive or negative. Multiplying $-1$ if necessary and up to translations, the ground state is $u_\lambda$. Finally, choose $0\ne\varphi\in C_c^\infty$ with
    	$\|\varphi\|_2^2=c$ and set $\varphi_t(x)=t^{N/2}\varphi(tx)$.
    	Then $\|\varphi_t\|_2^2=c$ and as $t\to\infty$,
    	\[
    	E(\varphi_t)=\frac{t^2}{2}\|\nabla\varphi\|_2^2
    	-\sum_j\frac{c_j}{r_j}t^{N(r_j-2)/2}\|\varphi\|_{r_j}^{r_j} \to-\infty,
    	\]
    	which proves \eqref{var:mass-unbounded}.
    \end{proof}
    
    \begin{corollary}\label{var:action-branch}
    	Under the hypotheses of Proposition~\ref{var:ground-state}, viewed as a function of $\lambda$, $d_\lambda$ is $C^2((0,\infty))$. With $\mathfrak m(\lambda)=\|u_\lambda\|_2^2$, it satisfies
    	\begin{equation}\label{var:action-derivative}
    		d_\lambda'=\frac12\|u_\lambda\|_2^2>0,
    		\qquad d_\lambda''=\frac12\mathfrak m'(\lambda).
    	\end{equation}
    	Let $\mathsf S$ denote the sharp constant in the Sobolev inequality and set $\alpha_1=p_1-1$. Then
    	\begin{align}
    		d_\lambda&\sim\frac{c_1^{-2/\alpha_1}}{N}
    		\|\nabla Q_{\alpha_1}\|_2^2
    		\lambda^{2/\alpha_1-\tau} \to 0
    		&&(\lambda\downarrow0),\label{var:action-low}\\
    		d_\lambda&\to
    		\frac1N c_l^{-(N-2)/2}\mathsf S^{N/2}
    		&&(\lambda\to\infty).\label{var:action-high}
    	\end{align}
    \end{corollary}
    \begin{proof}
    	Since $\lambda \mapsto u_\lambda$ is $C^1$ from $(0,\infty)$ into $H^1$ and $S_\lambda'(u_\lambda)=0$,
    	\[
    	\frac d{d\lambda}S_\lambda(u_\lambda)
    	=\frac12\|u_\lambda\|_2^2
    	+\langle S_\lambda'(u_\lambda),\partial_\lambda u_\lambda\rangle
    	=\frac12\|u_\lambda\|_2^2,
    	\]
    	proving \eqref{var:action-derivative}.
    	
    	With $a_0=c_1$ and $\alpha_0=\alpha_1$, Lemma~\ref{sc:low-frequency-classification} yields as $\lambda\downarrow0$,
    	\[
    	u_\lambda(x)=(\lambda/c_1)^{1/\alpha_1}
    	w_\lambda(\sqrt\lambda x),\qquad
    	w_\lambda\to Q_{\alpha_1}\quad\text{in }H^1.
    	\]
    	This, together with $d_\lambda=\|\nabla u_\lambda\|_2^2/N$ and $2/\alpha_1-\tau > 0$, proves \eqref{var:action-low}.
    	
    	As $\lambda \to \infty$, by $\lambda<K(M)$ we deduce that $M=u_\lambda(0)\to\infty$. Note that
    	\[
    	A=g(M)\sim c_lM^b,\qquad
    	\frac{K(M)}{g(M)}\to0,\qquad
    	\frac{g(Mt)}{g(M)}\to t^b
    	\quad\text{uniformly on }[0,1].
    	\]
    	Thus $\eta=\lambda/A\to0$. By Lemma~\ref{geo:normalized-compactness}, up to a subsequence, $v_\lambda=M^{-1}u_\lambda(\,\cdot\,/\sqrt A) \to v_\infty$ strongly in $H^1$, where $v_\infty$ solves $-\Delta v=v^{1+b}$, $v(0)=1$, $v'(0)=0$. Thus $v_\infty = W$ (see \cite{CGS}), the explicit bubble, so
    	\[
    	v_\lambda=M^{-1}u_\lambda(\,\cdot\,/\sqrt A)
    	\to W\quad\text{in }H^1.
    	\]
    	Consequently
    	\[
    	d_\lambda=\frac1N M^2A^{1-N/2}\|\nabla v_\lambda\|_2^2
    	\to\frac1N c_l^{-(N-2)/2}\|\nabla W\|_2^2.
    	\]
    	The Sobolev optimality of $W$ and its equation yield $\|\nabla W\|_2^2=\mathsf S^{N/2}$, which proves \eqref{var:action-high}.
    \end{proof}
    
    The variational minimum in \eqref{var:nehari-minimum} is taken over nonzero solutions, or equivalently over the Nehari manifold. In the full space $H^1$,
    \[
    \langle S_\lambda''(u_\lambda)u_\lambda,u_\lambda\rangle
    =-\sum_j c_j(r_j-2)\|u_\lambda\|_{r_j}^{r_j}<0,
    \]
    so the ground state is not an unconstrained local minimum of the action. At prescribed mass, local minima
    and minima among constrained critical points have their own definitions.
    For the critical double-power equation with $1<q<q_{\rm m}$ at sufficiently small mass,
    Corollary~\ref{app:two-state-energies} and the exact count of two positive
    states imply that the lower-frequency state has the smallest energy
    among positive states of that mass, modulo translations. A comparison
    with all sign-changing constrained critical points at that mass
    requires further information.
    
    \section{Positive solutions with prescribed mass}
    \label{app:double-section}
    
    Throughout this section, we always assume $N\ge5$. We first consider the critical power sum \eqref{eq:main-powers} under the hypotheses of Theorem~\ref{thm:powers}. As Proposition~\ref{sc:global-theorem} proved, \eqref{eq:main-powers} admits no solution when $\lambda \le 0$ and has a unique centred positive solution $u_\lambda$. Moreover, $\lambda\mapsto u_\lambda$ is continuous in $H^1$, and forms a $C^1$ branch. Let $\mathfrak m(\lambda)=\|u_\lambda\|_2^2$. For $c>0$, a positive prescribed-mass state is a pair $(\lambda,u)$ satisfying \eqref{eq:main-powers} and $\|u\|_2^2=c$. Let $\mathcal N_c$ be the set of positive prescribed-mass states
    $(\lambda,[u])$ with $\|u\|_2^2=c$, where $[u]$ denotes the
    translation class of $u$.

    \begin{lemma}\label{app:mass-fibres}
    	The following statements hold.
    	\begin{enumerate}
    		\item[(i)] The map
    		\begin{equation}\label{app:mass-fibre-bijection}
    			\{\lambda\in (0,\infty):\mathfrak m(\lambda)=c\}
    			\to\mathcal N_c,\qquad
    			\lambda\longmapsto(\lambda,[u_\lambda])
    		\end{equation}
    		is a bijection.
    		
    		\item[(ii)] Suppose that $\mathfrak m$ is strictly monotone on $(0,\infty)$.
    		Let
    		\[
    		m_-:=\lim_{\lambda\downarrow0}\mathfrak m(\lambda),\qquad
    		m_+:=\lim_{\lambda \to \infty}\mathfrak m(\lambda),
    		\]
    		with limits in $[0,\infty]$.
    		Then, a positive prescribed-mass state of $c$ exists if and only if
    		\begin{equation}\label{app:monotone-mass-range}
    			\min\{m_-,m_+\}<c<\max\{m_-,m_+\}.
    		\end{equation}
    		For every $c$ in this open interval, both its frequency and its
    		positive profile modulo translations are unique.
    		
    		\item[(iii)] Suppose instead that
    		\[
    		\lim_{\lambda\downarrow0}\mathfrak m(\lambda)
    		=\lim_{\lambda\to \infty}\mathfrak m(\lambda)=0,
    		\]
    		and that $\mathfrak m$ is strictly monotone near $0$ and for sufficiently large $\lambda$.
    		Then there exist $0<\lambda_-<\lambda_+<\infty$ such that
    		$\mathfrak m$ is strictly increasing on $(0,\lambda_-]$ and strictly
    		decreasing on $[\lambda_+,\infty)$. Set 
    		\begin{equation}\label{app:two-state-mass-threshold}
    			c_*:=\min_{\lambda\in[\lambda_-,\lambda_+]}\mathfrak m(\lambda)>0.
    		\end{equation}
    	Then 	every $0<c<c_*$ has exactly two positive prescribed-mass states, with distinct frequencies, one in $(0,\lambda_-)$ and the other in $(\lambda_+,\infty)$.
    	\end{enumerate}
    \end{lemma}
    
    \begin{proof}
    	It is readily seen that (i) holds. Since we assume that $\mathfrak m$ is strictly monotone in (ii), the conclusions follow from the continuity of $\mathfrak m$. Finally, for (iii), since $\lim_{\lambda\downarrow0}\mathfrak m(\lambda)= 0$ and $\mathfrak m(\lambda) > 0$, the strict monotonicity near $0$ implies that $\mathfrak m(\lambda)$ is strictly increasing on $(0,\lambda_-]$ for some $\lambda_- > 0$. Similarly, $\mathfrak m(\lambda)$ is strictly decreasing on $[\lambda_+,\infty)$ for some $\lambda_+ > \lambda_-$. The continuity and positivity of $\mathfrak m$ yield $c_* > 0$. Then the last assertion in (iii) follows.
    \end{proof}
    
    \begin{proposition}
    	\label{app:max-mass}
    	Suppose that
    	\[
    	\lim_{\lambda\downarrow0}\mathfrak m(\lambda)
    	=\lim_{\lambda\to \infty}\mathfrak m(\lambda)=0.
    	\]
    	The maximum mass
    	\begin{equation}\label{app:max-mass-value}
    		c_{\max}:=\max_{\lambda\in(0,\infty)}\mathfrak m(\lambda)\in(0,\infty)
    	\end{equation}
    	is attained at an interior frequency. Moreover, a positive prescribed-mass state of $c$ exists if and only if
    	$c \in (0,c_{\max}]$. More precisely, there exist at least two such states with distinct frequencies for each $0<c<c_{\max}$, at least one at $c=c_{\max}$, and there are none when $c>c_{\max}$.
    	
    	Call $c\in(0,c_{\max})$ \emph{regular} if
    	$\mathfrak m'(\lambda)\ne0$ at every frequency with
    	$\mathfrak m(\lambda)=c$.
    	At every regular $c$ there exist finitely many positive
    	prescribed-mass states, and their number is even. If their
    	frequencies are listed in increasing order, then for some
    	integer $k\ge1$ they satisfy
    	\begin{equation}\label{app:regular-mass-order}
    		0<\lambda_1<\cdots<\lambda_{2k}<\infty,\qquad
    		\mathfrak m'(\lambda_{2j-1})>0,\quad
    		\mathfrak m'(\lambda_{2j})<0
    		\quad(1\le j\le k).
    	\end{equation}
    	The set of regular $c$ is open in $(0,c_{\max})$, and the
    	number of states is locally constant on that set.
    \end{proposition}
    
    \begin{proof}
    	Since $\mathfrak m(\lambda)$ is continuous in $(0,\infty)$, it is readily seen that $c_{\max}$ belongs to $(0,\infty)$, is attained at an interior frequency $\lambda_0 \in (0,\infty)$, and a positive prescribed-mass state of $c$ exists if and only if $c \in (0,c_{\max}]$. Moreover, for each $c \in (0,c_{\max})$, there exist at least two states, with frequencies in $(0,\lambda_0)$ and $(\lambda_0,\infty)$ respectively.
    	
    	Now let $c\in(0,c_{\max})$ be regular. There exists $[a,b]\Subset(0,\infty)$, with
    	$\mathfrak m(a)<c$ and $\mathfrak m(b)<c$, such that every $\lambda$ satisfying $\mathfrak m(\lambda) = c$ belongs to $[a,b]$. Suppose by contradiction that there exists an infinite sequence $\{\lambda_n\} \subset [a,b]$ such that $\mathfrak m(\lambda_n) = c$ for each $n$. Up to a subsequence, $\lambda_n \to \lambda_\infty$ for some $\lambda_\infty \in [a,b]$ and $\mathfrak m(\lambda_\infty) = c$. However, since $\mathfrak m'(\lambda_\infty) \neq 0$, $\mathfrak m(\lambda_n) \neq c$ for sufficiently large $n$, a contradiction. Thus $\{\mathfrak m(\lambda) = c\}$ has finitely many elements. Let $\lambda_1 = \min\{\mathfrak m(\lambda) = c\}$. Since $\mathfrak m(a) < c$, one sees that $\mathfrak m'(\lambda_1) > 0$. For sufficiently small $\epsilon > 0$, we have $\mathfrak m(\lambda_1+\epsilon) > c$. Together with $\mathfrak m(b) < c$, we conclude the existence of a second element in $\{\mathfrak m(\lambda) = c\}$. Let $\lambda_2 = \min\{\mathfrak m(\lambda) = c, ~ \lambda > \lambda_1\}$. Then $\mathfrak m(\lambda) > c$ in $(\lambda_1,\lambda_2)$ and $\mathfrak m'(\lambda_2) < 0$. If $\{\mathfrak m(\lambda) = c\}$ admits other elements, we continue the argument and obtain $\lambda_3, \lambda_4$ such that $\mathfrak m'(\lambda_3) > 0$ and $\mathfrak m'(\lambda_4) < 0$. After finite steps, we prove that the number of elements in $\{\mathfrak m(\lambda) = c\}$ is even and \eqref{app:regular-mass-order} holds.
    	
    	Finally, fix a regular $c$ and let $\{\mathfrak m(\lambda) = c\} = \{\lambda_1,\cdots,\lambda_{2k}\}$. For each $\lambda_i$, we can choose $\epsilon_i > 0$ such that $\mathfrak m'(\lambda) \neq 0$ in $J_i := (\lambda_i - \epsilon_i, \lambda_i + \epsilon_i)$. Let
    	\[
    	\epsilon = \min_{1 \le i \le 2k}\{|\mathfrak m(\lambda_i - \epsilon_i)-\mathfrak m(\lambda_i)|, |\mathfrak m(\lambda_i + \epsilon_i)-\mathfrak m(\lambda_i)|\}.
    	\]
    	By decreasing $\epsilon$ if necessary, we claim that all elements in $\{\mathfrak m(\lambda) = c_*\}$ with $c_* \in (c-\epsilon,c+\epsilon)$ belong to $\bigcup_i J_i$. Otherwise, we can take $c_n \to c$ and $\lambda_n \to \lambda_c$ such that $\mathfrak m(\lambda_n) = c_n$ and $\lambda_n \notin \bigcup_i J_i$ for each $n$. However, since $\mathfrak m(\lambda_c) = c$, we get $\lambda_c = \lambda_i$ for some $1 \le i \le 2k$, so $\lambda_n \to \lambda_i$, a contradiction. Therefore, for every $c_* \in (c-\epsilon,c+\epsilon)$, there exist exactly $2k$ elements in $\{\mathfrak m(\lambda) = c_*\}$ and $c_*$ is regular. This completes the proof.
    \end{proof}
    
    \begin{corollary}
    	\label{app:regular-mass-full-measure} 
    	Suppose that
    	\[
    	\lim_{\lambda\downarrow0}\mathfrak m(\lambda)
    	=\lim_{\lambda\to \infty}\mathfrak m(\lambda)=0.
    	\]
    	Then, for almost every $c \in (0,c_{\max})$, the number of positive prescribed-mass states is finite, even, and locally constant as a function of the mass.
    \end{corollary}
    \begin{proof}
    	It suffices to prove that the image set $\mathfrak m(\mathcal C)$ has zero Lebesgue measure, where
    	\[
    	\mathcal C=\{\lambda\in(0,\infty):\mathfrak m'(\lambda)=0\}.
    	\]
    	Fix a small $c_1 > 0$ and take
    	$(a,b)\Subset(0,\infty)$ such that any $\lambda$ with $2\mathfrak m(\lambda) > c_1$ belongs to $(a,b)$. For $\varepsilon>0$, the open set
    	\[
    	U_\varepsilon
    	=\{\lambda\in(a,b):|\mathfrak m'(\lambda)|<\varepsilon\}
    	\]
    	contains $\mathcal C\cap(a,b)$ and is the union of at most
    	countably many pairwise disjoint open intervals $I_j$.
    	For $x,y\in \overline{I_j}$, we have
    	\[
    	\bigl|\mathfrak m(x)-\mathfrak m(y)\bigr|
    	\le\varepsilon|y-x|,
    	\]
    	so 
    	\[
    	\bigl|\mathfrak m(I_j)\bigr| \le \varepsilon\bigl|I_j\bigr|.
    	\]
    	Note that 
    	$\mathfrak m(\mathcal C\cap(a,b))$ is covered by $\bigcup_j \mathfrak m(I_j)$. Thus its Lebesgue outer measure satisfies
    	\[
    	\bigl|\mathfrak m(\mathcal C\cap(a,b))\bigr|^*
    	\le\sum_j|\mathfrak m(I_j)|
    	\le\varepsilon\sum_j|I_j|
    	\le\varepsilon(b-a).
    	\]
    	Now we derive that
    	\[
    	\bigl|\mathfrak m(\mathcal C)\bigr|^* \le \varepsilon(b-a) + c_1.
    	\]
    	Letting $\varepsilon\downarrow0$ first and then $c_1 \downarrow0$, together with
    	Proposition~\ref{app:max-mass}, we complete the proof.
    \end{proof}
    
    For $0<r<b:=4/(N-2)$, let $Q_r$ be the centred positive solution of
    $-\Delta Q+Q=Q^{1+r}$. Set
    \[
    \tau=\frac{N-2}{2},\qquad
    W(x)=\left(1+\frac{|x|^2}{N(N-2)}\right)^{-\tau},
    \qquad I_s=\int_{\mathbb R^N}W^sdx.
    \]
    The function $W$ is a Sobolev optimizer of the form in Talenti
    \cite{Talenti}.
    The moments $I_s$ used below are finite when $\tau s>N/2$, and
    \begin{equation}\label{app:bubble-moments}
    	I_s=\pi^{N/2}[N(N-2)]^{N/2}
    	\frac{\Gamma(\tau s-N/2)}{\Gamma(\tau s)}.
    \end{equation}

    Let $g$ be stated as in Proposition~\ref{sc:global-theorem} and
    \[
    L_\lambda=-\Delta+\lambda-g(u_\lambda)-P(u_\lambda),
    \qquad \mathcal Q_\lambda[v,w]=\langle L_\lambda v,w\rangle,
    \qquad \mathcal Q_\lambda[v]=\mathcal Q_\lambda[v,v].
    \]
    Recall that $\lambda\mapsto u_\lambda$ is $C^1$ in $H^1_{\rm rad}$, the Morse index of $u_\lambda$ is one, and
    $L_\lambda:H^1_{\rm rad}\to H^{-1}_{\rm rad}$ is an isomorphism. Moreover, we define
    $Z=Nu_\lambda/2+x\cdot\nabla u_\lambda$. Note that $Z\in H^1$ and
    $\langle u_\lambda,Z\rangle=0$.
    
    \begin{lemma}\label{app:slope-lemma}
    	We have
    	\begin{align}
    		\mathfrak m'(\lambda)&=-2\mathcal Q_\lambda[V],
    		\qquad V=L_\lambda^{-1}u_\lambda,\label{app:mass-derivative}\\
    		\mathcal Q_\lambda[Z]
    		&=\frac{N^2}{4}\int_{\R^N} u_\lambda^2
    		\left[\left(2+\frac4N\right)J(u_\lambda)-P(u_\lambda)\right]dx.
    		\label{app:scaling-form}
    	\end{align}
    	If $\mathcal Q_\lambda[Z]<0$, then $\mathfrak m'(\lambda)<0$.
    \end{lemma}
    \begin{proof}
    	Throughout the proof we work in the radial space $H^1_{\mathrm{rad}}(\mathbb R^N)$.
    	Set $h=\partial_\lambda u_\lambda$ and we have
    	\[
    	L_\lambda h=-u_\lambda,\qquad h=-V.
    	\]
    	Then,
    	\[
    	\mathfrak m'(\lambda)
    	=2\int_{\R^N} u_\lambda h dx =-2\int_{\R^N} u_\lambda V dx
    	=-2\langle L_\lambda V,V\rangle
    	=-2\mathcal Q_\lambda[V],
    	\]
    	which proves \eqref{app:mass-derivative}.
    	
    	Direct computations yield
    	\[
    	\int_{\R^N} u_\lambda Z dx
    	=\frac N2\int_{\R^N} u_\lambda^2 dx+\frac12\int_{\R^N} x\cdot\nabla(u_\lambda^2)dx =0.
    	\]
    	Let $f_+(s)=s_+g(s_+)$ and define
    	\[
    	\Phi(s)=\int_0^s f_+(r)\,dr,\qquad
    	\mathcal E_\lambda(z)=\frac12\int_{\R^N}(|\nabla z|^2+\lambda z^2)dx
    	-\int_{\R^N}\Phi(z)dx,\qquad z\in H^1_{\mathrm{rad}}.
    	\]
    	The functional is $C^2$.
    	For the mass-preserving dilation $u_t(x)=t^{N/2}u_\lambda(tx)$,
    	\[
    	\mathcal E_\lambda(u_t)
    	=\frac{t^2}{2}\|\nabla u_\lambda\|_2^2+\frac\lambda2\|u_\lambda\|_2^2
    	-t^{-N}\int_{\R^N} \Phi(t^{N/2}u_\lambda)dx.
    	\]
    	One can check that $t\mapsto\mathcal E_\lambda(u_t)$ is $C^2$.
    	Moreover,
    	$u_t=u_\lambda+(t-1)Z+o_{H^1}(t-1)$. Since $\mathcal E_\lambda'(u_\lambda)=0$,
    	by the Taylor expansion of $\mathcal E_\lambda$ we deduce
    	\[
    	\left.\frac{d^2}{dt^2}\mathcal E_\lambda(u_t)\right|_{t=1}
    	=\mathcal Q_\lambda[Z].
    	\]
    	Set $A=\|\nabla u_\lambda\|_2^2$. Since
    	$s^2J(s)=s^2g(s)-2\Phi(s)$ for $s>0$, we have
    	\[
    	\frac d{dt}\mathcal E_\lambda(u_t)
    	=tA-\frac N{2t}\int_{\R^N} u_\lambda^2J(t^{N/2}u_\lambda)dx.
    	\]
    	At $t=1$, we get
    	\[
    	A=\frac N2\int_{\R^N} u_\lambda^2J(u_\lambda)dx.
    	\]
    	Differentiating once more at $t=1$ and using
    	$sJ'(s)=P(s)-2J(s)$, we derive
    	\begin{align*}
    		\mathcal Q_\lambda[Z]
    		&=A+\frac N2\int_{\R^N} u_\lambda^2J(u_\lambda)dx -\frac{N^2}{4}\int_{\R^N} u_\lambda^3J'(u_\lambda)dx \\
    		&=\frac{N^2}{4}\int_{\R^N} u_\lambda^2
    		\left[\left(2+\frac4N\right)J(u_\lambda)-P(u_\lambda)\right]dx,
    	\end{align*}
    	proving \eqref{app:scaling-form}.
    	
    	Suppose now that $\mathcal Q_\lambda[Z]<0$.
    	Applying Lemma~\ref{sc:index-one-forms} (i) with $w=Z$, for each $0 \neq v \in Z^{\perp_{\mathcal Q_\lambda}}$, we obtain $\mathcal Q_\lambda[v] > 0$. Since
    	\[
    	\mathcal Q_\lambda[V,Z]=\langle u_\lambda,Z\rangle=0,
    	\qquad V\ne0,
    	\]
    	we get $\mathcal Q_\lambda[V]>0$ and hence
    	$\mathfrak m'(\lambda)<0$.
    \end{proof}

    \begin{proof}[Proof of Theorem~\ref{cor:mass}]
    	Set $\alpha_j=p_j-1$, $r_j=p_j+1$, and $\gamma=2/\alpha_1-N/2$.
    	By Corollary~\ref{var:action-branch},
    	\begin{align}
    		\mathfrak m(\lambda)&\sim c_1^{-2/\alpha_1}\|Q_{\alpha_1}\|_2^2
    		\lambda^\gamma
    		&&(\lambda\downarrow0),\label{app:mixture-low-mass}\\
    		\mathfrak m(\lambda)&\sim c_l^{-N/2}\|W\|_2^2 M^{-b}
    		\to0
    		&&(\lambda\to\infty),\label{app:mixture-high-mass}
    	\end{align}
    	where $M=u_\lambda(0)\to\infty$ as $\lambda\to\infty$. Indeed, for
    	$A=g(M)\sim c_lM^b$ and $v=M^{-1}u_\lambda(\,\cdot\,/\sqrt A)$,
    	we have $v\to W$ in $H^1$ as $\lambda\to\infty$, and
    	$\mathfrak m=M^2A^{-N/2}\|v\|_2^2$.
    	
    	Let $Z=Nu_\lambda/2+x\cdot\nabla u_\lambda$ and
    	$\gamma_j=N(p_j-1)/2$. By \eqref{app:scaling-form},
    	\begin{equation}\label{app:mixture-scaling}
    		\mathcal Q_\lambda[Z]
    		=\sum_{j=1}^l\frac{c_j\gamma_j(2-\gamma_j)}{p_j+1}
    		\int_{\R^N} u_\lambda^{p_j+1}dx.
    	\end{equation}
    	If $p_1\ge q_{\rm m}$, $\mathcal Q_\lambda[Z] < 0$. Then, by Lemma~\ref{app:slope-lemma}, we get $\mathfrak m'<0$. By \eqref{app:mixture-low-mass}, as $\lambda \downarrow 0$, $\mathfrak m(\lambda) \to \infty$ when $p_1>q_{\rm m}$, and
    	\[
    	\mathfrak m(\lambda) \to c_Q=c_1^{-N/2}\|Q_{4/N}\|_2^2
    	\]
    	when $p_1=q_{\rm m}$.
    	Together with \eqref{app:mixture-high-mass}, by Lemma~\ref{app:mass-fibres} (ii) we prove the uniqueness result in the stated range.
    	
    	Suppose $p_1<q_{\rm m}$, in which case $\gamma>0$ and $\mathfrak m(\lambda) \to 0$ as $\lambda \downarrow 0$. In view of Lemma~\ref{app:mass-fibres} (iii) and Proposition~\ref{app:max-mass}, to complete the proof, it remains to prove that $\mathfrak m$ is strictly monotone near $0$ and for sufficiently large $\lambda$. For each $j<l$, as $\lambda \to \infty$
    	\[
    	\frac{\int_{\R^N} u_\lambda^{p_j+1}dx}{\int_{\R^N} u_\lambda^{p_l+1}dx}
    	=M^{p_j-p_l}\frac{\int_{\R^N} v^{p_j+1}dx}{\int_{\R^N} v^{p_l+1}dx}
    	\to0.
    	\]
    	By \eqref{app:mixture-scaling}, $\mathcal Q_\lambda[Z] < 0$ for sufficiently  large $\lambda$. Then, Lemma~\ref{app:slope-lemma} yields $\mathfrak m'<0$ at these frequencies.
    	
    	For small $\lambda$, set
    	\begin{gather*}
    		w_\lambda=(c_1/\lambda)^{1/\alpha_1}
    		u_\lambda(\,\cdot\,/\sqrt\lambda),\\
    		\varepsilon_j(\lambda)
    		=c_jc_1^{-\alpha_j/\alpha_1}\lambda^{\delta_j},\qquad
    		\delta_j=\frac{\alpha_j-\alpha_1}{\alpha_1}>0
    		\quad(2\le j\le l).
    	\end{gather*}
    	Then $w_\lambda\to Q_{\alpha_1}$ in $H^1$ and
    	\[
    	-\Delta w+w=w^{p_1}+\sum_{j=2}^l\varepsilon_jw^{p_j}.
    	\]
    	Let $\boldsymbol\varepsilon = (\varepsilon_2,\cdots,\varepsilon_l) \in \mathbb R^{l-1}$. Consider the map 
        \[
        \R^{l-1} \times H^1_{\rm rad}\to H^{-1}_{\rm rad}, \qquad (\boldsymbol\varepsilon, w) \mapsto -\Delta w + w - (w_+)^{p_1} - \sum_{j=2}^l \varepsilon_j(w_+)^{p_j}.
        \]
        Near $(\boldsymbol 0,Q_{\alpha_1})$, using an implicit function argument we get a $C^1$ family $w=w(\boldsymbol\varepsilon)$ on a neighbourhood of zero, solving the equation. For sufficiently small $\lambda$, $w_\lambda = w(\boldsymbol\varepsilon)$ with $\varepsilon_j(\lambda)
    	=c_jc_1^{-\alpha_j/\alpha_1}\lambda^{\delta_j}$.
    	Writing $C(\boldsymbol\varepsilon)=\|w(\boldsymbol\varepsilon)\|_2^2$, we obtain
    	\begin{equation}\label{app:mixture-low-derivative}
    		\mathfrak m'(\lambda) = c_1^{-2/\alpha_1}\lambda^{\gamma-1}
    		\left[\gamma C(\boldsymbol\varepsilon(\lambda))
    		+\sum_{j=2}^l\delta_j\varepsilon_j(\lambda)
    		\partial_j C(\boldsymbol\varepsilon(\lambda))\right] =  c_1^{-2/\alpha_1}\lambda^{\gamma-1}(\gamma\|Q_{\alpha_1}\|_2^2 + o(1)), \qquad \lambda \downarrow 0,
    	\end{equation}
    	since $\partial_j C$ is bounded near zero. Hence, $\mathfrak m'>0$ for sufficiently small $\lambda > 0$.
    \end{proof}
    
    We further prove more precise formulas for the double-power equation
    \begin{equation}\label{app:double-equation}
    	-\Delta u+\lambda u=u^p+u^q,\quad 1<q<p=p_*,\quad u>0,\quad u\in H^1(\mathbb R^N).
    \end{equation}
    The preceding arguments yield the following result for this equation.
    
    \begin{theorem}\label{app:double-mass}
    	Let $N \ge 5$ and
    	\[
    	\kappa_q=\frac N{q+1}-\tau,\qquad
    	d_q=\kappa_q\frac{I_{q+1}}{I_2}>0.
    	\]
    	The branch of \eqref{app:double-equation} satisfies
    	\begin{align}
    		\lambda^{-1/(q-1)}u_\lambda(\,\cdot\,/\sqrt\lambda)
    		&\to Q_{q-1} &&\text{in }H^1,
    		&&\lambda\downarrow0,\label{app:double-low}\\
    		M^{-1}u_\lambda(\,\cdot\,/\sqrt A)
    		&\to W &&\text{in }H^1,
    		&&\lambda\to\infty,\label{app:double-high}
    	\end{align}
    	where $M=u_\lambda(0)$ and $A=M^{p-1}+M^{q-1}$, and we have
    	\begin{align}
    		\mathfrak m(\lambda)&\sim
    		\|Q_{q-1}\|_2^2\lambda^{2/(q-1)-N/2}
    		&&(\lambda\downarrow0),\label{app:double-low-mass}\\
    		\mathfrak m(\lambda)&\sim I_2d_q^{b/(q-1)}
    		\lambda^{-b/(q-1)}
    		&&(\lambda\to\infty).\label{app:double-high-mass}
    	\end{align}
    	Moreover, the following conclusions hold.
    	\begin{enumerate}
    		\item If $q>q_{\rm m}$, then $\mathfrak m'<0$ for $\lambda > 0$ and there exists exactly one positive prescribed-mass state at every $c > 0$.
    		\item If $q=q_{\rm m}$, then $\mathfrak m'<0$ for $\lambda > 0$ and there exists exactly one positive prescribed-mass state at $0< c <\|Q_{q-1}\|_2^2$, and no such state exists for   $c \ge \|Q_{q-1}\|_2^2$.
    		\item If $1<q<q_{\rm m}$, there exists $c_*>0$ such that there are exactly two
    		positive prescribed-mass states at $0<c<c_*$, with distinct frequencies.
    	\end{enumerate}
    	In case~\textup{(3)}, there exists a finite maximum mass
    	$c_{\max}=\max_{\lambda>0}\mathfrak m(\lambda)>0$ such that
    	there exist at least two states at $0<c<c_{\max}$, at least one at $c = c_{\max}$, and no state at $c > c_{\max}$.
    	For every regular $c\in(0,c_{\max})$, in the sense of
    	Proposition~\ref{app:max-mass}, the number of states is finite and even, and the regular $c$ forms an open set and is almost everywhere in $(0,c_{\max})$.
    \end{theorem}
    
    The prescribed-mass conclusions of Theorem~\ref{app:double-mass}
    are summarized in Table~\ref{tab:double-mass-classification}.
    Throughout the table, $c=\|u\|_2^2$, $q_{\mathrm m}=1+4/N$, and
    $c_Q=\|Q_{q-1}\|_2^2$ in the case $q=q_{\mathrm m}$.
    A state means a pair $(\lambda,u)$. Two pairs are identified exactly when their multipliers agree and their profiles differ by a translation.
    
    \begin{table}[htbp]
    	\centering
    	\caption{Positive prescribed-mass states for the critical double-power equation,
    		$N\ge5$ and $1<q<p_*$.}
    	\label{tab:double-mass-classification}
    	\small
    	\begin{tabular}{@{}p{0.23\textwidth}p{0.28\textwidth}p{0.37\textwidth}@{}}
    		\toprule
    		Lower exponent & Prescribed mass & Number of states \\
    		\midrule
    		$q>q_{\mathrm m}$ & Every $c>0$ & Exactly one \\
    		$q=q_{\mathrm m}$ & $0<c<c_Q$ & Exactly one \\
    		$q=q_{\mathrm m}$ & $c\ge c_Q$ & None \\
    		$1<q<q_{\mathrm m}$ & $0<c<c_*$ & Exactly two \\
    		$1<q<q_{\mathrm m}$ & $0<c<c_{\max}$ & At least two \\
    		$1<q<q_{\mathrm m}$ & $c=c_{\max}$ & At least one \\
    		$1<q<q_{\mathrm m}$ & $c>c_{\max}$ & None \\
    		\bottomrule
    	\end{tabular}
    \end{table}

    Suppose $1<q<q_{\rm m}$ and set $\gamma_q=N(q-1)/2\in(0,2)$.
    The scaling quadratic form of \eqref{app:double-equation} is
    \begin{equation}\label{app:S}
    	S(\lambda)=\mathcal Q_\lambda[Z]
    	=\frac{\gamma_q(2-\gamma_q)}{q+1}B_q-(p-1)B_p,
    \end{equation}
    where
    \[
    B_j(\lambda) = \int_{\R^N}u_\lambda^{j+1}dx, \qquad j = p,q.
    \]
    We can show that $S(\lambda)$ admits a unique zero, above which $\mathfrak m'<0$.
    
    \begin{proposition}\label{app:scaling-cutoff}
    	There exists exactly one $\lambda_{\rm sc}>0$ at which $S=0$. Moreover, $S(\lambda)>0$ for $0 < \lambda < \lambda_{\rm sc}$, $S(\lambda)<0$ for $\lambda > \lambda_{\rm sc}$, and
    	$\mathfrak m'(\lambda)<0$ for $\lambda\geq\lambda_{\rm sc}$.
    \end{proposition}
    \begin{proof}
    	Let $h=\partial_\lambda u_\lambda$, $A_1=\int_{\R^N} u_\lambda^ph dx$ and $A_2=\int_{\R^N} u_\lambda^qh dx$.
    	Since $Lh=-u_\lambda$, together with
    	\[
    	Lu_\lambda=-(p-1)u_\lambda^p-(q-1)u_\lambda^q,
    	\qquad LZ=-2\lambda u_\lambda-(p-1)u_\lambda^p+(2-\gamma_q)u_\lambda^q,
    	\]
    	we get
    	\[
    	(p-1)A_1+(q-1)A_2=\mathfrak m,
    	\qquad -(p-1)A_1+(2-\gamma_q)A_2=\lambda\mathfrak m'.
    	\]
    	Consequently
    	\[
    	A_1=\frac{(2-\gamma_q)\mathfrak m-(q-1)\lambda\mathfrak m'}{2(p-q)},
    	\qquad A_2=\frac{(p-1)(\mathfrak m+\lambda\mathfrak m')}{2(p-q)}.
    	\]
    	Since $B_j'=(j+1)\int_{\R^N} u_\lambda^jh dx$, differentiation of \eqref{app:S} yields
    	\begin{align} \label{app:S-prime}
    		S'=\frac{p+1}{2}
    		[\gamma_q\lambda\mathfrak m'-(2-\gamma_q)\mathfrak m].
    	\end{align}
    	Note that
    	$\mathfrak m=O(\lambda^\gamma)$ with
    	$\gamma=2/(q-1)-N/2>0$,
    	$B_q=O(\lambda^{\gamma+1})$ and $B_p=o(B_q)$.
    	Thus $S(0_+)=0$ and integration yields \begin{align} \label{app:S-area}
    		S=(p+1)\left[\frac{\gamma_q}{2}\lambda\mathfrak m(\lambda)
    		-\int_0^\lambda\mathfrak m(s)\,ds\right].
    	\end{align}
    	
    	We claim that $\mathfrak m'\geq0$ implies $S>0$.
    	If $\mathfrak m'>0$, then
    	$\mathcal Q[h]=-\mathfrak m'/2<0$ and
    	$h^{\perp_{\mathcal Q}}=\mathcal T
    	:=\{a\in H^1_{\mathrm{rad}}:\langle u_\lambda,a\rangle=0\}$.
    	Since $0 \neq Z\in\mathcal T$,
    	by Lemma~\ref{sc:index-one-forms} (i) we obtain $S=\mathcal Q[Z]>0$.
    	If $\mathfrak m'=0$,
    	$\mathcal Q[h]=0$. Since $Lh=-u_\lambda$, $h\ne0$. By Lemma~\ref{sc:index-one-forms} (ii),
    	$\mathcal Q$ is nonnegative on
    	$\mathcal T=h^{\perp_{\mathcal Q}}$, and equality holds only on
    	$\operatorname{span}\{h\}$. Consequently, if $S=0$, then
    	$Z=dh$ for some scalar $d$. Thus
    	\[
    	-(p-1)u_\lambda^{p-1}+(2-\gamma_q)u_\lambda^{q-1}=2\lambda-d,
    	\]
    	a contradiction since the left-hand side is not a constant. Hence, $S>0$ also in this case. The claim is proved.
    	
    	It follows that $S\leq0$ implies $\mathfrak m'<0$. By \eqref{app:S-prime}, $S'<0$ at every zero of $S$.
    	It is straightforward to check that
    	$S>0$ near zero and $S<0$ at sufficiently large $\lambda$. Thus $S$ admits a unique zero $\lambda_{\rm sc} \in  (0,\infty)$. Moreover, $S(\lambda)>0$ for $0 < \lambda < \lambda_{\rm sc}$, $S(\lambda)<0$ for $\lambda > \lambda_{\rm sc}$. Finally, for $\lambda \ge \lambda_{\rm sc}$, $S \le 0$, so $\mathfrak m'<0$. The proof is complete.
    \end{proof}

    \section{Constrained types and small-mass profiles}
    \label{app:profiles-decay-section}
    
    Throughout this section we consider critical double power equation \eqref{app:double-equation} in
    $N\geq5$, with $p=p_*$, $1<q<p$, $b=p-1$, $u_\lambda$, $\mathfrak m$,
    $Q_r$, $W$, $I_s$ and $d_q$ as in Section~\ref{app:double-section}. Define the radial mass sphere and energy
    \begin{gather*}
    	\mathcal M_c=\{z\in H^1_{\mathrm{rad}}(\mathbb R^N):\|z\|_2^2=c\},\\
    	E(z)=\frac12\int_{\R^N} |\nabla z|^2 dx
    	-\frac1{p+1}\int_{\R^N} |z|^{p+1} dx
    	-\frac1{q+1}\int_{\R^N}|z|^{q+1}dx.
    \end{gather*}
    Let $u=u_\lambda$ be the centred positive solution of \eqref{app:double-equation}, $c=\|u\|_2^2$, $h=\partial_\lambda u$, and
    \[
    \mathcal T_\lambda
    =\{a\in H^1_{\mathrm{rad}}(\mathbb R^N):\langle u,a\rangle_{L^2}=0\}.
    \]
    The constrained Hessian of $E$ at $u$ is
    $\mathcal Q_\lambda|_{\mathcal T_\lambda}$. The Morse index of $\mathcal Q_\lambda|_{\mathcal T_\lambda}$ is defined by
    \[
    \sup\big\{\dim H: H \subset \mathcal T_\lambda, ~ \mathcal Q_\lambda(a) < 0 ~ \forall a \in H \setminus \{0\}\big\},
    \]
    and the radical is given as
    \[
    \big\{a \in \mathcal T_\lambda: \mathcal Q_\lambda[a,b]=0 ~ \forall b\in\mathcal T_\lambda\big\}.
    \]
    
    \begin{proposition}\label{app:constrained-type}
    	The following conclusions hold.
    	\begin{enumerate}
    		\item[(i)] If $\mathfrak m'(\lambda)>0$, then there exists
    		$c_\lambda>0$ such that
    		\begin{align} \label{eqcoercivity}
    			\mathcal Q_\lambda[a]\ge c_\lambda\|a\|_{H^1}^2
    			\qquad(a\in\mathcal T_\lambda).
    		\end{align}
    		Consequently, $u$ is a strict local minimum of $E$ on $\mathcal M_c$.
    		\item[(ii)] If $\mathfrak m'(\lambda)<0$, then
    		$\mathcal Q_\lambda|_{\mathcal T_\lambda}$ has Morse index one and
    		trivial radical. Moreover, $u$ is a saddle point of $E$ on $\mathcal M_c$.
    		\item[(iii)] If $\mathfrak m'(\lambda)=0$, then
    		$\mathcal Q_\lambda|_{\mathcal T_\lambda}$ is nonnegative and
    		its radical is exactly $\operatorname{span}\{h\}$.
    	\end{enumerate}
    \end{proposition}
    
    \begin{proof}
    	The centred positive solutions form a $C^1$ branch parameterized by $\lambda \in (0,\infty)$ in $H^1_{\mathrm{rad}}$, are nondegenerate and have Morse index one. Recall that
    	\[
    	L_\lambda h=-u,\qquad h\ne0,\qquad
    	\mathcal Q_\lambda[h]=-\frac12\mathfrak m'(\lambda),\qquad
    	\mathcal T_\lambda=h^{\perp_{\mathcal Q_\lambda}}.
    	\]
    	If $\mathfrak m'>0$, Lemma~\ref{sc:index-one-forms} (i) yields the strict positivity of $\mathcal Q_\lambda$ on $\mathcal T_\lambda$. Next, we verify \eqref{eqcoercivity}.
    	Write
    	\[
    	\mathcal Q_\lambda[a]
    	=\int_{\R^N}(|\nabla a|^2+\lambda a^2)dx-\int_{\R^N} U_\lambda a^2dx,
    	\qquad U_\lambda=pu^{p-1}+qu^{q-1}.
    	\]
    	Suppose by contradiction that there exists $\{a_n\}\subset\mathcal T_\lambda$
    	with $\|a_n\|_{H^1}=1$ and $\mathcal Q_\lambda[a_n]\to0$.
    	Up to a subsequence, assume that $a_n\rightharpoonup a$ weakly in $H^1$ and
    	$\int_{\R^N} U_\lambda a_n^2 dx \to\int_{\R^N} U_\lambda a^2dx$. In the last convergence, we have used that $U_\lambda$ is bounded and tends to zero at infinity. If $a = 0$, we get $\int_{\R^N}(|\nabla a_n|^2+\lambda a_n^2)dx\to0$, a contradiction since $\int_{\R^N}(|\nabla a_n|^2+ a_n^2)dx = 1$ and $\lambda > 0$. Thus $a \neq 0$. Note that $\mathcal T_\lambda$ is weakly closed, so $a\in\mathcal T_\lambda$. Hence, $\mathcal Q_\lambda[a] > 0$. However, by the weak lower semicontinuity we derive
    	$\mathcal Q_\lambda[a]\le0$, a contradiction, proving \eqref{eqcoercivity}. Using the Taylor expansion we obtain that $u$ is a strict local minimum of $E$ on $\mathcal M_c$ immediately.
    	
    	If $\mathfrak m'<0$, then $\mathcal Q_\lambda[h]>0$ and 
    	\[
    	H^1_{\mathrm{rad}}
    	=\mathcal T_\lambda\oplus\operatorname{span}\{h\}.
    	\]
    	On the one hand, since $u$ has Morse index one, $\mathcal Q_\lambda$ is not nonnegative on $\mathcal T_\lambda$. On the other hand, if $\mathcal T_\lambda$ admits a two-dimensional negative subspace of $\mathcal Q_\lambda$, the Morse index of $u$ is at least two, a contradiction. Hence, $\mathcal Q_\lambda|_{\mathcal T_\lambda}$ has Morse index one. Let
    	$a\in\mathcal T_\lambda$ be such that $\mathcal Q_\lambda[a,b]=0 ~ \forall b\in\mathcal T_\lambda$. By definitions of $\mathcal Q_\lambda$ and $\mathcal T_\lambda$, for some $\kappa \in \R$,
    	\[
    	L_\lambda a=\kappa u,\qquad
    	a=\kappa L_\lambda^{-1}u=-\kappa h.
    	\]
    	Thus
    	\[
    	0 = \kappa \langle u,h \rangle_{L^2} = -\kappa \mathcal Q_\lambda[h] = \frac12\kappa m',
    	\]
    	implying $\kappa = 0$. This shows that $\mathcal Q_\lambda|_{\mathcal T_\lambda}$ has trivial radical.
    	
    	Next, we check $u$ is a saddle point. The energy $E$ is $C^2$. Moreover, $E'(u)=-\lambda u$,
    	so $u$ is a critical point of $E|_{\mathcal M_c}$. For $a\in\mathcal T_\lambda$ with $\|a\|_2^2<c$, we define
    	\[
    	u_a=\left(1-\frac{\|a\|_2^2}{c}\right)^{1/2}u+a \in \mathcal M_c.
    	\]
    	By the Taylor expansion we get
    	\[
    	E(u_a)-E(u)=\frac12\mathcal Q_\lambda[a]
    	+o(\|a\|_{H^1}^2).
    	\]
    	Together with $\mathcal Q_\lambda|_{\mathcal T_\lambda}$ having Morse index one and trivial radical, we conclude that $u$ is a saddle point of $E$ on $\mathcal M_c$.
    	
    	Finally, if $\mathfrak m'=0$, $\mathcal Q_\lambda[h] = 0$. Since $h\ne0$
    	and $\mathcal T_\lambda=h^{\perp_{\mathcal Q_\lambda}}$,
    	Lemma~\ref{sc:index-one-forms} (ii) yields (iii).
    \end{proof}

    \begin{corollary}
    	\label{app:regular-mass-constrained-types}
    	Let $1<q<q_{\mathrm m}$ and
    	$c\in(0,c_{\max})$ be regular. List frequencies of the positive prescribed-mass states in increasing order as
    	$\lambda_1<\cdots<\lambda_{2k}$, with $k\ge1$. For each $1 \le j \le k$, $u_{\lambda_{2j-1}}$ is a nondegenerate strict local minimum of $E$ on $\mathcal M_c$,  and $u_{\lambda_{2j}}$ is a nondegenerate constrained saddle point with Morse index one of $E$ on $\mathcal M_c$.
    \end{corollary}
    \begin{proof}
    	Combining Proposition~\ref{app:max-mass} and 
    	Proposition~\ref{app:constrained-type} (i), (ii), we can complete the proof.
    \end{proof}
    
    \begin{proposition}
    	\label{app:two-state-profiles}
    	Let $1<q<q_{\mathrm m}$ and set
    	\[
    	Q=Q_{q-1},\qquad
    	\gamma=\frac2{q-1}-\frac N2>0,\qquad
    	K_0=\|Q\|_2^2,\qquad
    	K_\infty=I_2d_q^{\,b/(q-1)}.
    	\]
    	Then, there exists $c_{\mathrm{two}}>0$ such that, for every
    	$0<c<c_{\mathrm{two}}$, there are exactly two positive prescribed-mass states
    	of $c$, having unique centred representatives
    	\[
    	(\lambda_{\mathrm{lo}}(c),U_{\mathrm{lo},c}),\qquad
    	(\lambda_{\mathrm{hi}}(c),U_{\mathrm{hi},c}),
    	\qquad \lambda_{\mathrm{lo}}(c)<\lambda_{\mathrm{hi}}(c).
    	\]
    	The two frequency functions are $C^1$ on $(0,c_{\mathrm{two}})$,
    	with
    	\[
    	\lambda_{\mathrm{lo}}'(c)>0,\qquad
    	\lambda_{\mathrm{hi}}'(c)<0.
    	\]
    	The centred profiles depend $C^1$ on $c$ as $H^1_{\mathrm{rad}}$
    	functions. As $c\downarrow0$,
    	\begin{align}
    		\lambda_{\mathrm{lo}}(c)
    		&\sim \left(\frac{c}{K_0}\right)^{1/\gamma},
    		\label{app:two-state-low-frequency}\\
    		\lambda_{\mathrm{hi}}(c)
    		&\sim \left(\frac{K_\infty}{c}\right)^{(q-1)/b}
    		=d_q\left(\frac{I_2}{c}\right)^{(q-1)/b}.
    		\label{app:two-state-high-frequency}
    	\end{align}
    	Writing $M_{\mathrm{lo}}(c)=U_{\mathrm{lo},c}(0)$ and
    	$M_{\mathrm{hi}}(c)=U_{\mathrm{hi},c}(0)$, one has
    	\begin{align}
    		M_{\mathrm{lo}}(c)
    		&\sim Q(0)\lambda_{\mathrm{lo}}(c)^{1/(q-1)}
    		\sim Q(0)\left(\frac{c}{K_0}\right)^{1/[\gamma(q-1)]},
    		\label{app:two-state-low-peak}\\
    		M_{\mathrm{hi}}(c)
    		&\sim\left(\frac{I_2}{c}\right)^{1/b}.
    		\label{app:two-state-high-peak}
    	\end{align}
    	Define
    	\[
    	\rho_{\mathrm{lo}}(c)=\lambda_{\mathrm{lo}}(c)^{-1/2},\qquad
    	A_{\mathrm{hi}}(c)=M_{\mathrm{hi}}(c)^b
    	+M_{\mathrm{hi}}(c)^{q-1},\qquad
    	\rho_{\mathrm{hi}}(c)=A_{\mathrm{hi}}(c)^{-1/2}.
    	\]
    	Then, as $c\downarrow0$,
    	\begin{align}
    		\rho_{\mathrm{lo}}(c)
    		&\sim\left(\frac{K_0}{c}\right)^{1/(2\gamma)}\to\infty,
    		\label{app:two-state-low-scale}\\
    		\rho_{\mathrm{hi}}(c)
    		&\sim\left(\frac{c}{I_2}\right)^{1/2}\to0,
    		\label{app:two-state-high-scale}
    	\end{align}
    	and strongly in $H^1(\mathbb R^N)$ and in
    	$C^2_{\mathrm{loc}}(\mathbb R^N)$,
    	\begin{align}
    		\lambda_{\mathrm{lo}}(c)^{-1/(q-1)}
    		U_{\mathrm{lo},c}(\rho_{\mathrm{lo}}(c)\,\cdot\,)
    		&\to Q,
    		\label{app:two-state-low-profile}\\
    		M_{\mathrm{hi}}(c)^{-1}
    		U_{\mathrm{hi},c}(\rho_{\mathrm{hi}}(c)\,\cdot\,)
    		&\to W.
    		\label{app:two-state-high-profile}
    	\end{align}
    \end{proposition}
    
    \begin{proof} Theorem~\ref{app:double-mass} yields $\mathfrak m$ tends to zero as both $\lambda\downarrow 0$ and $\lambda \to \infty$. By Lemma~\ref{app:mass-fibres} (iii) and the proof of Theorem~\ref{cor:mass}, there exist
    	$0<\lambda_-<\lambda_+$ such that $\mathfrak m'>0$ on
    	$(0,\lambda_-]$,  and $ \mathfrak m'<0$ on $[\lambda_+,\infty)$.
    	Moreover, choosing
    	\[
    	0<c_{\mathrm{two}}\le
    	\min_{\lambda\in[\lambda_-,\lambda_+]}\mathfrak m(\lambda),
    	\]
    	for every $0<c<c_{\mathrm{two}}$, there exist exactly two positive prescribed-mass states, one with frequency $\lambda_{\mathrm{lo}}(c)$ in
    	$(0,\lambda_-)$ and one with frequency $\lambda_{\mathrm{hi}}(c)$ in
    	$(\lambda_+,\infty)$. By the inverse function theorem, we derive
    	\[
    	\lambda_{\mathrm{lo}}'(c)
    	=\frac1{\mathfrak m'(\lambda_{\mathrm{lo}}(c))}>0,\qquad
    	\lambda_{\mathrm{hi}}'(c)
    	=\frac1{\mathfrak m'(\lambda_{\mathrm{hi}}(c))}<0.
    	\] Denote $U_{\mathrm{lo},c}=u_{\lambda_{\mathrm{lo}}(c)}$
    	and $U_{\mathrm{hi},c}=u_{\lambda_{\mathrm{hi}}(c)}$. As $H^1_{\mathrm{rad}}$ functions on $c \in (0,c_{\mathrm{two}})$, both $U_{\mathrm{lo},c}$ and $U_{\mathrm{hi},c}$ are $C^1$.
    	
    	As $c \downarrow 0$, 
    	\[
    	\lambda_{\mathrm{lo}}(c)\to0,\qquad
    	\lambda_{\mathrm{hi}}(c)\to\infty
    	\qquad(c\downarrow0).
    	\]
    	By \eqref{app:double-low-mass},
    	\[
    	c=K_0\lambda_{\mathrm{lo}}(c)^\gamma(1+o(1)).
    	\]
    	Since $\gamma>0$, we get
    	\eqref{app:two-state-low-frequency}.
    	Similarly, by \eqref{app:double-high-mass},
    	\[
    	c=K_\infty\lambda_{\mathrm{hi}}(c)^{-b/(q-1)}(1+o(1)),
    	\]
    	which proves \eqref{app:two-state-high-frequency}.
    	
    	At low frequency, applying \eqref{sc:low-H1-Linfty}, with
    	$a_0=1$ and $\alpha_0=q-1$, to
    	\[
    	w_c(x)=\lambda_{\mathrm{lo}}(c)^{-1/(q-1)}
    	U_{\mathrm{lo},c}(x/\sqrt{\lambda_{\mathrm{lo}}(c)}),
    	\]
    	and evaluating the uniform convergence at the origin, we obtain
    	\eqref{app:two-state-low-peak}.
    	Moreover, $w_c$ is uniformly bounded and solves
    	\[
    	-\Delta w_c+w_c=w_c^q+\epsilon_c w_c^p,
    	\qquad
    	\epsilon_c=\lambda_{\mathrm{lo}}(c)^{(p-q)/(q-1)}\to0.
    	\]
    	Then, standard arguments yield
    	\eqref{app:two-state-low-profile} in both stated topologies.
    	
    	At high frequency, write $M=M_{\mathrm{hi}}(c) \to \infty$ and
    	$A=M^b+M^{q-1}$. Since $q-1<b$,
    	$A/M^b\to1$. By \eqref{app:double-high} and the local compactness
    	in Lemma~\ref{geo:normalized-compactness}, the profiles
    	\[
    	v_c(x)=M^{-1}U_{\mathrm{hi},c}(x/\sqrt A)
    	\]
    	converge to $W$ strongly in $H^1$ and in $C^2_{\mathrm{loc}}$. This proves
    	\eqref{app:two-state-high-profile}.
    	By
    	\[
    	c=M^2A^{-N/2}\int_{\R^N} v_c^2 dx
    	\sim I_2M^{-b},
    	\qquad 2-\frac{bN}{2}=-b,
    	\]
    	we also have \eqref{app:two-state-high-peak}. 
    	
    	Finally,
    	\eqref{app:two-state-low-scale} and
    	\eqref{app:two-state-high-scale} follow from direct computations. The proof is complete.
    \end{proof}

    \begin{corollary}
    	\label{app:small-mass-constrained-type}
    	Let $1<q<q_{\mathrm m}$. After decreasing the small-mass threshold $c_*$ in
    	Theorem~\ref{app:double-mass} if necessary, the positive prescribed-mass state with the lower frequency is a nondegenerate strict local minimum of $E$ on $\mathcal M_c$, and the state with the higher frequency is a nondegenerate constrained saddle point with Morse index one of $E$ on $\mathcal M_c$.
    \end{corollary}
    \begin{proof}
    	Let $c_{\mathrm{two}}$ be given in Proposition~\ref{app:two-state-profiles}. If $c_* > c_{\mathrm{two}}$, decrease it so that $c_* = c_{\mathrm{two}}$. Then, we complete the proof by applying Proposition~\ref{app:constrained-type}.
    \end{proof}

    \begin{corollary}
    	\label{app:two-state-energies}
    	Under the hypotheses and notations of
    	Proposition~\ref{app:two-state-profiles}, let
    	\[
    	E_{\mathrm{lo}}(c)=E(U_{\mathrm{lo},c}),\qquad
    	E_{\mathrm{hi}}(c)=E(U_{\mathrm{hi},c}),\qquad
    	\delta_q=\frac{q-1}{b}\in(0,1).
    	\]
    	Both $E_{\mathrm{lo}}(c)$ and $E_{\mathrm{hi}}(c)$ are $C^1$ on $(0,c_{\mathrm{two}})$, and
    	\begin{equation}\label{app:mass-energy-derivative}
    		E_{\mathrm{lo}}'(c)=-\frac12\lambda_{\mathrm{lo}}(c),\qquad
    		E_{\mathrm{hi}}'(c)=-\frac12\lambda_{\mathrm{hi}}(c).
    	\end{equation}
    	Moreover, as $c\downarrow0$,
    	\begin{align}
    		E_{\mathrm{lo}}(c)
    		&=-\frac{\gamma}{2(\gamma+1)}K_0^{-1/\gamma}
    		c^{1+1/\gamma}(1+o(1)),
    		\label{app:two-state-low-energy}\\
    		E_{\mathrm{hi}}(c)
    		&=\frac{I_{p+1}}{N}
    		-\frac{d_q I_2^{\delta_q}}{2(1-\delta_q)}
    		c^{1-\delta_q}(1+o(1)).
    		\label{app:two-state-high-energy}
    	\end{align}
    	In particular, $E_{\mathrm{lo}}(c)<0<E_{\mathrm{hi}}(c)$ for sufficiently small $c$.
    \end{corollary}
    \begin{proof}
    	Write $U_c=U_{\mathrm{lo},c}$ or
    	$U_c=U_{\mathrm{hi},c}$ and use the corresponding frequency
    	$\lambda(c)$. Differentiating $\|U_c\|_2^2=c$ yields
    	$\int_{\R^N} U_c\partial_cU_c dx=1/2$. Moreover,
    	$E'(U_c)=-\lambda(c)U_c$ in $H^{-1}_{\mathrm{rad}}$.
    	Hence,
    	\[
    	\frac{d}{dc}E(U_c)
    	=\langle E'(U_c),\partial_cU_c\rangle
    	=-\lambda(c)\int_{\R^N} U_c\partial_cU_c dx
    	=-\frac12\lambda(c),
    	\]
    	proving \eqref{app:mass-energy-derivative}.
    	
    	For the low frequency, let $\lambda=\lambda_{\mathrm{lo}}(c)$ and
    	$w=\lambda^{-1/(q-1)}U_{\mathrm{lo},c}(\,\cdot\,/\sqrt\lambda)$. Then,
    	\[
    	E_{\mathrm{lo}}(c)=\lambda^{\gamma+1}
    	\left[\frac12\int_{\R^N}|\nabla w|^2dx
    	-\frac1{q+1}\int_{\R^N} w^{q+1}dx
    	-\frac{\lambda^{(p-q)/(q-1)}}{p+1}\int_{\R^N} w^{p+1}dx\right].
    	\]
    	Since $w$ converges to $Q$ in $H^1$ and $\gamma>0$, as $\lambda\downarrow 0$, we have $E_{\mathrm{lo}}(c)\to0$. By \eqref{app:two-state-low-frequency},
    	\[
    	\lambda_{\mathrm{lo}}(c)\sim K_0^{-1/\gamma}c^{1/\gamma}.
    	\]
    	Integrating
    	\eqref{app:mass-energy-derivative} from $\varepsilon$ to $c$
    	and letting $\varepsilon\downarrow0$ yields \eqref{app:two-state-low-energy}.
    	
    	For the high frequency, set $M=M_{\mathrm{hi}}(c)$,
    	$A=M^b+M^{q-1}$ and $v=M^{-1}U_{\mathrm{hi},c}(\,\cdot\,/\sqrt A)$.
    	Recall that $M\to\infty$, $A/M^b\to1$ and $v\to W$ strongly in $H^1$.
    	Since $b=p-1$ and $bN/2=p+1$, we have
    	\begin{align*}
    		\int_{\R^N}|\nabla U_{\mathrm{hi},c}|^2 dx
    		&=M^2 A^{1-N/2}\int_{\R^N}|\nabla v|^2dx
    		\to\int_{\R^N}|\nabla W|^2dx=I_{p+1},\\
    		\int_{\R^N} U_{\mathrm{hi},c}^{p+1}dx
    		&=M^{p+1}A^{-N/2}\int_{\R^N} v^{p+1}dx
    		\to I_{p+1},\\
    		\int_{\R^N} U_{\mathrm{hi},c}^{q+1}dx
    		&=M^{q+1}A^{-N/2}\int_{\R^N} v^{q+1}dx
    		\sim M^{q-p}I_{q+1}\to0.
    	\end{align*}
    	Consequently
    	\[
    	E_{\mathrm{hi}}(c)\to
    	\left(\frac12-\frac1{p+1}\right)I_{p+1}
    	=\frac{I_{p+1}}N.
    	\]
    	By
    	\eqref{app:two-state-high-frequency},
    	\[
    	\lambda_{\mathrm{hi}}(c)\sim d_q I_2^{\delta_q}c^{-\delta_q}.
    	\]
    	Then we get \eqref{app:two-state-high-energy} by integration.
    \end{proof}

     \vskip0.2in
    \noindent\textbf{Acknowledgments.} M. Liu is supported by NSFC (12601191). L.~Song is supported by the China Postdoctoral Science Foundation (2024T170452).  W. Zou is supported by the National Key R\&D Program of China (Grant 2023YFA1010001) and NSFC (12171265).
    
    \vskip0.2in
\noindent\textbf{AI use declaration.} Inspired by the recent work of Song and Zou \cite{SongZou},
we proposed the ideas that:
(1) recover compactness in the Sobolev critical case via a uniform bubble bound;
(2) exploit the weighted-average structure of the power sum to establish nondegeneracy and global uniqueness. Then we used ChatGPT to explore possible proof strategies. We wrote the paper and ChatGPT was also used to improve the language and presentation
of the manuscript. The authors assume full responsibility for the mathematical validity, accuracy, and integrity of the proofs.

\end{document}